\documentclass[10pt,reqno,a4paper]{amsart}
\usepackage{amsmath,amsthm,amscd,amsfonts,amssymb,mathrsfs,graphicx}
\usepackage{comment,array,enumerate,booktabs,xcolor,microtype}
\usepackage{tikz}
\usetikzlibrary{arrows.meta,patterns.meta}
\definecolor{GSband}{RGB}{218,237,243}
\definecolor{GSedge}{RGB}{14,81,110}
\definecolor{GSouter}{RGB}{253,246,233}
\definecolor{GShatch}{RGB}{231,204,172}
\definecolor{GSfail}{RGB}{137,58,22}

\definecolor{deepblue}{RGB}{27,60,97}
\definecolor{inkgreen}{RGB}{0,91,82}
\usepackage[colorlinks,citecolor=inkgreen,linkcolor=deepblue,
 urlcolor=deepblue,pagebackref,hypertexnames=false]{hyperref}

\renewcommand*{\backrefalt}[4]{%
  \ifcase#1\relax
  \or\unskip\nobreak\hspace{.45em}\mbox{\textcolor{deepblue}{[p.~#2]}}%
  \else\unskip\nobreak\hspace{.45em}\mbox{\textcolor{deepblue}{[pp.~#2]}}%
  \fi}
\hypersetup{pdftitle={Sharp Lp Bounds for Singular Integrals in R3 under the Grafakos-Stefanov Condition},pdfauthor={Jiecheng Chen, Dashan Fan, Weitao Hu, and Shaolei Ru},bookmarksnumbered=true,bookmarksdepth=2}
\allowdisplaybreaks[4]
\usepackage[a4paper,textwidth=17.35cm,textheight=26.1cm,centering,footskip=23pt]{geometry}
\newtheorem{theorem}{Theorem}[section]
\newtheorem{lemma}[theorem]{Lemma}
\newtheorem{proposition}[theorem]{Proposition}

\theoremstyle{remark}

\numberwithin{equation}{section}
\makeatletter
\def\@biblabel#1{#1.}
\makeatother
\newcommand{\T}{\mathbb T}
\newcommand{\Z}{\mathbb Z}
\newcommand{\R}{\mathbb R}
\newcommand{\one}{\mathbf 1}
\newcommand{\Om}{\Omega}
\newcommand{\supp}{\operatorname{supp}}
\newcommand{\eps}{\varepsilon}
\newcommand{\av}{\operatorname{av}}
\newcommand{\E}{\mathbb E}

\begin{document}
\normalsize
\setlength{\abovedisplayskip}{3pt plus 2pt minus 1pt}
\setlength{\belowdisplayskip}{3pt plus 2pt minus 1pt}
\setlength{\jot}{2.5pt}
\begin{center}
{\LARGE Sharp $L^p$ Bounds for Singular Integrals in $\mathbb R^3$\\[.45em]
under the Grafakos--Stefanov Condition}
\par\medskip
{\large Jiecheng Chen, Dashan Fan, Weitao Hu, and Shaolei Ru}
\par\medskip
{\small
School of Mathematical Sciences, Zhejiang Normal University,\\
Jinhua 321004, Zhejiang, China
\par\medskip
\begin{tabular}{@{}l@{\enspace}l@{\qquad}l@{\enspace}l@{}}
  J.~Chen & \href{mailto:jcchen@zjnu.edu.cn}{jcchen@zjnu.edu.cn} &
  D.~Fan & \href{mailto:fandashan2@zjnu.edu.cn}{fandashan2@zjnu.edu.cn}\\
  W.~Hu & \href{mailto:huweitao@zjnu.edu.cn}{huweitao@zjnu.edu.cn} &
  S.~Ru & \href{mailto:rushaolei@zjnu.edu.cn}{rushaolei@zjnu.edu.cn}
\end{tabular}\par}
\end{center}
\medskip

\noindent\textbf{Abstract.}
We determine the full range of $L^p$ boundedness guaranteed by the
Grafakos--Stefanov condition of order $1+\alpha$ for homogeneous
convolution singular integrals in $\mathbb R^3$. The upper endpoint
is $2(1+\alpha)/(1-\alpha)$ for $0<\alpha<1/5$ and $5(1+\alpha)/2$
for $\alpha>1/5$. The corresponding lower endpoint is obtained by
duality. Both endpoints are included except at $\alpha=1/5$, where
the admissible interval is $(3/2,3)$. For each $\alpha>0$, we construct a single real-valued even
kernel $\Omega$ with mean zero satisfying the Grafakos--Stefanov
condition such that $T_\Omega$ fails to be
of restricted weak type $(p,p)$ for every excluded exponent. As in our
earlier work on planar singular integrals~\cite{CFHR}, the proof
combines geometric counting estimates with summation over angular
scales. To overcome the additional geometric difficulties in three
dimensions, we develop a projection method based on the multilinear
Kakeya inequality, which also provides an alternative proof of the
planar counting lemma originally established using one-sided Fourier
series~\cite[Lemma~2.1]{CFHR}. Nevertheless, the full planar result cannot be obtained by
a straightforward reduction of our three-dimensional argument
to two dimensions.



\section{Introduction}\label{intro}
Calder\'on and Zygmund's method of rotations~\mbox{\cite{CZ52,CZ}}
expresses a homogeneous singular integral with an odd kernel as
an average of Hilbert transforms along lines. For even kernels,
cancellation involves different directions. In three dimensions
we ask how angular concentration near a plane affects the $L^p$ range.

Let $d\sigma$ denote surface measure on $\mathbb S^2$ and let
$\Omega\in L^1(\mathbb S^2,d\sigma)$ satisfy
\begin{equation}\label{eq:cancellation}
 \int_{\mathbb S^2}\Omega(\theta)\,d\sigma(\theta)=0 .
\end{equation}
For $f\in\mathcal S(\mathbb R^3)$ set
\begin{equation}\label{eq:defT}
 T_\Omega f(x)=\lim_{\epsilon\to0}
 \int_{|y|>\epsilon} f(x-y)\frac{\Omega(y/|y|)}{|y|^3}\,dy .
\end{equation}
The limit exists by subtracting $f(x)$ on the unit ball.
Throughout, boundedness means bounded extension from Schwartz
functions. To measure angular concentration we use the condition
of Grafakos and Stefanov~\cite{GS}. Writing $s=1+\alpha$ with
$\alpha>0$ and using the natural logarithm, we assume that
\begin{equation}\label{eq:GS}
 G_s=G_s(\Omega):=\sup_{\omega\in\mathbb S^2}
 \int_{\mathbb S^2}|\Omega(\theta)|
 \left(\log\frac1{|\theta\cdot\omega|}\right)^s
 d\sigma(\theta)<\infty .
\end{equation}
We call a kernel satisfying \eqref{eq:cancellation} and
\eqref{eq:GS} admissible.
Replacing the supremum by the essential supremum makes no
difference, by Fatou's lemma.

For odd integrable kernels the method of rotations gives
boundedness throughout $1<p<\infty$. For general mean-zero kernels
the same range holds under the $L\log L$ assumption~\cite{CZ}.
The work of Connett~\cite{Connett} and Ricci and Weiss~\cite{RW}
gives the full range for $\Omega\in H^1(\mathbb S^2)$, with the
Hardy space understood in the sense of Coifman and Weiss~\cite{CW77}.
For a discussion of these conditions see~\cite{GSsurvey}.

At the weak $(1,1)$ endpoint, the
planar results of Hofmann~\cite{Hof} and Christ and Rubio de
Francia~\cite{CR} were followed by Seeger's $L\log L$ theorem
in arbitrary dimension~\cite{Seeger} and Tao's theorem on
homogeneous groups~\cite{Tao}. Stefanov~\cite{Stefanov} treated
certain sums of equidistributed atoms on the circle. For sparse
bounds under size assumptions on the angular part see~\mbox{\cite{CCDO,DHL}}.

For even $\Omega$ the role of \eqref{eq:GS} can be seen directly
from the Fourier multiplier of \eqref{eq:defT}. For $\xi\ne0$ it is
\begin{equation}\label{eq:mlog}
 m_\Omega(\xi)=\int_{\mathbb S^2}\Omega(\theta)
 \log\frac{1}{|\theta\cdot\xi'|}\mkern1mu d\sigma(\theta),
 \qquad \xi'=\frac{\xi}{|\xi|}.
\end{equation}
The radial term $\log|\xi|$ drops out by \eqref{eq:cancellation}.
Thus \eqref{eq:mlog}, which we derive in Section~\ref{sec:cz25},
shows why the first absolute logarithmic moment suffices for
boundedness on $L^2$.
In the plane, no other exponent follows in general from that
moment alone~\mbox{\cite[Theorem~1]{GHR}}. The examples of Grafakos
and Stefanov~\mbox{\cite[Section~5]{GS}} also distinguish logarithmic
moment conditions from the angular Hardy space condition.

The extra logarithmic power in \eqref{eq:GS} allows estimates
on both sides of $2$. To describe the known ranges symmetrically,
write $p'=p/(p-1)$ and $v=\max(p,p')$. Using Fourier decay and the methods of Duoandikoetxea and
Rubio de Francia~\cite{DR}, Grafakos and Stefanov~\mbox{\cite[Theorem~1]{GS}} obtained $v<2+\alpha$ under the stated
restriction $\alpha>1$. The corresponding bound for
$\alpha>0$ is recorded in~\mbox{\cite[Theorem~A]{FGP}}.
Fan, Guo and Pan~\mbox{\cite[Theorem~1]{FGP}} proved a theorem on
singular Radon transforms which, for the identity mapping, yields
\[
 \frac{2(1+\alpha)}{1+2\alpha}<p<2(1+\alpha),
 \qquad\text{or equivalently}\qquad v<2(1+\alpha).
\]
These bounds apply in all dimensions. For related results with
polynomial mappings see~\mbox{\cite{AP,FP}}.

The planar counterexamples reveal two distinct obstructions to
extending this range.
Grafakos, Honz\'ik and Ryabogin~\mbox{\cite[Theorem~1]{GHR}}
obtained failure of boundedness when $0<\alpha<1$ and
$|1/p-1/2|>\alpha/(1+\alpha)$. Honz\'ik~\mbox{\cite[Theorem~2.2]{H}}
obtained failure for $\alpha>0$ and
$|1/p-1/2|>(3\alpha+1)/(6(1+\alpha))$.
The planar theorem in~\mbox{\cite[Theorem~1.1]{CFHR}} gives the upper
endpoint
\[
 Q_2(\alpha)=
 \begin{cases}
   2(1+\alpha)/(1-\alpha),&0<\alpha<1/3,\\
   3(1+\alpha),&\alpha\ge1/3.
 \end{cases}
\]
The endpoint and its conjugate are included except at
$\alpha=1/3$, where the interval is $(4/3,4)$.

To see why the transition occurs at a different value of
$\alpha$ in three dimensions, consider the directions orthogonal
to a fixed nonzero frequency. In the plane they form an antipodal
pair, whereas in three dimensions they fill a great circle.
A narrow strip can therefore contain many widely separated
directions. This affects both the incidence estimates used to
prove boundedness and the number of lattice frequencies associated
with a single angular cap in the counterexample.

Our main theorem identifies the three-dimensional range. For
$\alpha>0$ define
\begin{equation}\label{eq:Q}
 Q(\alpha)=Q_s=
 \begin{cases}
  2(1+\alpha)/(1-\alpha), &0<\alpha<1/5,\\[2pt]
  5(1+\alpha)/2, &\alpha\ge1/5 .
 \end{cases}
\end{equation}
At $\alpha=1/5$ both expressions give $3$.
We use restricted weak type $(p,p)$ in the sense that
$\|T_\Omega\one_E\|_{p,\infty}\le C|E|^{1/p}$ for every
measurable $E$ of finite measure, using the $L^2$ realization
of the operator on indicators. For interpolation from restricted
estimates we follow the conventions of~\mbox{\cite{BS,SW59}}.

\begin{theorem}\label{th}
Let $\alpha>0$. For every admissible $\Omega$ on $\mathbb S^2$,
\begin{equation}\label{eq:main}
 \|T_\Omega f\|_{L^p(\mathbb R^3)}
 \le C_{\alpha,p}\big(\|\Omega\|_1+G_{1+\alpha}(\Omega)\big)
       \|f\|_{L^p(\mathbb R^3)}
 \qquad (p\in I_\alpha),
\end{equation}
where $I_\alpha$ is given by
\[
 \begin{array}{cc}
 \toprule
 \text{\normalfont Parameter}&I_\alpha\\
 \midrule
 0<\alpha<1/5&
 \displaystyle\left[\frac{2(1+\alpha)}{1+3\alpha},
                   \frac{2(1+\alpha)}{1-\alpha}\right]\\[9pt]
 \alpha=1/5& (3/2,3)\\[2pt]
 \alpha>1/5&
 \displaystyle\left[\frac{5(1+\alpha)}{3+5\alpha},
                    \frac{5(1+\alpha)}2\right]\\[6pt]
 \bottomrule
 \end{array}
\]
For each $\alpha$ there exists a real even admissible $\Omega$,
bounded from below, such that $T_\Omega$ fails to be of restricted
weak type $(p,p)$ simultaneously for all $p\in(1,\infty)\setminus I_\alpha$.
\end{theorem}

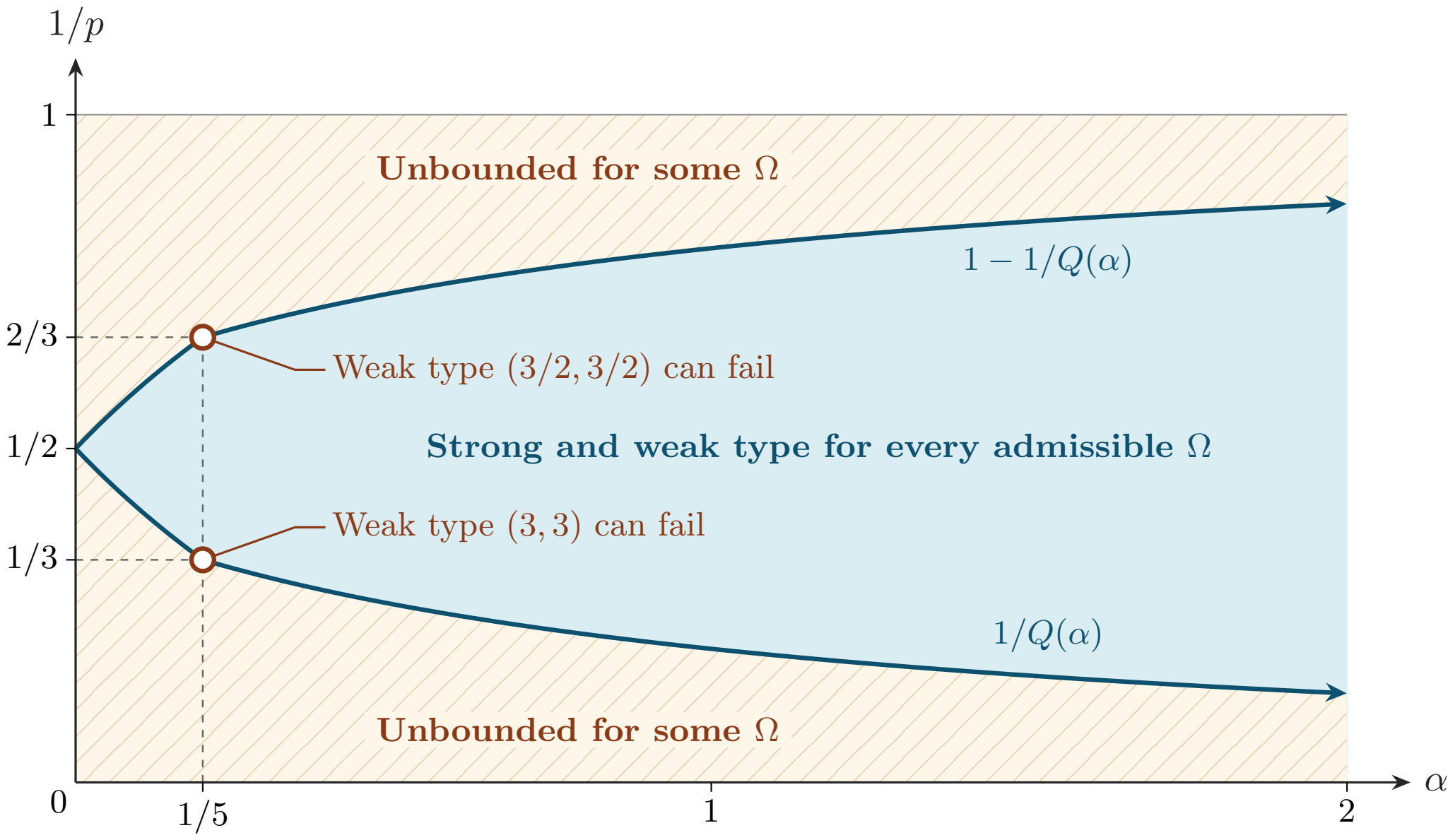
\begin{figure}[!ht]
\centering
\begin{tikzpicture}[
  x=5.95cm,y=6.25cm,
  axis/.style={black!85,line width=.60pt,-{Stealth[length=5pt,width=4pt]}},
  guide/.style={black!60,line width=.45pt,dash pattern=on 2pt off 2pt},
  edgecurve/.style={GSedge,line width=1.2pt,line join=round,
                    -{Stealth[length=5.6pt,width=5pt]}},
  failtext/.style={text=GSfail,font=\small\bfseries,fill=GSouter,
                   inner xsep=3pt,inner ysep=1.5pt},
  ticktext/.style={font=\small,inner sep=2pt}]
  \def\GSlower{%
    plot[domain=0:0.2,samples=33,variable=\a]
      (\a,{(1-\a)/(2*(1+\a))})
    -- plot[domain=0.2:2,samples=85,variable=\a]
      (\a,{2/(5*(1+\a))})}
  \fill[GSband] (0,0) rectangle (2,1);
  \foreach \shiftY/\signY in {0/1,1/-1}{
    \begin{scope}[shift={(0,\shiftY)},yscale=\signY]
      \path[fill=GSouter,postaction={pattern={Lines[angle=45,distance=5pt,
         line width=.28pt]},pattern color=GShatch}]
        \GSlower -- (2,0) -- (0,0) -- cycle;
      \draw[edgecurve] \GSlower;
    \end{scope}
  }
  \draw[black!45,thin] (0,1) -- (2,1);
  \draw[guide] (0,.333333) -- (1/5,.333333) (0,.666667) -- (1/5,.666667)
               (1/5,0) -- (1/5,.666667);
  \draw[axis] (0,0) -- (2.10,0) node[right] {$\alpha$};
  \draw[axis] (0,0) -- (0,1.085) node[above] {$1/p$};
  \node[ticktext,below left] at (0,0) {$0$};
  \foreach \x/\lab in {0.2/{1/5},1/1,2/2}
     \draw (\x,0) -- ++(0,-2.5pt) node[ticktext,below] {$\lab$};
  \foreach \y/\lab in {0.333333/{1/3},0.5/{1/2},0.666667/{2/3},1/1}
     \draw (0,\y) -- ++(-2.5pt,0) node[ticktext,left] {$\lab$};
  \node[GSedge,font=\small\bfseries] at (1.17,.5)
    {Strong and weak type for every admissible $\Omega$};
  \node[failtext] at (.79,.921) {Unbounded for some $\Omega$};
  \node[failtext] at (.79,.079) {Unbounded for some $\Omega$};
  \node[GSedge,font=\small] at (1.53,.780) {$1-1/Q(\alpha)$};
  \node[GSedge,font=\small] at (1.53,.220) {$1/Q(\alpha)$};
  \tikzset{endpoint/.style={GSfail,font=\small,anchor=west,inner sep=1.5pt},
           leader/.style={GSfail,line width=.6pt,line join=round}}
  \draw[leader] (1/5,.666667) -- (.345,.618) -- (.393,.618)
    node[endpoint] {Weak type $(3/2,3/2)$ can fail};
  \draw[leader] (1/5,.333333) -- (.345,.382) -- (.393,.382)
    node[endpoint] {Weak type $(3,3)$ can fail};
  \foreach \y in {.333333,.666667}
    \draw[draw=GSfail,fill=white,line width=1.2pt] (1/5,\y) circle[radius=3pt];
\end{tikzpicture}
\caption{The range in Theorem~\ref{th}. The shaded central region
includes both solid curves except at the two open circles.
In the hatched regions and at the open circles even restricted
weak type can fail. The circles correspond to $p=3/2$ and $p=3$
at $\alpha=1/5$.}
\label{fig:range}
\end{figure}

For $v=\max(p,p')$, the following two inequalities describe
the shaded region in Figure~\ref{fig:range} with the two open
circles included.
\begin{equation}\label{eq:twobranches}
 \tfrac12-1/v\le (s-1)/s,\qquad 1-5/(2v)\le(s-1)/s.
\end{equation}
The second inequality gives $v\le5s/2$. The first is automatic
for $s\ge2$ and gives $v\le2s/(2-s)$ for $s<2$. Comparing the
two bounds yields \eqref{eq:Q}. Equality holds in both parts of
\eqref{eq:twobranches} only at $(s,v)=(6/5,3)$. The lattice
construction in Section~\ref{negative25} explains why this case
is exceptional. All the selected dyadic scales contribute equally
to the second moment. At frequency cutoff $M$ their combined
contribution gives a lower bound of order $M(\log M)^{1/3}$
after normalization, whereas restricted weak type at $3$
would give $O(M)$.

To prove boundedness we decompose the operator using the radial
differences $Y_j$ in \eqref{eq:radial}. Projecting onto planes
perpendicular to the averaging directions reduces the estimate
at a single scale to a question about overlapping cylinders.
Section~\ref{extra25} uses the endpoint multilinear Kakeya
theorem~\mbox{\cite{BCT,Guth}}. For related methods see~\mbox{\cite{ADHPR,Cordoba}}.
For a single time interval, Proposition~\ref{up:prop:block}
gives the power $N^{-1-\min(u,3)/2}$ in \eqref{bandavg26}.
The change in this power at $u=3$ leads to two different ways
of summing over $j$.

In our earlier work~\mbox{\cite[Lemma~2.1]{CFHR}}, we established
the planar counting estimate by exploiting the circular order of
directions and one-sided Fourier series. In three dimensions, we
develop a different approach based on projections onto planes and
the multilinear Kakeya inequality. Although a direct reduction from
three dimensions to two does not recover the full planar range for
$\alpha\ge 1/5$, the projection method developed in
Section~\ref{extra25} can be adapted to provide an alternative
proof of the planar counting lemma. In this adaptation, a change
of variables for each pair of directions from two uniformly
transverse families replaces the multilinear Kakeya inequality.

For $1<s<6/5$, Section~\ref{sec:cz25} reduces strong type at
$q=2s/(2-s)<3$ to a distribution estimate at some $v>q$.
Sections~\ref{move25}--\ref{join25} prove it by stopping on
cumulative density, using Theorem~\ref{joint26} and
Section~\ref{sec:sup26}. Appendices~\ref{app:sm} and~\ref{app:te}
justify comparisons with variable starting depths.

For $s>6/5$, Sections~\ref{upperstart}--\ref{upperend} reach
the endpoint $5s/2>3$ by counting the depths at which large
contributions occur at the same point.
Here the area estimate of Lemma~\ref{area26lem} enters through
(G3) in Section~\ref{single26}. At $s=6/5$ the open interval
follows by applying the first argument at a slightly smaller
moment order.

We use the Fourier phase $-2\pi i x\cdot\xi$.
In stopping estimates $M$ is the uncentered cube maximal operator
and $M^2f=M(Mf)$. Constants in $\lesssim$ and $\asymp$ may depend
on fixed exponents, cutoffs and the normalized moment bound.
They are uniform in finite truncations.

\section{Radial differences and disjoint stopping cubes}\label{sec:cz25}
We decompose the even part of the operator into radial
differences and a smooth remainder. Both endpoint arguments
use this decomposition. For $1<s<6/5$, disjoint stopping cubes
reduce the problem to two estimates, one for a single time
interval and one for a fixed list of separated depths.

\subsection{The common decomposition}
Normalize $\|\Omega\|_1+G_s\le1$ for $s>1$. The odd part is
bounded by the method of rotations~\mbox{\cite{CZ,SW71}}, since the
directional Hilbert transforms have uniform norm by rotation and
Fubini. Denote the even part again by $\Omega$. With
\[
 d\nu=|\Omega|\,d\sigma+(1-\|\Omega\|_1)d\sigma/|\mathbb S^2|,
 \qquad c\,d\nu=\Omega\,d\sigma ,
\]
$\nu$ is a probability with bounded moment, $|c|\le1$ and
$\int c\,d\nu=0$. In the two block estimates we may equally work
with any probability satisfying the same moment bound. For any
increasing sequence $\mathcal D$ of positive depths with successive
ratios at least two and any $a,A>0$,
\begin{equation}\label{strip25}
 \sup_{|\omega|=1}\sum_{D\in\mathcal D}
 D^s\nu\{|v\cdot\omega|\le A2^{-aD}\}\lesssim_{s,a,A,C_s}1 .
\end{equation}
Indeed for fixed $v,\omega$ the contributing depths are at most
$a^{-1}\log_2(A/|v\cdot\omega|)$. Sum their $s$th powers
geometrically and integrate in $v$.

We derive the logarithmic multiplier and its smooth representation
together. Choose a smooth even cutoff $\psi$ supported in $[-2,2]$,
equal to one on $[-1,1]$ and nonincreasing on $[0,\infty)$.
For $\phi(r)=\cos(2\pi r)$ or $\psi(r)$ and $0<\tau\le1$,
\[
 \int_a^b [\phi(r\tau)-\phi(r)]\,\frac{dr}r
 =\int_{a\tau}^a\phi(r)\,\frac{dr}r
  -\int_{b\tau}^b\phi(r)\,\frac{dr}r
 \longrightarrow \log(1/\tau)
\]
as $a\downarrow0$, $b\uparrow\infty$. The last integral tends to
zero by integration by parts for the cosine and by support for
$\psi$. With $\tau=|v\cdot\xi'|$ the bound $2\log(1/\tau)$
is integrable in $v$, uniformly in $\xi\ne0$. After scaling the
radius by $|\xi|$, cancellation permits the subtraction above.
The cosine gives \eqref{eq:mlog} for the even kernel and convergence
of the truncations on $L^2$ by Plancherel. The cutoff gives
\[
 m(\xi)=\int_{\mathbb R} L_t(\xi)\,dt,\qquad
 L_t(\xi)=\int c(v)\psi(e^t v\cdot\xi)\,d\nu(v).
\]
Here $r=e^t|\xi|$ and the cutoff difference is nonnegative.

Let $\Delta_{b,D}$ have symbol $d_{b,D}(\xi)=
\psi(2^{1-(b+1)D}|\xi|)-\psi(2^{1-bD}|\xi|)$, $b\in\Z$.
These symbols sum to one off zero and are supported on
$2^{bD-1}\le|\xi|\le2^{(b+1)D}$. Let $S_D$ have symbol
$m_D=\sum_b d_{b,D}\int_{-\infty}^{(3-b)D\log 2} L_t\,dt$.
On the support, $t+\log|\xi|\ge(3D-1)\log2$ in the omitted
tail. Integrating the strip bound $C_s(t+\log|\xi|)^{-s}$ there
gives $\|m-m_D\|_\infty\lesssim_s D^{1-s}$. For $D=1$, scaling
$\xi=2^b\zeta$ leaves a fixed compact range in $t+b\log2$
by cancellation, so $m_1$ satisfies the Mikhlin estimates.
Since $d_{k,2D}=d_{2k,D}+d_{2k+1,D}$, the operator
$Y_j=S_{2D}-S_D$, $D=2^j$, $j\ge0$, has symbol
\begin{equation}\label{eq:radial}
 \sum_b d_{b,D}(\xi)
 \int_{(3-b)D\log2}^{(6+e_b-b)D\log2} L_t(\xi)\,dt,
 \qquad e_b=b-2\lfloor b/2\rfloor .
\end{equation}
After scaling $\xi=2^{bD}\zeta$ the interval translates to
$[3D,6D]\log2$ together with $[6D,7D]\log2$ if $e_b=1$.

It therefore suffices at either upper endpoint $q$ to prove
\begin{equation}\label{eq:truncated}
 \Big\|\sum_{j=0}^J Y_j f\Big\|_q\lesssim_s\|f\|_q
 \qquad(J\ge0)
\end{equation}
for simple functions supported on sets of finite measure.
For fixed $J$, finite annular sums converge in $L^2$ by
bounded overlap and dominated convergence. Next,
$S_1+\sum_{j=0}^J Y_j=S_{2^{J+1}}\to T_\Omega$ on $L^2$
by the multiplier error above. In both limits use Fatou's
lemma along a subsequence, then the bound for $S_1$ and density.

\subsection{The two inputs below the transition}
We first consider $1<s<6/5$, so that $q=2s/(2-s)$ lies
below three. To prove \eqref{eq:truncated} we will combine
a bound for each time interval with a distribution estimate
for a sum over a fixed list of depths. Choose
$\max(29/10,q,1+3s/2)<v_2<u<3$.
Use binary time, writing $P_{tv}$ and $\mathcal P_t$ for the
multipliers $\psi(2^t v\cdot\xi)$ and $\psi(2^t|\xi|)$.
Let $D_i$ be any finite increasing list of dyadic integers, set
$N_i=D_i^s$ and take $f_i\in L^2(\R^3)$ with $|f_i|\le1$.
At each $i$ use finitely many $b\in\Z$ in one residue class
modulo $32$. Write $f_{ib}=\Delta_{b,D_i}f_i$, $\lambda_{ib}=-bD_i$ and
\begin{align*}
 J_{ib}&=[\lambda_{ib}+3D_i,\lambda_{ib}+(6+e_b)D_i],\\
 z_{ib}(I)&=\frac{\sqrt{N_i}}{D_i}
   \int_{I\cap J_{ib}}\int c(v)P_{tv}f_{ib}\,d\nu(v)\,dt,\\
 W_i&=\sum_b z_{ib}(J_{ib}),\qquad V=\sum_i W_i,\\
 B_i&=\int |\widehat f_i(\xi)|^2
    \nu\{v:|v\cdot\xi|\le 8\cdot2^{-3D_i}|\xi|\}\,d\xi ,
 \qquad B=\sum_i B_i .
\end{align*}
Let $b_i(\xi)$ denote the strip mass in the integrand of $B_i$.
At fixed $i,\xi\ne0$ at most one band in the residue class
contributes. On its support $-\log_2|\xi|\in
[\lambda_{ib}-D_i,\lambda_{ib}+1]$, so the line cutoff forces
$|v\cdot\xi|/|\xi|\le4\cdot2^{-3D_i}$. Since $|J_{ib}|\le4D_i$,
Cauchy--Schwarz and \eqref{strip25} give
\[
 |\widehat V(\xi)|^2
 \lesssim\Big(\sum_i N_i b_i(\xi)\Big)
           \sum_i b_i(\xi)|\widehat f_i(\xi)|^2
 \lesssim \sum_i b_i(\xi)|\widehat f_i(\xi)|^2 .
\]
Consequently
\begin{equation}\label{rowtwo25}
 \|V\|_2^2\lesssim B .
\end{equation}
In the distribution estimates we allow
$\mathcal B=B+\sum_i N_i^{-1-\eta'}\|f_i\|_2^2$ with fixed $\eta'>0$.

For prescribed subintervals $I_b\subset J_{ib}$ of length at
most $rD_i$, $0<r\le1$, the estimate proved in
Section~\ref{sec:bandfix26} gives
\begin{equation}\label{single25}
 \sum_b |\{|z_{ib}(I_b)|>h\}|
   \lesssim h^{-u}r^{u-3s/2}B_i,\qquad h>0.
\end{equation}
Intervals of length $O(D_i)$ are covered by subdivision and
the case $r=1$.

In the stopping argument the lower limit of integration varies
from cube to cube. We keep the list of depths fixed and encode
this dependence by an integer label $\ell$. For a given $\ell$
and depth $i$, retain only the bands satisfying
\[
 \ell-7D_i<\lambda_{ib}\le\ell+2D_i.
\]
There is at most one such band. If absent, all the quantities
defined next at this label and depth are zero. Otherwise put
$D=D_i$ and $[a,b']=J_{ib}$. For dyadic $0<c\le8$ write
\[
 A_c=cD\big(\lfloor\ell/(cD)\rfloor+2\big),\qquad
 I_c=[A_c,A_{2c})\cap J_{ib},
\]
using the same formula for $A_{16}$. Write $V_c(v)$ for the
average of $P_{tv}f_{ib}$ on $I_c$, using zero for the empty
interval and for $V_{16}$. On a nonempty interval set
\[
 M_c=\frac{\min(A_{2c},b')-\max(\ell,a)}D ,
\]
and use zero otherwise. Then $0\le M_c\le4c$, and
\begin{equation}\label{telescope25}
 D^{-1}\int_{J_{ib}\cap(\ell,\infty)}P_{tv} f_{ib}\,dt
       =\sum_{c:I_c\ne\varnothing}M_c(V_c(v)-V_{2c}(v)).
\end{equation}
Indeed $A_{2c}-A_c$ equals $cD$ or $2cD$, $A_c\downarrow\ell$
as $c\downarrow0$, and $A_{16}>b'$. The nonempty intervals
are consecutive, and the coefficient difference for each
successive interval equals $|I_c|/D$. A remainder at a lower
cutoff $c$ is $O(c)$ in supremum norm by uniform line and
radial convolution bounds. Nonempty intervals have length
between $cD/8$ and $2cD$, since the endpoints are multiples
of $\min(c,1)D$.

On a half-open dyadic bin of width $\min(c,1)D/32$, eligibility
and $I_c,I_{2c}$ are fixed, and $M_c$ is affine with slope of
modulus at most $1/D$. Expand the normalized distance from the
left endpoint in binary, with terminating expansions when
available. Denote by $m_{c,\rho,P}$ the constant term when
$\rho=1$ and the contribution of digit $j$ when $\rho=2^{-j}$,
$j\ge1$. It is constant on bins $P$ of width
$w_i=\rho\min(c,1)D_i/32$, and $|m_{c,\rho,P}|\le4c\rho$.
For all such layers set
\[
 d_i=cD_i,\qquad n_i=d_i^s,\qquad
 \Lambda=(\rho\min(c,1))^{-1},\qquad
 \theta=c^{1-s/2}\rho,\qquad b_P=\sup P.
\]
In this section $U_{iP}$ denotes the scalar output after angular
integration. Define
\begin{align*}
 U_{iP}&=\sqrt{n_i}\frac{m_{c,\rho,P}}{4c\rho}
    \int c(v)(V_c(v)-V_{2c}(v))\,d\nu(v),\\
 H_{iP}&=\mathcal P_{b_P+d_i/100} U_{iP},
 \qquad T_{iP}=U_{iP}-H_{iP}.
\end{align*}
By \eqref{telescope25} the coefficient of $U_{iP_i(\ell)}$ in the
sum above $\ell$ in the retained bands is $4\theta$, where
$P_i(\ell)$ contains $\ell$. The expansion is absolutely
convergent in supremum norm for each finite list, since
$\|U_{iP}\|_\infty\lesssim\sqrt{n_i}$ and $\sum_{c,\rho}c\rho<\infty$.
The same holds for the two radial pieces. Termwise, both
time intervals present lie in $[\ell+d_i,\ell+8d_i]$, with
the lower bound valid also with $b_P$ in place of $\ell$ by
constancy of the intervals on the bin. The high pass leaves
$|\xi|\ge 2^{-b_P-d_i/100}\ge2^{-\ell-d_i/20}$.
The input after the high pass has uniformly bounded supremum norm.
Moreover for each $i$,
\begin{equation}\label{layerone25}
 \sum_P |\{|U_{iP}|>h\}|
 \lesssim h^{-u}\Lambda\min(c,1)^{s(u-3)/2}B_i .
\end{equation}
There are $O(\Lambda)$ bins per original band. Assign them
different slots within each band and use \eqref{single25}
in each slot, for both averages separately. For $c\le1$ the
normalization relative to $z_{ib}(I)$ costs $O(c^{s/2-1})$.
Multiplication of its $u$th power by $c^{u-3s/2}$ gives the
displayed exponent. The case $1<c\le8$ costs a fixed constant.

For the sum over separated depths we need an estimate that
is uniform in the choice of the label at each point.
We state it here and give its proof in
Sections~\ref{move25}--\ref{sec:sup26}.
\begin{lemma}[Fixed list of depths]\label{lem:fixed}
Take $v_2$ sufficiently close to $3$ from below and
$v_2<u<3$ as above. Fix $c,\rho$ in the layer decomposition.
Let $Z$ be larger than a fixed constant,
$Z_*=Z\Lambda$, and let $I$ be any fixed sublist with
$d_i\ge Z_*^{C_*}$ and successive ratios of depths at least
$Z_*^{C_*}$. Allow any measurable selector $\ell(x)$ taking
finitely many integer values. For heights $1\le h\le Z_*^{C_0}$
one has
\begin{align}\label{nonmax25}
 &\left|\left\{x:\left|\sum_{i\in I} T_{i,P_i(\ell(x))}(x)
          \right|>h\right\}\right|\notag\\
 &\quad\lesssim (1+\log Z_*)^{C}h^{-v_2}
 \left(\rho^{-21/10}\Lambda^{v_2/2-1}
       +\Lambda\min(c,1)^{s(v_2-3)/2}\right)\mathcal B_I
        +Z_*^{-M}\mathcal B_I ,
\end{align}
where $\mathcal B_I$ restricts the defining sums to $I$.
One may take $C_0=10$, $M=10$ and choose $C_*$ sufficiently
large afterwards.
\end{lemma}

The endpoints of the list are fixed. Countably many labels are
allowed by restricting the tested set to $|\ell|\le L$, setting
the remaining labels to zero and letting $L\to\infty$.

\begin{proposition}\label{cz25}
Assume \eqref{single25} and Lemma~\ref{lem:fixed}.
For every $q<v<v_2$ we have
\begin{equation}\label{row25}
 |\{|V|>y\}|\lesssim_v \min(y^{-2},y^{-v})\mathcal B ,
 \qquad y>0 .
\end{equation}
\end{proposition}

\begin{proof}
It suffices by \eqref{rowtwo25} to consider $y$ larger than
a fixed constant. Set $Z=y$. Take maximal dyadic cubes $Q$
on which the average of $|V|^2$ exceeds $(y/100)^2$.
They are disjoint, cover $\{|V|>y\}$ up to null sets, and satisfy
\begin{equation}\label{stop25}
 \sum_Q |Q|\lesssim B/y^2,\qquad
 \frac1{|Q|}\int_Q|V|^2\le 8(y/100)^2 .
\end{equation}
On each such cube set $\ell(x)=\log_2\ell(Q)$, where $\ell(Q)$
is the side length, and extend the label by zero off the union.
Fix $Q$ and abbreviate its label by $\ell$. Splitting the time
integral at this value separates the terms that can be estimated
locally in mean square from those for which we control oscillation.
Let $S_Q$ be the sum over all depths for $t\le\ell$. We claim
\begin{equation}\label{short25}
 \int_Q |S_Q|^2\lesssim |Q|.
\end{equation}
At a given depth the multiplier restricted to these times
has derivatives of any order $k\ge0$ bounded by
$C_k2^{k\ell}/\sqrt{N_i}$. In fact a contributing band has
$\lambda_{ib}+3D_i\le\ell$. Differentiation of the radial
cutoffs costs at most $C_k2^{k\lambda_{ib}}$ and that of the
line cutoff costs at most $C_k2^{kt}$. All derivatives
retain the original strip, which has mass $O(1/N_i)$ by
\eqref{strip25}. The disjoint radial supports give the
assertion for the full multiplier at this depth.
In units of the side of $Q$, its derivatives are therefore
$O_k(1/\sqrt{N_i})$. Split the input into unit cubes with
centers $z$ in these units. On input $g$ supported in one
cube the output $F$ satisfies
$\|(1+|x-z|)^5 F\|_2\lesssim N_i^{-1/2}\|g\|_2$
by multiplying by monomials, applying Plancherel and the
product rule. As $\|g\|_2\le1$, summation over the cubes
gives an $L^2(Q)$ bound of $C|Q|^{1/2}/\sqrt{N_i}$ in
original units. The geometric sum over $i$ proves
\eqref{short25}. Consequently, with $S=S_Q$ on $Q$ and
zero elsewhere, $\|S\|_2^2\lesssim B/y^2$.

For $t>\ell$ we first separate the bands excluded by the label
condition. Every such band that contributes has
$\lambda_{ib}>\ell+2D_i$, since the bands below the permitted
range end by time $\ell$. Their oscillations on $Q$ sum to at most
\[
 C\sum_i\sqrt{N_i}
   \sum_{b:\lambda_{ib}>\ell+2D_i} 2^{\ell+D_i-\lambda_{ib}}
 \lesssim\sum_i\sqrt{N_i}2^{-D_i}<\infty .
\]
Indeed their supremum norms are $O(\sqrt{N_i})$ and their
frequency radii are at most $2^{D_i-\lambda_{ib}}$, so the
bound follows by Bernstein's inequality~\cite{GrafakosClassical}.

For the bands retained by the label condition, use the expansion
\eqref{telescope25}. In each layer split the indices into those with
$D_i<Z_*^{C_*+2}$ and the rest. The first list has
$O(1+\log Z_*)$ entries. In it retain the whole $U_{iP}$.
In the second list retain only $T_{iP}$. The discarded
low passes of the second list have a uniformly bounded
total oscillation on $Q$. Indeed Bernstein's inequality
bounds this oscillation, including the exterior coefficients,
by
\[
 C\sum_{c,\rho}\sum_{i:D_i\ge Z_*^{C_*+2}}
   c^{1-s/2}\rho\sqrt{n_i}\,2^{-d_i/100}\lesssim1 .
\]
Here $b_P\ge\ell$ and $d_i\ge Z_*^{C_*}$ since
$c\ge1/\Lambda$. At fixed $c,\rho$ the $d_i$ grow
geometrically, and $\sum_{c,\rho}\theta$ converges.
Denote by $A$ the sum of retained terms with coefficients
$4\theta$, evaluated at $P_i(\ell(x))$. We have on $Q$
\begin{equation}\label{decomp25}
 V=S_Q+A+C_Q+e_Q,\qquad |e_Q|\le C ,
\end{equation}
for a complex constant $C_Q$ obtained by evaluating the omitted
long terms at the center of $Q$. 

To estimate the distribution of $A$, we separate the depths in
the second list of each layer by taking their ranks modulo
$K=\lceil(C_*+2)(1+\log_2 Z_*)\rceil$. Each residue class then meets
the requirements of \eqref{nonmax25}. Treat each depth in
the first list separately. This gives $O(1+\log Z_*)$ groups in
the layer, with disjoint index sets. Set $a=\min(c,1)$. After
restoring the coefficient $4\theta$, the two weights in
\eqref{nonmax25} become, up to constants,
\begin{align*}
 \theta^{v_2}\rho^{-21/10}\Lambda^{v_2/2-1}
  &\asymp a^{1-v_2(s-1)/2}\rho^{v_2/2-11/10},\\
 \theta^{v_2}\Lambda a^{s(v_2-3)/2}
  &\asymp a^{v_2-1-3s/2}\rho^{v_2-1}.
\end{align*}
All four exponents are positive. Denoting their minimum by
$\mu$, we bound both expressions by $C\Lambda^{-\mu}$.

Choose $\epsilon>0$ with $\epsilon<1-s/2$ and
$(v_2+1)\epsilon<\min(v_2-v,\mu)$. For each group take the
threshold $h=yZ_*^{-\epsilon}/\theta$ before restoring $4\theta$.
Since $\Lambda^{-1}\lesssim\theta\lesssim\Lambda^{-(1-s/2)}$
and $Z_*=y\Lambda$, we have $1\le h\le Z_*^{10}$ for large $y$.
The restored thresholds sum to less than $y/10$ for such $y$,
as there are $O(1+\log\Lambda)$ layers per dyadic $\Lambda$ and
$\sum_{c,\rho}(1+\log Z_*)Z_*^{-\epsilon}=o(1)$.

Apply \eqref{nonmax25} to each residue class. For a single depth take
the union over its bins in \eqref{layerone25}. This costs at most
the second term of \eqref{nonmax25}, since $u>v_2$, $a\le1$
and $h\ge1$. The energies add to $\mathcal B$ in each layer.
Bounding the logarithmic factor by $C_\epsilon Z_*^\epsilon$
we get
\begin{equation}\label{retained25}
 |\{|A|>y/10\}|
 \lesssim \mathcal B\sum_{c,\rho}
 \left(y^{-v_2} Z_*^{(v_2+1)\epsilon}\Lambda^{-\mu}
       +Z_*^{-10}\right)
 \lesssim_v y^{-v}\mathcal B .
\end{equation}

It remains to control the constants $C_Q$ in \eqref{decomp25}.
By \eqref{stop25}, \eqref{short25} and Chebyshev's inequality,
for large $y$ at least half of each $Q$ satisfies $|V|,|S_Q|\le y/10$.
If $|C_Q|>y/2$ then $|A|>y/10$ on this subset by \eqref{decomp25}.
By disjointness their total volume is bounded by twice the
measure in \eqref{retained25}. On all other cubes $|V|>y$ implies $|A|>y/10$
or $|S|>y/10$. The latter costs $O(B/y^4)$, proving \eqref{row25}.
\end{proof}

\subsection{Strong type from the distribution estimate}
Put $\kappa=2^s$, so $N_j=\kappa^j$ and $D_j=N_j^{1/q+1/2}$.
By \eqref{eq:radial}, $N_j^{-1/q}Y_j f_j$ is $(\log 2)W_j$
summed over the $32$ residue classes. For a simple function
$f$ supported on a set of finite measure, use $\kappa$ also
for its amplitude levels. Put
\[
 g_l=\kappa^{-l/q} f\one_{\{\kappa^{l-1}<|f|^q\le\kappa^l\}},
 \qquad R_h=\sum_{j=0}^J \kappa^{-j/q}Y_j g_{h-j}.
\]
Then $|g_l|\le1$ and $\sum_{j=0}^J Y_j f=\sum_h\kappa^{h/q} R_h$.
Apply \eqref{row25} at each $h$ to the finite radial sums and
combine the residue classes. Writing $l=h-j$, we obtain
\begin{align*}
 \sum_h\kappa^h|\{|R_h|>y\}|
 &\lesssim \min(y^{-2},y^{-v})\sum_l\kappa^l\sum_{j=0}^J
 \big[N_j B_j(g_l)+N_j^{-\eta'}\|g_l\|_2^2\big]\\
 &\lesssim \min(y^{-2},y^{-v})\|f\|_q^q .
\end{align*}
Indeed \eqref{strip25} bounds the inner sum by $C\|g_l\|_2^2$,
and $\sum_l\kappa^l\|g_l\|_2^2\lesssim\|f\|_q^q$.
For each dyadic $y>0$ put $F_y(x)=\{h:y<|R_h(x)|\le2y\}$.
Geometric summation up to the largest index gives
$(\sum_{h\in F_y(x)}\kappa^{h/q})^q\lesssim\sum_{h\in F_y(x)}\kappa^h$.
Thus the terms in $F_y$ contribute at most
$C y\min(y^{-2/q},y^{-v/q})\|f\|_q$ in $L^q$.
Summing over $y$ is legitimate since $2<q<v$. Passing to the full
annular sums as above proves \eqref{eq:truncated}.

\section{Variable starting levels and signed increments}\label{move25}
The stopping argument for Lemma~\ref{lem:fixed} allows the
first depth in a sum to vary with the point. To handle these
sums, we compare the increments with their spatial averages
under a bound along each path. Section~\ref{sec:term25} gives
a square estimate without that bound.
We use the comparison in two ways. Taking absolute values gives
a bound for the truncated sums in Section~\ref{raw25}. Retaining
the signs allows us to exploit cancellation when estimating the
terms discarded in Section~\ref{join25}.

We work with finite lists satisfying $1<s<6/5$, $n_i=d_i^s$, $P=[a_P,b_P)$
and nested dyadic bins of widths $w_i$ as in \eqref{te:geometry}.
Assume a sufficiently large fixed lower depth ratio,
$w_{i+1}>100d_i$ and minimum depth at least a sufficiently
large power of $Z$. Fix a spatial dyadic grid with true and
nominal sides $r_{iP}=2^{\lfloor b_P+.05d_i\rfloor}$,
$R_{iP}=2^{\lfloor b_P+.5d_i\rfloor}$ respectively.
Write $\E_{iP}$ for nominal averaging and
$L_{iP}=2^{b_P+.7d_i}$.
The masks $A_{iP}$ are unions of $r_{iP}$-cells in this grid
and satisfy $\sum_P |A_{iP}|\le n_i^{C_0}e$. For a set of
measure $|E|\le e$, assume that
\begin{equation}\label{msparse25}
 |C\cap E|\le Z^{C_0} n_i^{-\gamma}|C|
 \quad\text{if }C\cap A_{iP}\ne\varnothing,\quad
 \operatorname{side}(C)\ge r_{iP},\qquad 0<\gamma<1
\end{equation}
for arbitrary axis-parallel cubes, ignoring null boundaries.
One can throughout replace $\one_E$ by a nonnegative integrable
density of mass at most $e$, replacing $|C\cap E|$ by its mass on
$C$ and all integrals over $E$ by integration against that density.

Write $M$ for the cube maximal operator. For the spatial averages
choose a smooth even probability density $\Phi$ comparable to $(1+|x|)^{-12}$
with $|\nabla\Phi|\lesssim\Phi$ and Fourier support in the unit ball.
Convolving the normalized polynomial weight $(1+|x|^2)^{-6}$ with
a nonnegative band-limited Schwartz probability gives such a kernel.
Write $\Phi_{iP}$ for its dilation to radius $L_{iP}$.

To keep track of the starting levels, assign a nonnegative
weight $w_{hH,k}$ to each entry with regularity level $h$,
bin $H$ at level $h$ and starting level $k>h$. Its path follows
the ancestors of $H$ for $i\ge k$. Write
\[
 w^{(h)}=\sum_{H,k}w_{hH,k},\quad w=\sum_h w^{(h)},\quad
 W_{iP}=\sum_{h<k\le i,\ H\subseteq P}w_{hH,k}.
\]
Put $N=\min\{n_h:w^{(h)}\ne0\}$. Assume for $0<\gamma'\le\gamma$
\begin{equation}\label{mentry25}
 \begin{aligned}
 &\int w|f|\le Z^{C_0}\int_E Mf,\qquad
 \|w^{(h)}\|_2^2\le Z^{C_0} n_h^{-\gamma'}e,\\
 &\sum_{H,k}2^{a_H}\operatorname{TV}(w_{hH,k})\le Z^{C_0}e .
 \end{aligned}
\end{equation}
We also allow phases $|\sigma_{hH,k}|\le w_{hH,k}$ satisfying
the same variation bound. To sum over the entries we use
\[
 \mathcal I(F)=\sum_{h,H,k}\iint w_{hH,k} F_k(H,x,v)\,dx\,d\nu(v).
\]

Let $|U_{iP}|\lesssim\sqrt{n_i}$, with longitudinal Fourier support
$|v\cdot\xi|\le 2^{1-b_P-d_i}$ and
$B=\sum_{i,P}\|U_{iP}\|_*^2/n_i\le Z^{C_0}e$, where the star denotes
the $L^2(dx\,d\nu)$ norm. Suppressing path labels, set
\[
 C_i=\min\left(T,\sum_{j\ge i}A_j|U_j|\right),\qquad
 V_i=\Pi_T(V_{i+1}+A_iU_i),
\]
where $V$ starts at zero beyond the last level and $\Pi_T$ projects
onto the closed disk of radius $T$. Use nominally constant
nonnegative majorants satisfying
\begin{equation}\label{md25}
 a_{iP}\ge n_i\E_{iP}(A_{iP}W_{iP}),\qquad
 D=\sum_{i,P}\|a_{iP}\|_2^2/n_i\le Z^{C_0}e .
\end{equation}
The additional path condition is
\begin{equation}\label{mpath25}
 \sum_{i\ge k} A_{i,P_i(H)}(x)a_{i,P_i(H)}(x)\le S\quad
 (w_{hH,k}\,dx\text{-a.e.}),\qquad 0<S\le Z^{C_0}.
\end{equation}

\begin{proposition}\label{mprop25}
Assume \eqref{md25} and \eqref{mpath25}. For some $c,\epsilon>0$ depending only
on the fixed bounds, $1\le T\le N^c$ and
$\mathcal E= Z^C N^{-\epsilon}e$, we have
\begin{equation}\label{mpos25}
 \mathcal I(C^2)\lesssim SB+\mathcal E.
\end{equation}
If also $\widehat U_{iP}$ vanishes on $|\xi|\le2^{-b_P-.04d_i}$, then
\begin{equation}\label{mlow25}
 \left|\sum_{h,H,k}\iint \sigma_{hH,k} V_k(H,x,v)\,dx\,d\nu\right|
 \lesssim SB/T+\mathcal E .
\end{equation}
\end{proposition}

\begin{proof}
We first trim the entries to ensure that $w\le 2$.
At each $h$ separately order the entries
by decreasing $a_H$, breaking ties arbitrarily. At each entry
multiply both the weight and its phase by $\chi(s)$ where $s$
is the cumulative sum of the original weights at that depth
through the entry, and $\chi$ is one up to $n_h^{-\gamma'/4}$,
zero above $2n_h^{-\gamma'/4}$ and linear between.
Now the total weight is at most two by the lower depth bound
and the loss is $O(Z^C N^{-3\gamma'/4}e)$. The variation estimate
at each $h$ is preserved up to a constant. Indeed each differentiated
summand of the cumulative sum at label $a$ is multiplied by
weights with labels at most $a$, of total at most twice the lower
threshold on the support of the cutoff derivative. This cancels
the inverse threshold. The argument holds for total variation by
smooth approximation. All conclusions on capped quantities transfer
back at a cost bounded by the removed mass times $O((1+T)^2)$.
Keep the original upper bounds for $a,D$ and all positive majorants.

This reduction allows us to apply Proposition~\ref{sm:compare}
at each $h$ with $d_0=d_h$,
$g=\one_E$ (or the given density) and labels $a_H$, simultaneously
for all starts $k$. Use all target levels after $h$, including zero
masks. The regularity levels may form a separate geometrically
increasing list, since \eqref{sm:initialgap} needs only that
the first subsequent target have depth at least $d_h$.
Indeed, \eqref{mentry25} gives \eqref{sm:start}--\eqref{sm:dom}
with the trimmed majorant $w^{(h)}\le2n_h^{-\gamma^{\prime}/4}$.
For nonnegative increments $J_i$ with bounded raw sums as in
\eqref{sm:positive}, we can therefore replace the increments by
the averages prescribed in \eqref{sm:pos}, namely $\Phi_i*J_i$,
at the cost of a factor of two and an additive error
$O(Z^C(1+T)^C n_h^{-\gamma'/30}e)$.
For signed increments with raw sums bounded in modulus by $H_0$
from the coarsest end, put
$C_i^*=A_i(\Phi_i*\int|J_i|\,d\nu)$ and
$\omega_i=\eta_L(\sum_{j\ge i}C_j^*)$ as in Appendix~\ref{app:sm}.
In the pairing with entries $G_{H,k}=w_{hH,k}$ or $\sigma_{hH,k}$,
replacing $J_i$ by $\omega_i(\Phi_i*J_i)$ costs, by \eqref{sm:signed},
\begin{equation}\label{msign25}
 \frac{2H_0}{L}\sum_{H,k}\int|G_{H,k}|\sum_{i\ge k}C_i^*
   +CZ^C(1+T+L)^C n_h^{-\gamma'/30}e .
\end{equation}

To verify \eqref{sm:budget}--\eqref{sm:collar} for the increments
below, first smooth the strict ancestor masks with a nonnegative
smooth probability supported on a ball of log radius
$b_{P_j}+.04d_j$. Then convolve the resulting nonnegative parts
along $v$ with a Schwartz probability of log radius $b_P+.8d_i$
whose one-dimensional Fourier transform is supported, before
dilation, in $[-1,1]$. The first operation alters a mask only
in collars of volume at most $C2^{-.01d_j}n_j^{C_0}e$ at level
$j$, counted at most $w_j/w_i$ times over descendant bins.
The sum over $j>i$ is exponentially small in $d_i$ by the depth
gaps and the polynomial mesh bound. The second operation costs at most
\[
 C(1+T)^C2^{b_P+.8d_i}
 \left(\sqrt{n_i}2^{-b_P-d_i}
       +\sum_{j>i}\sqrt{n_j}2^{-b_{P_j}-.04d_j}\right)
\]
pointwise by line reproduction and contraction. In this smoothing
use the disk recursion with fractional masks inside the disk map.
All the increments in question are bounded by $C(1+T)|U_i|$
also with the modified tails, giving the square budget by Young's
inequality. Absolute values and positive parts preserve these
bounds. In particular the positive comparison and \eqref{mpos25}
only need the longitudinal Lipschitz bounds of the data, so spatially
localized inputs having those bounds are allowed.

For the positive estimate we apply the comparison twice.
The first application uses the nonnegative increment
$J_i=\min(T,C_{i+1}+|U_i|)^2-C_{i+1}^2$.
The raw path sums telescope and are bounded by $T^2$.
The positive comparison on each suffix, followed by summation, gives
$\mathcal I(C^2)\le2D_++\mathcal E$, where
\[
 W_i^*=\Phi_i*(A_i W_i),\quad
 D_+=\sum_{i,P}\iint W_i^*J_i,\quad
 g_{iP}=\Phi_i*\mu_{iP},\quad
 \mu_{iP}=A_{iP}W_{iP}a_{iP}/S .
\]
In these node formulas $W_i$ denotes $W_{iP}$.
Since $\sum_{i,P}\mu_{iP}\le w$ by \eqref{mpath25},
the total mass is at most $Z^Ce$.
On active portions with positive weight $a_{iP}\le S$,
and $\mathbb E_{iP}(A_iW_i/a_i)\le 1/n_i$ with zero quotient
at zero. Comparison on nominal cells and Cauchy--Schwarz yield
\[
 \begin{aligned}
 W_i^*&\lesssim S/n_i, & (W_i^*)^2&\lesssim S g_{iP}/n_i,\\
 D_+&\lesssim SB+\sqrt{SB F}, & F&=\sum_{i,P}\iint g_{iP} C_{i+1}^2 .
 \end{aligned}
\]
Here $J_i\le |U_i|^2+2|U_i|C_{i+1}$.

To control the remaining term, we use the smoothed weights as
entries for the second comparison. For $g_i=\sum_Pg_{iP}$ we have
$\int g_i|f|\lesssim Z^C\int_E M^2 f$ and
$\|g_i\|_2^2\lesssim Z^C n_i^{-\gamma}e$.
For the latter bound take $\theta=2Z^{C_0}n_i^{-\gamma}$ in \eqref{sm:CZ}.
If $x\in A_{iP}$, a stopping cube $Q$ of side at least
$r_{iP}$ cannot have $x\in3Q$, by \eqref{msparse25} and the
defining witness containing $3Q$. Thus $\Phi_{iP}(x-\cdot)$
has bounded ratio on every stopping cube, whether small or distant.
It follows that
\[
 |\langle g_i,f\rangle|
 \lesssim \int w M(E_\theta|f|)
 \lesssim Z^C\int_E M^2(E_\theta|f|)
 \lesssim Z^C\sqrt{\theta e}\|f\|_2 .
\]
The variation condition follows from
$|\nabla g_{iP}|\lesssim g_{iP}/L_{iP}$.
Cut down this family at each $i$ as before, now with threshold
one, losing at most $Z^C T^2\sum_{i\ge h_*} n_i^{-\gamma} e$ in
$F$, where $n_{h_*}=N$. Apply the positive comparison to these entries
with regularity $i$, start $i+1$ and $\kappa=2$ in \eqref{sm:dom},
then restore their weights by positivity. This gives
\[
 F\le 2\sum_{j,P}\iint J_j\,\Phi_j*
   \left(A_{jP}\sum_{i<j,Q\subset P}g_{iQ}\right)+\mathcal E.
\]
Move $A_{jP}$ inside each earlier convolution. At fixed $i<j$
the $L^1$ cost summed over bins is at most
$C(w_j/w_i)n_j^{C_0}e\,2^{.7d_i-.05d_j}$, with the width ratio
as above. Indeed $\mu_{iQ}\le 2$, and translation of a union of
$r_{jP}$-cells by $z$ costs $C|z||A_{jP}|/r_{jP}$.
After the commutation apply $\Phi_{jP}*\Phi_{iQ}\lesssim\Phi_{jP}$
and $\sum_{i<j,Q\subset P}\mu_{iQ}\le W_{jP}$ by the path hypothesis.
Consequently $F\lesssim D_++\mathcal E$. Young's inequality gives
$D_++F\lesssim SB+\mathcal E$ and \eqref{mpos25}.
This normalization is uniform as $S$ decreases to zero.

For the signed estimate we use cancellation in the linear
part of the disk recursion. Put
$Y_i=\Pi_T(V_{i+1}+U_i)-V_{i+1}$. By telescoping, all prefix
sums of $A_iY_i$ from the coarsest end have modulus at most $T$,
and contraction gives
$|Y_i|\le|U_i|$.
The smooth term controlling the first error in \eqref{msign25},
summed against all the absolute entries, is bounded by
\[
 \sum_{i,P}\iint W_i^* |U_i|
 \lesssim \sqrt{DB}.
\]
Indeed $\sum n_i\|W_i^*\|_2^2\lesssim D$ by nominal cell averaging.
Use the signed comparison against $\sigma_{hH,k}$ and the same
$\omega_i$ for all entries. In the resulting smooth pairing the
coefficient is
$\Phi_i*(\omega_i A_i\sum_{h<k\le i,H\subseteq P}\sigma_{hH,k})$.
By the Fourier support of $\Phi_i$ its pairing with $U_i$ vanishes.
Its absolute value is at most $W_i^*$. Since
\[
 |Y_i-U_i|\le T^{-1}(|U_i|^2+|U_i|C_{i+1}),
\]
the remaining pairings cost $C(SB+\sqrt{SB F})/T$. The bound
for the positive sum thus gives \eqref{mlow25} once we control
the errors.

To do so, let $C_1\ge 1$ bound every exponent on $1+T+L$ in the
comparisons, enlarging it to cover the subsequent polynomial losses.
Use $L=N^\beta$ with $0<\beta<\gamma'/(300 C_1)$, and
$0<c<\beta/10$. The errors on the suffixes sum to
$O(Z^C(1+T+L)^{C_1}N^{-\gamma'/30}e)$ by the lower ratios.
All entrance clipping and collar errors obey this bound as well.
The first term of \eqref{msign25} in the phase estimate costs
$O(Z^C T e/L)$. Thus decreasing $\epsilon$ below $\beta/4$
suffices. All current cap bounds are stable under fixed constant
factors by decreasing $c$.
\end{proof}

In the applications, entries arise by distributing source mass
over balls. For a source fraction $p$ with phase $|\zeta|\le1$,
the deposited weight is $A_a*p$ and its phase is
$\chi[A_a*(p\zeta)]$. Here the convolution kernel is a smooth
nonnegative normalized bump of radius $a\ge2^{a_H}$, $|\chi|\le1$ and
$a|\nabla\chi|\lesssim1$ (rescale $\chi$ by a fixed constant if needed).
Require that the deposit stay inside the matching cells from
its start $k$ onwards. If the total source density is at most
$\one_E$, domination and variation in \eqref{mentry25} follow
from the maximal operator and the product rule. For the squared
norm it suffices that every cube through the source of side
$\ge a$ have $E$-density $\lesssim Z^C n_h^{-\gamma'}$.
Indeed order each pair of radii in the squared integral. At the
larger scale the contributing smaller sources lie within a
constant dilate of the larger ball, giving this density bound.
Thus \eqref{mlow25} permits arbitrary measurable source phases.

We can also localize the energy when several classes share
the same $U_{iP}$ but use different masks, weights and entries.
For each class, the estimates \eqref{mpos25}--\eqref{mlow25}
hold with the energy at $i,P$ restricted to the
$2^{b_P+10d_i}$-neighborhood of its mask.
Indeed multiply $U_{iP}$ by a smooth cutoff supported there, equal
to one on the neighborhood of half that radius, with gradient
bounded by a constant times the reciprocal radius. This preserves
all masked sums and the required longitudinal Lipschitz bounds.
In the phase estimate apply the pointwise bound for $Y_i-U_i$
with the localized input on both sides. In the remaining linear
pairing with the localized input, restore the original $U_i$
before using its Fourier support. By the tail bound for
$\Phi_i$ the cost is at most
\[
 C\sum_{i,P} \sqrt{n_i}\,2^{-80d_i}\|A_{iP}W_{iP}\|_1
 \lesssim Z^C N^{-\epsilon}e ,
\]
since the loads at any one depth have total mass bounded by
$\int w$, and a nonzero load requires $n_i\ge N$.
Thus no Fourier gap is required of the localized input itself.
If the neighborhoods have bounded multiplicity over classes at
each $i,P$, their restricted energies sum to a constant times
the original energy. The error bounds add with the corresponding
class size parameters.

\section{Localization at the last marked cell}\label{sec:term25}

To estimate the square of the signed sum, we count the levels
of each path only from its starting index through its last mark.
Splitting the entries
spatially could destroy the variation bound, so we compare
the sums with their averages on whole classes.
A path can pass through many unmarked cells between successive
marks. We need a density bound throughout each gap, but only
the density at marked levels enters the main term.

On the same grids as in Section~\ref{move25} let $A^g_{iP}$
be masks in classes $g$ satisfying
\begin{equation}\label{term25mask}
 \sum_{g,P}|A^g_{iP}|\le Z^{C_0}n_i^{C_0}e,\qquad
 \sum_g\one_{\{\operatorname{dist}(x,A^g_{iP})\le 2^{b_P+10d_i}\}}
 \le C_1\quad\text{for each }i,P .
\end{equation}
Use \eqref{te:geometry}--\eqref{te:depth} on the target levels.
The regularity levels may be on a larger list as above, with the
same lower depth bound. Take the common directional data
\eqref{te:data}, with $B^+\le Z^{C_0}e$. Write $V_i^g$ for
the recursion of Section~\ref{move25} on the masks of class $g$,
with $1\le T\le Z^{C_0}$.

An entry has a regularity index $t$, a bin $H$ at that depth,
and an actual starting index $k>t$. Its bin at $i\ge k$ is the
ancestor of $H$. Let $\mu^g_{tH,k}$ be its nonnegative raw spatial
measure. Write $J=J(g,t,H,k,x)$ for its last marked depth among
$i\ge k$, assigning $J=0$ when there is no such mark. Set
\[
 \mu^g_{iP,\mathrm{tr}}=
 \sum_{t<k\le i,\ H\subseteq P}\one_{\{J\ge i\}}\mu^g_{tH,k}.
\]
Here $\E_{iP}$ on a measure means mass divided by cell volume.
Assume
\begin{align}
 D_{\rm tr}&=\sum_{g,i,P}n_i
    \|\E_{iP}\mu^g_{iP,\mathrm{tr}}\|_2^2\le Z^{C_0}e,
 \qquad \sum_{g,t,H,k}\|\mu^g_{tH,k}\|\le e,\label{term25tr}\\
 D&=\sum_{g,i,P}n_i
    \|\E_{iP}(A^g_{iP}\mu^g_{iP,\mathrm{tr}})\|_2^2.\notag
\end{align}
The trace includes unmarked levels from actual entry through
the last mark, where each terminating entry is active.

The deposited weights $u^g_{tH,k}$ are dominated in mass by the
raw measures on each true $k$-cell of the corresponding bin.
In each class they satisfy \eqref{msparse25} and \eqref{mentry25}
with size $e_g$, where $\sum_g e_g\le Z^{C_0}e$. Different
classes may use overlapping source densities, as allowed in
Appendix~\ref{app:sm}. By \eqref{term25mask} and
\eqref{term25tr} we may include in $e_g$ the class contribution
to $D_{\rm tr}$, the energies localized to the indicated
neighborhoods, and $\sum_{i,P}n_i^{-C_0-2}|A^g_{iP}|$,
increasing fixed powers if needed.

\begin{proposition}\label{term25}
For any $M>0$ take the minimum depth and the minimum ratio
at least $Z^{C_*}$ with $C_*$ sufficiently large in terms of the
fixed data and $M$. Then
\begin{equation}\label{term25claim}
 \sum_{g,t,H,k}\iint u^g_{tH,k}(x)|V^g_k(H,x,v)|^2\,dx\,d\nu(v)
 \lesssim_{C_1}\sqrt{DB^+}+\sqrt{\Lambda DB}+Z^{-M}e .
\end{equation}
No containment of $H^\dagger_{iP}$ in the parent of $P$ is required.
\end{proposition}

\begin{proof}
First trim in each class as in Proposition~\ref{mprop25}, so
the sum of deposited weights in each class is at most two. For any prescribed
large $N$, this costs at most $Z^{-N} e$ by choice of $C_*$.
The same precision will be used for the auxiliary errors below.

The last mark determines a partition of the entry measures. Within each
class, group the terminal cells by their depth $j$ and bin $P_*$.
Write $\tau=(g,j,P_*)$ and let $C_\tau$ be the union of the
terminal cubes in this group. A marked cube
is terminal precisely when none of its strict ancestors is marked.
Indeed the bins are nested and the spatial cubes are nested on
each such path. For $i\le j$, $P\subseteq P_*$ put
$A^\tau_{iP}=A^g_{iP}\one_{C_\tau}$ and use zero otherwise.
At fixed $g,i,P$ these pieces partition the original marked mask,
up to null sets. A terminal region at $j$ used by an entry starting at
$k\le j$ is a union of entire true $k$-cells for that entry.
Split the densities and raw measures accordingly, omitting tests
with no later mark. For the split densities and unions $I$ of $i$-bins put
\[
 w^\tau_i(I)=\sum_{t<k\le i,\ H\subseteq I}u^\tau_{tH,k},\qquad
 a^\tau_{iP}=n_i \E_{iP}( A^\tau_{iP} w^\tau_i(P))
 \quad(i\le j).
\]
For a given label, each true $k$-cell determines $J$ as well as
the mask values and nominal cells at $i\ge k$. Thus transfer
can only decrease the traced masses. On a nominal $i$-cell the last
strictly later mark, if any, is fixed throughout. Otherwise
all traced entries terminate at $i$ in bin $P$. Hence there is
at most one terminal group on the cell for given $g,i,P$, and
\begin{equation}\label{term25sums}
 \sum_{\tau,i\le j,P} n_i\|\E_{iP}w^\tau_i(P)\|_2^2\le D_{\rm tr},
 \qquad
 \sum_{\tau,i\le j,P} n_i^{-1}\|a^\tau_{iP}\|_2^2\le D .
\end{equation}
The partition serves only to allocate the masses and masks.
For the stopped estimates we keep the original deposits in each
class, so no variation or maximal estimate for the cut entries
is needed.

To use the triangular estimate of
Proposition~\ref{te:tri23} within each $\tau$ up to its terminal
depth, set $u^\tau_{iP}=A^\tau_{iP} w_i^\tau(P)$.
Fix $\eta$ as in Lemma~\ref{te:signed} for the desired accuracy
and use throughout the mixture $K_{iP}$ of radii
$2^{\sigma+\eta d_i}$ with law $(\mu_1+\mu_2)/2$. Choose the
depth separation last.
Write $e^\tau_{iP}=\sqrt{n_i}K_{iP}*(A^\tau_{iP} w_i^\tau(P))$.
Use as load the sum of the full $w_i^\tau(U)$, including
inactive entries, over all $U$ meeting $H^\dagger_{iP}$.
Nesting and positivity give \eqref{te:load}. Both nominal
sides are at most $2^{b_P+(.56+1/32)d_i}$, smaller than the
least kernel radius $2^{b_P+.6d_i}$. Thus nominal averaging and
Young's inequality give
\[
 \sqrt{n_i}\int e^\tau_{iP}w_i^\tau(U)
 \lesssim\|a^\tau_{iP}\|_2\|\E_{iU}w_i^\tau(U)\|_2.
\]
There are $O(\Lambda)$ neighbors in either direction, so
\eqref{term25sums} bounds the total interaction by
$C\Lambda\sqrt{D D_{\rm tr}}$. The simultaneous version of
Proposition~\ref{te:tri23} therefore gives deleted masks
$A^{\tau,d}_{iP}$ satisfying
\begin{equation}\label{term25del}
 \sum_{\tau,i,P}\int_{A^{\tau,d}_{iP}}
           a^\tau_{iP} w_i^\tau(P)\le Z^{-N}e .
\end{equation}
The surviving masks satisfy \eqref{te:tri23con}, which will be
used through Lemma~\ref{te:signed} below.

To sum the directional energies over the terminal groups, we
must account for neighborhoods extending beyond a terminal region.
Set $\mathcal L_{iP}=2^{b_P+10d_i}$ and let $O^\tau_{iP}$ be the open
$\mathcal L_{iP}$-neighborhood of $A^\tau_{iP}$. At fixed $g,i,P$
the portions of these neighborhoods in their own $C_\tau$
are disjoint. For $j=i$ there is just one possible $\tau$
in this class at that bin, so count its whole neighborhood once.
For $j>i$ the portion outside $C_\tau$ lies in the exterior
boundary strips of terminal cubes. Its volume is bounded by
$C|C_\tau|2^{10d_i-.05d_j}$ since $b_P\le b_{P_*}$.
The number of descendant bins per terminal bin is $w_j/w_i$.
Consequently
\begin{equation}\label{term25leak}
 \sum_{\tau,i<j,P}|O^\tau_{iP}\setminus C_\tau|
 \lesssim e\sum_{j}\sum_{i<j}Z^{C_0} n_j^{C_0}
                    (w_j/w_i)2^{10d_i-.05d_j}.
\end{equation}
The right hand side is negligible even with any prescribed
polynomial factor in $Z,d_i$ inside the sums.
Let $B_{\rm loc},B^+_{\rm loc}$ be defined as $B,B^+$ with
$\one_{O^\tau_{iP}}$ inserted on $U_{iP},X_{l\sigma v}$,
respectively, and the extra sum over $\tau$. Since both
integrands before squaring are $O(\sqrt{n_i})$, the overlap in
\eqref{term25mask} and \eqref{term25leak} yield
\begin{equation}\label{term25local}
 B_{\rm loc}\le 2C_1B+Z^{-N}e,\qquad
 B^+_{\rm loc}\le 2C_1B^++Z^{-N}e .
\end{equation}

For the stopped comparison we return to the original classes.
Localize $U_{iP}$ in each class as at the end of
Section~\ref{move25}, writing $U^g_{iP}$ for the resulting input.
The masked sums are unchanged and the total localized energy
$B_{\rm cl}$ is at most $C_1B$.
Reunite the deleted masks within each class. By contraction
the difference of the squared moduli is bounded by
$2T\min(T,\sum_{i\ge k} A_i^d|U_i^g|)$.
Apply \eqref{sm:pos} to the increments of this capped sum,
each bounded by $|U_i^g|$. For
$W^g_{iP}=\sum_{t<k\le i,\ H\subseteq P}u^g_{tH,k}$
the moved integral before multiplication by $2T$ costs at most
\[
 C\sqrt{B_{\rm cl}}
 \left(\sum_{g,i,P} n_i\|\Phi_{iP}*(A^d_{iP}W^g_{iP})\|_2^2\right)^{1/2}.
\]
The sum under the root is $\lesssim Z^{-N}e$ by nominal averaging,
uniqueness of the terminal group on each occupied cell and
\eqref{term25del}. This step needs no path hypothesis.

Use \eqref{msign25} on the surviving masks with the increments
$J_i=|\Pi_T(V_{i+1}+U_i^g)|^2-|V_{i+1}|^2$.
The masked prefixes telescope with bound $T^2$, and
$|J_i|\le2T|U_i^g|$. By the same averaging the first error in
\eqref{msign25} sums to at most $CT^3\sqrt{DB_{\rm cl}}/L$.
Choose $L$ a sufficiently large power of $Z$, then $C_*$ large.
The remaining errors sum using $\sum_g e_g\le Z^{C_0}e$.
Restore $U_i$ in the smooth pairing by the tail estimate in
Section~\ref{move25}. Split the moved weights
$\Phi_{iP}*h^g_{iP}$, $h^g_{iP}=\omega_i A^{g,\mathrm{surv}}_{iP}W^g_{iP}$,
according to the original terminal regions, so that
$0\le h_{iP}^\tau\le A^{\tau,\mathrm{surv}}_{iP}w_i^\tau(P)$.
On $C_\tau$ the class recursion on the strict ancestors agrees
with the recursion in $\tau$ alone. At $i<j$ we may use the
latter throughout the moved pairing. To see this, the integrated
mass leaking out of $C_\tau$ is
\[
 \int_{C_\tau^c}\Phi_{iP}*h^\tau_{iP}
 \lesssim |C_\tau|\,2^{.7d_i-.05d_j},
\]
by the supremum bound two, translation of the terminal cubes
and the first moment. Sum as in \eqref{term25leak}.
If $i=j$, the class tail can be nonzero only in strict
ancestor masks disjoint from $C_\tau$. Translate these instead.
Each such mask at $l>i$ receives mass at most
$C|A^g_{l,P_l}|\,2^{.7d_i-.05d_l}$, summed with at most
$w_l/w_i$ descendants per bin. This is again negligible.

It remains to estimate the signed increments of the squared
modulus within each terminal group. With $H_T$ as in
Lemma~\ref{te:signed}, we have
\[
 |\Pi_T(V_{i+1}+U_i)|^2-|V_{i+1}|^2
 \le 3H_T(U_i)+2\operatorname{Re}(U_i\overline{V_{i+1}}).
\]
Expand for $|U_i|\le T$ and use $4T|U_i|-3T^2\ge T^2$ otherwise.
By trimming, $u^\tau_{iP}\le2$, and at each level the sum
of their masses is at most $e$ by the terminal partition.
The mask volumes are unchanged in total. Thus
\eqref{term25sums} and \eqref{term25local} verify the remaining
hypotheses of Lemma~\ref{te:signed}, increasing $C_0$ if necessary.
With the surviving masks and the weights $h^\tau_{iP}$ it gives
\[
 C\left(\sqrt{D B^+_{\rm loc}}+
       \sqrt{\Lambda D B_{\rm loc}}\right)+O(Z^{-M}e)
\]
for the integral of these increments against the smoothed
weights, provided $N$ is sufficiently large. Substituting \eqref{term25local} and absorbing
the previous errors proves \eqref{term25claim}.
\end{proof}

\section{Truncation on the original test set}\label{raw25}

In Section~\ref{join25} the stopping rule will select different
terms at different points. We need a single exceptional set
outside which the error in the angular average is small for
every such selection.

We bound the angular tail of the sum of absolute values before
choosing any subcollection. This will control all subsequent
disk projections simultaneously.

Let $F$ have finite measure, $e_0\ge|F|$, and
$F_P=F\cap\{\ell\in P\}$ for a finite-valued label $\ell$.
Use the grids, separations, volume bound and directional inputs of
Section~\ref{move25} with size $e_0$, bin widths in
$[Z^{-C_0}d_i,d_i/32]$ and depth ratios at least $1000$.
A mask $A_{iP}$ is constant on cubes of log side $\lfloor b_P+.05d_i\rfloor$.
Every cube meeting the mask with side at least this large has
$F$-density $\lesssim Z^{C_0}n_i^{-1/2}$. On $F_P$ require distance
to the boundary of the matching mask cube at least $n_i^{-1/32}$
times its side. The same absolute margin holds for the containing
nominal cube $Q$ of log side $\lfloor b_P+.5d_i\rfloor$. Set
\[
 a_{iP}(Q)=\frac{n_i}{|Q|}\int_Q A_{iP}\one_{F_P},\qquad
 R^+(x,v)=\sum_i A_{i,P_i(\ell(x))}(x)
                     |U_{i,P_i(\ell(x))}(x,v)|.
\]
In sums on a path, suppress its matching bin and evaluate $a_i$
on its nominal cube. Assume
\begin{equation}\label{raw25hyp}
 \sum_i A_i(x)a_i(x)\le S\le Z^{C_0}\quad(x\in F),
 \qquad B=\sum_{i,P}n_i^{-1}\|U_{iP}\|_*^2\le Z^{C_0}e_0 .
\end{equation}
We may instead compute $B$ on the $2^{b_P+10d_i}$ neighborhoods
of the masks as at the end of Section~\ref{move25}. Fiber suprema
on cubes of log side $b_P+ud_i+O(1)$, $u=.8,.9$, use the original
inputs. Their localized energy has an additional error
$O(2^{-d_i}e_0)$ summed over bins by Section~\ref{sec:sup26}.
Indeed, the total volume of cubes meeting masks is at most
$C2^{3d_i}n_i^{C_0}e_0$ by counting mask cubes, and the line
reproducer has Schwartz decay beyond the neighborhood.

\begin{proposition}\label{raw25thm}
For every fixed $M>0$, if $d_1$ is sufficiently large as a power
of $Z$, there is $T_0=Z^{C(M)}$ and a set $F_0\subset F$ of
measure at most $Z^{-M}e_0$ such that
\[
 \int_{\{v:R^+(x,v)>2T_0\}}R^+(x,v)\,d\nu(v)
       \le Z^{-M}\qquad (x\in F\setminus F_0)
\]
up to null sets, uniformly in the number of depths and their
upper ratios. For a family $\omega$ use
$e_{0,\omega}=|F_\omega|+B_\omega+
\sum_{i,P}n_i^{-C_1}|A^\omega_{iP}|$ with fixed $C_1$ large enough
for the mask volume bound. If $\sum_\omega e_{0,\omega}\le Z^{C_2}e$,
increasing $M$ by $C_2$ bounds the total exceptional measure
by $Z^{-M}e$.
\end{proposition}

\begin{proof}
Use $c_0,\epsilon_0$ from \eqref{mpos25} with sparsity exponent
$1/2$ and entry exponent $1/3$. As in Section~\ref{move25},
spread fractions of $\one_F$ totaling at most one, tagged at active levels $h$,
uniformly on balls centered at the sources, of radii $a$ at
least the mask side, or on containing cubes of such sides.
These kernels have variation $O(1/a)$, $a\ge2^{a_H}$, and
maximal domination. Ordering the two radii in the squared
integral as there gives
$\|w^{(h)}\|_2^2\lesssim Z^{C_0}n_h^{-1/2}e_0$.
For a delayed start $j>h$ keep deposits in the matching mask cell
at $j$. Nesting then preserves all later cells and mask values.
The active masses are dominated by the original ones, so
\eqref{raw25hyp} gives \eqref{mpath25}, and integrating the
path bound gives \eqref{md25} for the actual densities.

To control large tails at individual depths, we first remove cells
of low density. With $\epsilon>0$ as in \eqref{eq:boot24shell},
choose $A$ large and the remaining exponents so that
\[
 \begin{gathered}
 A>10^5(1+s),\qquad A c_0>10,\qquad A\epsilon_0>200,\\
 0<\delta<1/(10A),\qquad 0<\eta<\epsilon\delta/100 .
 \end{gathered}
\]
Increasing $A$ is harmless before choosing the last two exponents.
Delete nominal cubes with $a_{iP}(Q)<n_i^{-\eta}$ and then
delete mothers at log side $\lfloor b_P+.6d_i\rfloor$ having
density below $n_i^{-1-\eta}$ of the surviving $A_{iP}\one_{F_P}$.
By the preliminary deletions in Section~\ref{sec:sup26}, the loss in
$\iint_{F\times\mathbb S^2}\sum_i A_i|U_i|$ is $O(Z^{-M_1}e_0)$ for
arbitrary fixed $M_1$. Recompute $a$ on the remaining masks.
The mothers are unions of nominal cubes, so occupied cells have
$n_i^{-\eta}\le a\le S$ by \eqref{raw25hyp}.

Put $T_i=n_i^\delta$ and $R_i^+=\sum_{k\ge i}A_k|U_k|$ with
the surviving masks. At fixed $i$ distribute $A_{iP}\one_{F_P}$
uniformly on its mothers, which fit in all strict ancestor mask
cubes. The entry estimate and \eqref{mpos25} bound the integral
of $\min(T_i,R_{i+1}^+)^2$ against these deposits by
$CSB+Z^C n_i^{-\epsilon_0}e_0$. We claim
\[
 \int_F\int\sum_i A_i|U_i|\one_{\{R_i^+>T_i\}}\,d\nu\,dx
 \lesssim Z^{-M_1}e_0 .
\]
At level $i$, sum \eqref{eq:boot24shell} on dyadic heights
above $T_i/2$ for $|U_i|$, at cost
$O(T_i^{-\epsilon}(e_0+n_i^\eta B))$. Otherwise pay $T_i/2$
on $\{R_{i+1}^+>T_i/2\}$ using the same shell estimate on the
capped suffix on the dyadic partition of each mother at log
side $\lfloor b_P+.57d_i\rfloor$. Its line oscillation throughout
a mother is $O(2^{-d_i})$ since $P$ fixes the strict ancestor
bins and all their masks are constant there.
For each profile cube the fiber supremum squared times its side,
integrated over the projected cube, costs at most a constant times
the squared integral over the double plus the cube volume times
$O(2^{-2d_i})$, by averaging along a segment of one side length.
The doubles inside a mother overlap boundedly. Those crossing its
boundary cost $O(T_i^2 2^{-.03d_i})$ times its volume. Thus the
lower mother density and the preceding square bound give total
profile energy $O(Z^C n_i^{1+2\eta}e_0)$.
The matched active weight has density $O(n_i^{-1+\eta})$ at log
sides $\ge b_P+.51d_i$ by the nominal bound $a\le S\le n_i^\eta$.
Thus the remaining cost is $O(Z^C n_i^{3\eta-\epsilon\delta}e_0)$.
Both errors sum geometrically. We discard summands only, leaving
all later masks unchanged.

It remains to control the sum of the terms
$W_i=A_i|U_i|\one_{\{R_i^+\le T_i\}}$.
If $\sum_i W_i>t$, then $T_{i_0}\ge R_{i_0}^+>t$ at the first
nonzero term. Thus every contributing index has $n_i>t^{1/\delta}$.
For dyadic $t\ge T_0$ restrict to this suffix and majorize by
the uncut positive sum on it. To divide this sum into density
ranges, work on the nominal cubes of this suffix. Put $p_i=0$ for unoccupied cubes and otherwise use
$\psi(u)=\max(1,u^{-9/10})$ and define
\[
 p_i(Q)=\frac{n_i}{|Q|}
    \int_{F_P\cap Q} A_{iP}(x)
          \psi(P_{i-1}^*(x)+p_i(Q))\,dx,
 \qquad P_i^*=P_{i-1}^*+A_i p_i .
\]
The running sum starts at zero. The implicit equation has a unique
positive root by continuity and monotonicity. We have $p_i\ge a_i$
on occupied cubes. Write $P_*=P_m^*$ and $I=\int_F P_*$.
Right endpoint summation for $\psi$ gives
\begin{align*}
 D_p:=\sum_{i,P,Q} p_i(Q)^2|Q|/n_i
 &=\int_F \sum_{i:A_i p_i>0} A_i p_i\psi(P_i^*)\\
 &\le I+10\int_F P_*^{1/10}.
\end{align*}
On the other hand,
$I=\sum_{i,P,Q} p_i(Q)a_i(Q)|Q|/n_i\le(D_p S e_0)^{1/2}$
by \eqref{raw25hyp} and Cauchy--Schwarz. Since $D_p\le11I+10e_0$, we obtain
\begin{equation}\label{raw25weight}
 p_i(Q)\ge n_i^{-\eta}
 \quad\text{on occupied cubes},\qquad
 I+D_p\lesssim (1+S)e_0 .
\end{equation}
This estimate uses integrated densities, since $P_i^*$ need
not be constant on a cell.
Let $\lambda=\min(10^{-19},\epsilon/1000)$. Discard for this $t$
the points $P_*>t^{10\lambda}$, of measure
$O(Z^C e_0 t^{-10\lambda})$, keeping the original weights.
For dyadic $r\le t^{10\lambda}$ set
\[
 R=\min(1,r),\qquad T=t^{1-\lambda}R^\lambda,
 \qquad z=t^{-1-\lambda}R^\lambda .
\]
At scale $r$ consider active terms with $r\le P_i^*<2r$.
On every such term, and indeed on every earlier active term
with $P_h^*\le3r$, we have $n_h\ge(t/R)^A$.
For $r<1$ take the geometric mean of the bounds
$t^{1/\delta}$ and $(3r)^{-1/\eta}$
from \eqref{raw25weight}, increasing $T_0$ if needed.
The case $r\ge1$ is immediate. Also
$2\sum_r T<t$ and $\sum_r z\lesssim(1+\log t)t^{-1-\lambda}$,
for large enough $T_0$.

At most one term in this range has $P_{i-1}^*<r/4$ at a given
point. Its selected mass in any nominal cube is at most
$(2r)^{9/10}p_i(Q)|Q|/n_i\le (2r)^{1.9}|Q|/n_i$.
For $r\ge1$ simply bound this mass by $S|Q|/n_i$.
Consequently the points with angular fraction at least $z$
above $T$ for this term have measure bounded by
$CZ^C e_0 T^{-\epsilon}/(Tz)$ when $R\ge t^{-100\lambda}$,
by \eqref{eq:boot24shell}. If $T$ exceeds a constant times $\sqrt{n_i}$,
the individual event is empty. For $R<t^{-100\lambda}$ use
\eqref{onehit24bound} instead, obtaining $CZ^C e_0 R^{.1}/(Tz)$.
For the first estimate sum over disjoint selected point sets
and use the total profile energy, and do the same in the second.
The two bounds sum in $r$ to $O(Z^C t^{-5\lambda}e_0)$, since
$Tz=t^{-2\lambda}R^{2\lambda}$ and
$T^{-\epsilon}/(Tz)\le t^{-\epsilon/2}$ in the first range.

The remaining terms can be treated together by grouping points
with comparable terminal values. Partition the retained points into
classes $F_g$ according to the intervals of length $r/32$ containing
$P_*$. For each class mark every mask
cube on which a point of that class uses a remaining term in
the range $r\le P_i^*<2r$, $P_{i-1}^*\ge r/4$. Denote these
submasks by $A^g$. A point of $F_g$ in the same nominal product
cell as a witness has the same strict tail since every strict
ancestor mask is constant on that nominal cell. Therefore on the
active part of each marked nominal cell, $P_i^*\le3r$ for all
points of $F_g$ carrying its label. Integrating in the implicit
equation bounds the class density
$n_i |Q|^{-1}\int_Q A^g_{iP}\one_{F_g\cap F_P}$ by
$(3r)^{9/10}p_i(Q)$. On each class path the sum of these
densities at marked points is at most $(3r)^{1.9}$, by
considering the last marked index. For $r\ge1$ use the original
path bound $S$ instead.
At fixed $i,P$ two witnesses with intersecting $2^{b_P+10d_i}$
neighborhoods share their strict tails by the depth gaps and boundary
margins. Since $P_i^*\in[r,2r)$, only boundedly many terminal classes
overlap there. Thus localization as above gives $\sum_g B_g\lesssim B$.

Within each class, group the points with marks according to their
first marked product mask cube $D$, say at depth $j$. On this cube the
common capped sum is
\[
 X_D(y,v)=\min\left(T,\sum_{i\ge j}A_i^g(y)|U_i(y,v)|\right).
\]
We estimate the set of points $x$ in the group at which
$\nu\{v:X_D(x,v)=T\}\ge z$. Let $V_r$ be its total measure
over all groups and classes. At each such point
$P_{j-1}^*(x)\ge 7r/32$ by the first marked witness and the
common tail from $j$ onwards. Use its earlier active nominal
cubes as tests in Theorem~\ref{joint26}, with weights $p_h(Q)$, $L=r/8$.
A fixed earlier product cube supports only boundedly many
classes, since $P_h^*\le3r$ there on contributing points
and the strict tail is fixed. In each such class the first
strictly later marked cube is determined by that earlier nominal
cube, independent of its contributing point. Thus the sum of
$\mathcal D$ over the groups is at most $CZ^C e_0$ by
\eqref{raw25weight}.

Take $\rho=Z^{-C}$ below the relative bin spacing and
$l(x)=\ell(x)+.09d_{h_0(x)}$, where $h_0$ is the first active
index of this suffix before $j$. Thus $2^l$ exceeds the mask side
at $h_0$ and $b_H+.15d_h\ge l+.06d_h$ for every matching test.
Since $Z^C\le t$ for large $T_0$, $(\rho z)^{-1}\le(t/R)^3$,
so $n_h\ge(t/R)^A$ meets the depth condition of Theorem~\ref{joint26}.
A root $S$ meeting its group has log side at most $b_H+.36d_h$
with $h<j$ and $H$ in the entry bin. Its double stays inside
$D$ by the margin. To define the planar profiles, take the supremum
of $X_D$ on each closed line fiber in $S$, using zero on empty fibers.
On the double the longitudinal oscillation is
$O(\sum_{i\ge j}\sqrt{n_i}2^{.36d_h-d_i})\le2^{-d_h}T$,
independently of the point's earlier label.

This oscillation bound allows us to estimate the disk integrals by
ball averages. Since Section~\ref{join25} also uses this argument,
let $X$ be the nonnegative function in question, with line oscillation
at most $\omega$ on $2S$. Use its supremum on each closed fiber of
$S$ and zero on empty fibers. The corresponding fiber suprema are jointly
measurable. Indeed, use
the original inputs reproduced along $v$ by a Schwartz convolution
whose multiplier equals one on the prescribed interval. This gives
jointly measurable representatives continuous on lines, a property
preserved by moduli and disk projections. The endpoints of
$\{b:u+bv\in\overline S\}$ are measurable on nonempty fibers by
the coordinate inequalities. A supremum over rational convex
combinations of the endpoints suffices, including singleton fibers.

At a valid root and prescribed radius $a$, the normalized disk
integral of Theorem~\ref{joint26} is bounded by
\begin{equation}\label{dens:lift}
 C\int \big(K^{\rm ball}_{20a}*X(\cdot,v)^2\big)(x)\,d\nu(v)
       + C\omega^2 ,
\end{equation}
where $K^{\rm ball}$ is the normalized ball kernel. For every
$|u-\pi_v x|\le10a$ average on the segment of length $a$ centered
at $x+u-\pi_v x$ parallel to $v$. It lies in $B(x,20a)\subset2S$,
so on each nonempty fiber the supremum differs from every sampled
value by at most $\omega$. Integrating gives \eqref{dens:lift}.

If at each radius position the sum of the disk integrals weighted
by the valid fractions $\eta_S$ and integrated over all groups is
at most $D'$, then at threshold $H$ roots failing any disk test
have weight $\le10^{-11}/J$ outside a set of measure
$O(J^2 D'/H)$. This follows by Markov's inequality over at most
$2J$ positions. Off this set, at points with the asserted valid
mass, the passing mass is $\ge1-10^{-10}/J$.

Apply this with $X=X_D$ and $\omega=2^{-d_h}T$.
At each radius position spread the valid fractions $\eta_S$,
summing to at most one, uniformly on these balls. Use the
original label, regularity tag $h_0(x)$ and delayed start $j$.
Intermediate masks need not survive the transfer. Since
$20a\ge2^{l(x)}$ and $N\ge(t/R)^A$, the entry estimate applies
with path bound $\min(S,(3r)^{1.9})$ by source domination.
By \eqref{mpos25} with cap $\max(1,T)$, the sum of the disk
integrals against these fractions at this position is at most
\[
 C Z^C e_0\left(R^{1.9}+(t/R)^{-100}\right).
\]
Here we used $\sum_g B_g\lesssim B$, the bound
$O(t^{10\lambda}/R)$ on the number of classes in this inner argument,
and $A\epsilon_0>200$. The exponential errors satisfy the same
bound. The normalization $e_0$ may be used for each class.

Set $J=\lceil1000(1+\log_2(1/z))\rceil$ and
$H=t^{10\lambda}R^{1.85}$. The exceptional measure just obtained
is $O(Z^C e_0J^2t^{-10\lambda}R^{.05})$. Apply Theorem~\ref{joint26} at height $T$
to the remaining valid points, which before this deletion
accounted for at least $3V_r/4$.
For $R\ge t^{-100\lambda}$ we have
$H/T^2\le z^{2-10^{-14}}$, so \eqref{jointweak26}
bounds the retained measure by
\[
 C Z^C e_0 J^C t^{-10^{-12}+14\lambda}R^{-.15-4\lambda}.
\]
For $R<t^{-100\lambda}$ use \eqref{jointstrong26}, since
$\sqrt H/(Tz)=t^{7\lambda}R^{.925-2\lambda}\ll J^{-6}$.
It gives
$CZ^C e_0 J^C t^{21\lambda}R^{.775-6\lambda}$.
Together with the exceptional sets these estimates sum in $r$
to $O(Z^C e_0 t^{-3\lambda})$, absorbing the powers of $J$
by the slack in the exponents. At each $r$ the marked sum
covers every term except possibly the single crossing. Unless a
crossing exceeds $T$ or a marked sum saturates at $T$, the total
is bounded by $2\sum_r T<t$. Thus off the exceptional set
the angular fraction where $\sum W_i>t$ is at most
$2\sum_r z\lesssim(1+\log t)t^{-1-\lambda}$.
Sum over dyadic $t\ge T_0$, increasing $T_0$ and $M_1$ if needed.
The preliminarily discarded terms have small angular integral
outside the additional exceptional set by Markov's inequality.
The inequality
$(a+b)\one_{\{a+b>2T_0\}}\le
2a\one_{\{a>T_0\}}+2b$ for $a,b\ge0$ proves the claim.
\end{proof}

\section{Auxiliary density between marked levels}\label{sec:aux25}

The masks control density only at active levels. To estimate
the full cost up to the last target we introduce a second density
that also counts inactive levels and leaves the original increments
unchanged.

This second density tells us where to cut each path. We estimate
the contribution beyond the cut and verify the density bound
needed in Section~\ref{sec:term25} for the part we keep.

A nominal product cell $Q$ at $h$ pairs a bin $H=[a_H,b_H)$
with a spatial cube of side $R_Q=2^{\lfloor b_H+d_h/2\rfloor}$.
Volumes and distances refer to the spatial factor, while membership
requires both factors. Write $Q_i(x)$ for the cell of $(x,\ell(x))$,
$x\in E$, and $e=|E|$. Use $n_i=d_i^s$, $s>1$, and the depth and
spacing hypotheses of Section~\ref{scalar26}, with log sides for
distinct bins at least $\rho d_i/2$ apart, $0<\rho\le1$.
Bin widths are at most $d_i/32$. Use nested grids and masks as in
Section~\ref{raw25}, with each nominal cell inside one mask cell
of each strict ancestor. We can first use bounded sets and finite
label and depth lists.

We first define the increments on the original masks.
Let $E_P=E\cap\{\ell\in P\}$. For $0<\epsilon<1$ put
$\varpi(u)=\min(u^{-1+\epsilon},u^{-1-\epsilon})$ for $u>0$.
A cell at level $i$ with bin $P$ is occupied when
$\int_{E_P\cap Q} A_{iP}>0$.
On an occupied nominal product cell define $b_i(Q)>0$ by
\begin{equation}\label{real25}
 \begin{aligned}
 b_i(Q)&=\frac{n_i}{|Q|}\int_{E_P\cap Q} A_{iP}(x)
      \varpi(B_{i-1}(x)+b_i(Q))\,dx,\\
 B_i(x)&=B_{i-1}(x)+A_{iP}(x)b_i(Q)
 \end{aligned}
\end{equation}
on matching paths, starting with $B_0=0$. The right side of
the first equation decreases continuously from a positive or
infinite limit to zero, so the positive root is unique. On empty
cells set $b_i(Q)=0$. Here $B_i(x)$ denotes a cumulative density,
distinct from the energy $B_i$ of Section~\ref{sec:cz25}.

The auxiliary density must account both for the points being
tested and for the earlier cells that generate tests. Write
$\beta_Q=b_h(Q)$ for a cell at level $h$. On the points to be
tested take a copy of $dx$ with mark $t_0(x)$ strictly before all
targets of $x$. For every candidate earlier test $Q$ (possibly
all cells), take a separate copy with measure and mark
\begin{equation}\label{aux25mark}
 d\mu_Q(x)=b_h(Q)\varpi(B_h(x))\one_{E_H\cap Q\cap A_{hH}}(x)\,dx,
 \qquad t=h .
\end{equation}
A zero increment gives zero measure. By \eqref{real25},
$\mu_Q(Q)=\beta_Q^2|Q|/n_h$. Write $\mu$ for the disjoint union
of both types of copies and $\mu_t$ for the projection at mark
$t$ retaining labels. Since the right-endpoint sums of
$b_h\varpi(B_h)$ along active paths are bounded by
$\int_0^\infty\varpi=2/\epsilon$,
\begin{equation}\label{aux25mass}
 \sum_t d\mu_t\le (1+2/\epsilon)\one_E\,dx .
\end{equation}

We use these measures to define a common sequence of increments
with a cap $R\ge1$. For each marked copy set
$C_i^{(t)}(x)=\sum_{t<k\le i}c_k(Q_k(x))$, with an empty sum
equal to zero. On every product cell $Q$ of depth $i$, including
inactive cells, set
\begin{equation}\label{aux25rec}
 c_i(Q)=\min\left(R,\frac{n_i}{|Q|}
      \sum_{t<i}\int_Q\one_{\{C_{i-1}^{(t)}<R\}}\,d\mu_t\right).
\end{equation}
Compute in increasing order. After crossing $R$, a copy ceases
to contribute to the integral but still receives increments.
Thus started copies in a common cell have identical future
increments. Multiplication by $c_i|Q|/n_i$ gives
\begin{equation}\label{aux25budget}
 \sum_{i,Q} c_i(Q)^2|Q|/n_i
 \le\sum_t\int\sum_{i>t:\ C_{i-1}^{(t)}<R}c_i(Q_i(x))\,d\mu_t
 \le 2R\|\mu\|\lesssim_\epsilon R e .
\end{equation}
Here the crossing increment costs at most $R$.

On the first type of copy write $C_i=C_i^{(t_0)}$, and $C_*$ for
the final sum. Partition the points by $C_*\in [u_g,u_g+R/8)$,
$u_g=gR/8$.  At any depth $i>t_0$ put
\[
 C_{i-1}^-(Q_i,g)=u_g-\sum_{l\ge i} c_l(Q_l).
\]
This is determined by the nominal cell and $g$. On that path
$C_{i-1}^-\le C_{i-1}<C_{i-1}^-+R/8$. Retain actual targets
when $C_{i-1}^-\le R/2$, so the removed part is a suffix.
Every retained target has $C_{i-1}<5R/8$, with no restriction
on its own increment beyond $c_i\le R$. Thus only boundedly
many classes occur at one retained cell or even in cells of
one bin sharing strict ancestors.

To estimate the contribution of the removed suffix, suppose
the initial targets are prescribed by cell masks. Group points
by $(g,D)$, where $D$ is their first removed mask cell, say at $j$.
All later target masks are fixed by $D$, hence so is the formula
for the removed sum $V_D$ throughout $D$. Use bounded representatives
$|V_D|\le3T$, zero off $D$, and put
$\overline V_D=\int V_D\,d\nu$. The passage to unprojected sums
uses Proposition~\ref{raw25thm} separately.

Set $l(x)=\ell(x)+.09d_{t_0(x)}$. Require the interior margin
$n_j^{-1/32}\operatorname{side}(D)$ at the witness points.
Use $\mathcal E$ for a bound on the absolute value of the
\emph{sum} over groups of pairings with $\overline V_D$ obtained
as follows. Take source fractions totaling at most one per point,
with phases of modulus at most one. Convolve each phased fraction
with a smooth even probability bump of radius $2^u$, $u\ge l(x)$
on its sources. Allow a subsequent cutoff of modulus at most one
and gradient $O(2^{-u})$. The deposit must stay inside $D$.
Thus the regularity tag is $t_0$, while the tested sum starts at
$j>t_0$. This permits the use of \eqref{mlow25} even if intermediate
masks do not contain the deposit.

Let $F$ consist of points with removed suffix and
$|\overline V_D|>Y$. Assume the longitudinal oscillation and
minimum depth requirements of Section~\ref{scalar26}. For example,
a longitudinal Lipschitz bound
$CZ^C\sum_{i\ge j}\sqrt{n_i}\,2^{-b_{P_i}-.03d_i}$
suffices for large gaps and depths since every test has log side
$\le b_H+.35d_h$ with $h<j$ and $b_{P_i}\ge b_H$.
Then
\begin{equation}\label{aux25large}
 |F|\lesssim_{s,\epsilon}
       \frac{T^2}{\rho RY^2}\,e+\frac{\mathcal E}{Y}.
\end{equation}

Use all earlier tests $t_0<h<j$ with $C_{h-1}\le R/2$,
weighted by $c_h(Q)$. They cover each point with weight
at least $R/2$ since $C_{j-1}>R/2$. Count a cell once
per group. On the cell $C_*-C_{h-1}$ is fixed, so only boundedly
many classes $g$ occur. At fixed $g$ the first removed target
above it is unique by nesting and the formula for $C^-$. Hence
\eqref{aux25budget} applies with bounded multiplicity.

Apply \eqref{scalartest26} with $L=R/4$. We have $c_h\le4L$
and $b_H+.15d_h\ge l+.06d_h$ on matching tests. By the
margin and depth gaps, every doubled test tile meeting its group
lies inside $D$, even for tiles from other labels in the group.
The Lipschitz majorant in Section~\ref{scalar26} ensures $u\ge l$
on the subtracted sources. Since
$G_Q=(1+\operatorname{dist}(\cdot,Q)/R_Q)^{-8}$ has integral
$O(|Q|)$ and $|V_D|\le3T$, the budget gives
\[
 LY|F|\lesssim_{s,\epsilon} L\mathcal E+
             (|F|T^2Re/\rho)^{1/2}.
\]
Young's inequality proves \eqref{aux25large}, allowing $R$ to be
chosen after the cap and the accuracy of the signed comparison.

For the retained part, the last target determines how long to
count each source. Within each class $g$, combine paths having
the same last retained depth $k$ and bin into one system $a$.
We define its source measures $\mu_t^a$ as follows.
\begin{enumerate}
\item Use any fractions of the first copies of the system with
their original marks $t_0<k$.
\item For the weighted scalar test starting at the first marked
cell $D$ of depth $j\le k$, use \eqref{aux25mark} only for cells
$Q$ strictly below $D$ containing a witness $x$ of the system
with $t_0(x)\le h<j$.
\end{enumerate}
Count each copy once per system. Indeed, within a class, $Q$
fixes both the first and last marked ancestors above it. Only
boundedly many $g$ occur at $Q$ since $C_*-C_h$ is fixed and
$0\le C_h(x)\le C_{k-1}(x)<5R/8$. With any prior bounded
class multiplicity included this gives $\sum_a\mu_t^a\le C_1\mu_t$.

Every marked source $(y,t)$ of $a$ has
\begin{equation}\label{aux25actual}
 C_{k-1}^{(t)}(y)<5R/8 .
\end{equation}
This holds immediately for the first type. In the second, $y$
and the witness $x$ belong to the same product cell at $h=t$,
so their strict ancestors coincide and
\[
 C_{k-1}^{(h)}(y)=C_{k-1}^{(t_0(x))}(x)-C_h^{(t_0(x))}(x)<5R/8 .
\]
This is why the full generating measure must retain mark $h$.

At level $i<k$ put
$\mu^a_{<i}=\sum_{t<i}\mu_t^a$ with the original labels, before
any spatial transfer. For any product cell $P$ at this level let
\[
 d_i^a(P)=n_i\mu^a_{<i}(P)/|P|.
\]
If the mass is positive, any source there gives $c_i(P)<5R/8$
by \eqref{aux25actual}. The cap in \eqref{aux25rec} is inactive
and all counted sources are eligible. Hence
$d_i^a(P)\le C_1c_i(P)$, also at zero mass, and on every
marked source $(y,t)$ we have
\begin{equation}\label{aux25path}
 \sum_{t<i<k}d_i^a(Q_i(y))\le 5C_1 R/8 .
\end{equation}
Integrating \eqref{aux25path} against the marked measures gives
\begin{equation}\label{aux25all}
 \sum_a\sum_{i<k(a)}\sum_P \frac{|P|}{n_i}d_i^a(P)^2
 \le (5C_1R/8)\sum_{a,t}\|\mu_t^a\|\lesssim_{C_1,\epsilon} R e .
\end{equation}
At $i=k$ all sources have the terminal label and lie on the
terminal mask, by nesting also for the second type. Thus the
terminal full density equals the active density. With $D_*^a$
its squared cost and $S_*^a$ its path bound, including this level
adds $\sum_a D_*^a$ in \eqref{aux25all} and $S_*^a$ in
\eqref{aux25path}. In particular $S_*^a\lesssim R$ gives total
cost $O_{C_1,\epsilon}(Re)$ without smallness of $c_k$.

As in \eqref{term25sums}, a class and nominal cell fix the last
marked strict ancestor, or else all traced sources end here.
Thus there is at most one terminal system per cell among sources
already started and still under test. Consequently \eqref{aux25all}
with the terminal cost added bounds the unsplit trace in
\eqref{term25tr}. Earlier charges remain dominated after deletions
since $\mu^a_{<l}\le\mu^a_{<i}$ for $l<i$. The coarse interaction
bound following \eqref{term25sums} therefore applies, with the
intermediate charges used only for errors.

Transfers inside the first tested cell at $j>t$ preserve or decrease
masses from $j$ onwards. For $t<i<j$ keep the original
majorants. In particular the charge $\beta_Q^2G_Q/n_h$ arises by
redistributing \eqref{aux25mark} with density $G_Q/|Q|$, up to a
constant. Truncate smoothly at distance $2^{b_H+.6d_h}$ from $Q$.
The omitted mass is $O(2^{-.4d_h}\mu_Q(Q))$ by decay of order
eight in dimension three, negligible on bounded sums by
\eqref{aux25mass}. The retained portion stays in the first
marked cell by its interior margin and $h<j$.

\section{Stopping by cumulative density}\label{join25}

We now prove Lemma~\ref{lem:fixed} by estimating how much
energy is needed for a sum over separated depths to be large
on a given set. One test uses the average over directions.
The other measures how many directions give a large contribution
before averaging.

Fix a layer and exponents $v_2,u$ as in Lemma~\ref{lem:fixed}.
We assign increments to dyadic ranges, apply Proposition~\ref{raw25thm}
before the auxiliary cut, then test the retained terms twice.
Use the notation $Z_*=Z\Lambda$, $B_*=\mathcal B_I$, and $h$
for the level in \eqref{nonmax25}. At a node $(i,P)$ use $U_{iP}$
for the directional integrand of $T_{iP}$, including its radial
high pass. Thus $T_{iP}=\int U_{iP}\,d\nu$. Use $\mathcal F$
for the sum of the directional energies $\|U_{iP}\|_*^2/n_i$,
and $\mathcal F^+$ for $B^+$ in \eqref{te:data}, before
differencing and without the coefficients $\beta_l$. The data
there apply with the high-pass part of $f_{ib}$, since eligibility
and the radial cutoff give $a_P-9D_i\le k(\xi)\le b_P+.01d_i$,
and the nonempty time intervals have length $\ge d_i/8$. We have
\begin{equation}\label{ener25}
 \mathcal F\lesssim \rho^{-1}B_*,
 \qquad \mathcal F^+\lesssim \Lambda B_*.
\end{equation}
Indeed the original strip and the $O(\Lambda)$ bins per radial
band give the second estimate. For the first, if $I_{2c}$ occurs,
the difference requires
$2^{-\sup I_{2c}}\le|v\cdot\xi|\le 2^{1-\inf I_c}$.
Thus $-\log_2|v\cdot\xi|$ lies within $8cD_i+O(1)$ of the anchor.
Initial bins have width at least $cD_i/256$, giving bounded overlap.
Only boundedly many terminal initial bins occur since the upper
time endpoint must then lie between $A_c$ and $A_{2c}$.
Digit subdivision costs at most $\rho^{-1}$. The radial high pass
preserves both support arguments. Estimate \eqref{layerone25}
holds also for $T_{iP}$, since the radial low pass is dominated
by the maximal operator. Apply its weak-$L^u$ space bound on the
disjoint union of the bins, obtained by interpolating the
componentwise $L^p$ bounds on either side of $u$~\mbox{\cite{FS,Stein70}}.

Let $E$ be a bounded measurable subset of the level set in
\eqref{nonmax25}, $e=|E|>0$. We use $C_0=10$ in that lemma and may assume
$B_*/e\le Z_*^{40}$ since otherwise the desired estimate follows
at once from $1\le h\le Z_*^{10}$ and $v_2<3$.
Use finite lists and labels, retaining only positive-measure
witnesses. Write $E_P=E\cap\{\ell\in P\}$. Translate one common
dyadic grid so that after removing at most $e/100$ every point
has distance at least $10n_i^{-1/32}$ times the side from each
matching mask boundary. Indeed translation over the largest
dyadic period gives expected loss $\lesssim e\sum_i n_i^{-1/32}$.
Relabel the remainder $E$ and adjust constants.

We construct masks by excluding regions of high density and
then nominal cells with too little matched mass. Fix
$\epsilon\ll3-v_2$. The exponents $0<\delta\ll\eta\ll\epsilon$
will be chosen last. On the mask and nominal grids of
Section~\ref{raw25}, remove a mask cube if it meets a cube of
at least its own side length with $E$-density above $n_i^{-1+\delta}$.
The removed cubes lie in $G=\{M\one_E>n_i^{-1+\delta}/27\}$.
By \eqref{scalarcut26} with $\zeta=n_i^{-\delta}$, summed over
both averages and all slots as in Section~\ref{sec:sup26},
the discarded scalar squared norms at depth $i$ sum to at most
\[
 C\Lambda\left(n_i^{-\delta}B_i+
 n_i^{-\delta/2}\sqrt{e B_i}+2^{-\sqrt{d_i}}\|f_i\|_2^2\right).
\]

Taking square roots and summing geometrically, the discarded
scalar terms total less than $h/100$ in absolute sum off a set
of measure $\le e/100$. Here each depth uses one selected bin,
$B_*/e\le Z_*^{40}$ and $2^{-\sqrt{d_i}}$ absorbs $N_i^{1+\eta'}$
from $\mathcal B_I$ for large minimum depth.

Remove nominal cells with remaining matched mass below
$n_i^{-1-\eta}|Q|$. By the sparse deletion in Section~\ref{sec:sup26},
the integrated angular loss is at most $Z_*^{-100}e$.
Keep only mask cubes with positive matched mass. The resulting
masks $A_{iP}$ satisfy
\[
 \sum_P|A_{iP}|\le n_i^{1+\eta}e,\qquad
 n_i^{-\eta}\le \frac{n_i}{|Q|}
       \int_Q A_{iP}\one_{E_P}\le Cn_i^\delta
\]
on occupied nominal cubes. Continue to define these masks using
all of $E$, including points later discarded.

Form the increments $b_i(Q)$ by \eqref{real25} with these masks.
We claim
\begin{equation}\label{realbound25}
 \sum_{i,P,Q} b_i(Q)^2 |Q|/n_i\le 2e/\epsilon,\quad
 B_i(x)\lesssim n_i^\delta,\quad b_i(Q)\gtrsim n_i^{-2\eta}
 \quad\text{on occupied cells}.
\end{equation}
The first estimate follows from \eqref{aux25mass}. For the others sum $b_i\le\max(1,Cn_i^\delta)$
geometrically, then substitute into \eqref{real25} to get
$b_i\gtrsim_\delta n_i^{-\eta-\delta(1+\epsilon)}$.

Since the strict ancestors are fixed throughout a nominal cell,
we can sort the terms by cumulative density while selecting whole
masks within each class. Let $B_\infty$ denote the terminal value.
For each dyadic $r$ put
\[
 L_r(x)=r\big(\lfloor B_\infty(x)/r\rfloor-1\big),
 \qquad F_i(x)=B_\infty(x)-B_i(x).
\]
Assign each actual term on the path to the unique scale with
\begin{equation}\label{key25}
                 L_{2r}\le F_i<L_r .
\end{equation}
Indeed $L_r$ increases strictly to $B_\infty$ as $r$ decreases to
zero and tends to $-\infty$ in the other direction. Thus
$r<B_i\le4r$. Within $E_g=\{\lfloor B_\infty/r\rfloor=g\}\cap E$
both endpoints in \eqref{key25} are fixed and $F_i$ depends
only on strict ancestors. Hence selection uses whole masks in each
class. Retain only witnessed cubes. At fixed $i,P$ only boundedly
many $g$ occur on one nominal cell or on intersecting extensions
of masks by $2^{b_P+10d_i}$. Indeed the witnesses share $F_i$
since for $l>i$ the margin $n_l^{-1/32}2^{b_{P_l}+.05d_l}$
dominates $2^{b_P+10d_i+3}$. Now use $B_\infty=F_i+B_i$.
At each marked nominal cell, on the original class $E_g$,
\begin{equation}\label{sbound25}
 n_i\E_{iP}(A^g_{iP}\one_{E_g\cap E_P})
 \le b_i(Q)/\varpi(4r),\qquad
 S_r=C r/\varpi(8r)
\end{equation}
where $S_r$ bounds the sum of the actual densities along each
class path. Indeed $\varpi(B_i)\ge\varpi(4r)$ on the selected
terms and their increments sum to at most $4r$. These bounds
pass to subfamilies.

To assign a threshold to each scale, write $k=\log_2 r$,
$Z_r=Z_*(r+r^{-1})$ and allocate $c_1 h/(1+|k|)^2$ to the sum
at scale $r$, with a small absolute $c_1$. Call terms with
$b_i(Q)\ge r/4$ crossings.
There are at most $16$ at any point in this range.
For all fixed power requirements $K$ below, we can ensure that
every term in \eqref{key25} has $n_i\ge Z_r^K$. Indeed for
$r\ge1$ use $r<B_i\lesssim n_i^\delta$, and for $r<1$ use
$n_i^{-2\eta}\lesssim b_i\le4r$. Combine each with the minimum
depth condition by the geometric mean. Choose $\eta,\delta$
sufficiently small before increasing the minimum depth.
For a noncrossing term at $j$ the earlier increments up to $j-1$
total more than $3r/4$. We can use only earlier actual increments
with $n_i\ge Z_r^K$ and retain at least $r/2$. For small $r$
this follows from the same lower bound. For $r$ large the
discarded sum is $\lesssim Z_r^{K\delta}$, which is at most
$r/4$ if $r>Z_*^2$ and $\delta$ is sufficiently small.
For the intervening values increase the original minimum depth.
These choices apply also to terms of the full list preceding a
sublist. The constants used to choose $K$ below are independent
of $\delta,\eta$ as both density exponents are bounded by $1/10$.

We estimate the crossings separately in three ranges.
Fix a sufficiently large absolute power $A_0$.
For $Z_*^{-A_0}\le r\le Z_*^{A_0}$ the union bound from
\eqref{layerone25} at height comparable to $h/(1+|k|)^2$
costs in total
\[
 C(1+\log Z_*)^C h^{-u}
       \Lambda\min(c,1)^{s(u-3)/2} B_* .
\]
For smaller $r$, at each of the at most $16$ ranks select
one term per point. In each nominal cube of that bin all
the selected points have $B_i\le4r$. By \eqref{real25}
the selected indicator has density $\lesssim r^{2-\epsilon}/n_i$
there, even when it uses several terminal classes.
Covering gives the same bound at log sides at least
$b_P+.51d_i$. The one-hit estimate \eqref{onehit24bound}
gives a total integral against these selected points of
$\min(|U_i|,r^{-10})$ of at most $Cr^{.08}(e+\mathcal F)$.
Here $\epsilon<.1$ and $n_i\ge r^{-10}$. For the part above
$r^{-10}$ sum the one-shell estimate \eqref{eq:boot24shell} on dyadic levels,
with bounded density parameter, to obtain
$Cr^{10\epsilon_1}(e+\mathcal F)$, where $\epsilon_1>0$ is its
fixed gain. The selected masses sum to at most $16e$, and each
directional energy is used at most $16$ times. Markov's inequality
and geometric summation give a loss below $e/100$ for large $A_0$.

For $r>Z_*^{A_0}$ use the union $G_{iP}$ of nominal cubes with
$b_i(Q)\ge r/4$. Then
\[
        \sum_{i,P}|G_{iP}|/n_i\lesssim_\epsilon e/r^2.
\]
Here is a local form of the scalar estimate in \eqref{scalarcut26},
with $\zeta=r^{-1}$. If $F^+_{iP}$ denotes the separate-time
energy before division by $n_i$, then
\begin{align*}
 \int_{G_{iP}}|T_{iP}|^2
 &\lesssim \zeta F^+_{iP}/n_i+
       (F^+_{iP}|G_{iP}|)^{1/2}/n_i
       +2^{-\zeta d_i}\|f_{ib}\|_2^2 .
\end{align*}
This is \eqref{scalarcut26} on each average with one band,
$G=G_{iP}$ and $\|g_b\|_2\lesssim\|f_{ib}\|_2$.
Thus summing over $i,P$ costs
\[
 C_\epsilon r^{-1}\big(\mathcal F^++\sqrt{e\mathcal F^+}\big)
       +O(Z_r^{-100}B_*).
\]
For the error keep only nodes with nonempty $G_{iP}$,
so $n_i\gtrsim r^{1/\delta}$ and $\zeta d_i\gg\sqrt{d_i}$.
Use disjoint radial bands and $O(\Lambda)$ multiplicity as before.
This proves the required smallness of the crossing terms by
Chebyshev, taking $A_0$ sufficiently large. The choices of
depth powers implicit here are finite and independent of $r$.

The noncrossing terms require larger gaps between successive
target depths. For fixed $r$, color the depths by their indices
in the fixed list modulo $K_r=\lceil C_3(1+\log_2 Z_r)\rceil$,
independently of the point and the class. Successive targets of a color have depth ratio
at least $Z_r^{C_3}$. All earlier testing levels remain available.
Put $Y=c_2 h/((1+|k|)^2K_r)$.
If the moderate crossing bound is below $e/10$, some pair of
scale and color has scalar sum exceeding $10Y$ in modulus on
a set of measure $\lambda e$ with
$\lambda\ge c_3/((1+|k|)^2 K_r)$. Otherwise summing the allocated
heights and exceptional measures contradicts the definition of
$E$ for sufficiently small $c_2,c_3$. Both $Y$ and
$1/(\lambda Y)$ are polynomially bounded in $Z_r$.

In each $g$ take as initial targets the masks of this color
satisfying \eqref{key25} and $b_i<r/4$. Thus $B_{i-1}>3r/4$ there.
Restrict to points having targets and let $t_0$ be the earliest
actual increment with $n_{t_0}\ge Z_r^K$ before the first target,
as justified above. Keep the original $B_i$ and $\varpi$.
Then $l(x)=\ell(x)+.09d_{t_0(x)}$ exceeds the log side of the
triggering mask because $b_{P_{t_0}}\le\ell+d_{t_0}/32$, while
$b_{P_{h'}}+.15d_{h'}\ge l+.06d_{h'}$ on matching earlier tests
$h'\ge t_0$.

Apply Proposition~\ref{raw25thm} with parameter $Z_r$ to the
initial targets, using \eqref{sbound25}. Bounded overlap of extended
masks controls the volume costs and gives total localized energy
$O(\mathcal F)$ up to negligible tails. For disk radius $T$ a
sufficiently large power of $Z_r$, the angular mean error of
recursive projection for \emph{any} subcollection is $\le Z_r^{-50}$
outside a set of measure $\le Z_r^{-50} e$. Indeed no projection
acts if the sum of absolute increments is at most $T$, and
otherwise the sum of projection losses is bounded by that sum
by the triangle inequality.

Since this error bound is uniform over subcollections, we may
apply the auxiliary recursion \eqref{aux25rec} once across all $g$,
with the preceding $t_0$ tags and all generating cells in
\eqref{real25}. Choose
$R$ a sufficiently large power of $Z_r$ after $T$ and apply
the auxiliary cut in each class. In \eqref{aux25large} each test
cell occurs in boundedly many initial classes, since its witness
has a later initial target, hence $B_i\le4r$, with $F_i$ fixed.

The removed sum uses the initial color masks from the first
removed target on. Apply \eqref{mlow25} to these masks jointly
over disjoint portions of each initial class, with no splitting
by auxiliary terminal values. The tag is $t_0$ and the start
is the first removed target. The admissible deposits in \eqref{aux25large} have
radii at least $2^{l(x)}$ and stay inside the first removed mask
cell. Thus
\eqref{sbound25} still gives path bound $S_r$. Ordering radii
as in Proposition~\ref{raw25thm} gives \eqref{mentry25}.
For each initial class use its original witness density and
include the localized energy, active squared cost and weighted
mask volumes in its size as in Proposition~\ref{raw25thm}.
These sizes sum to $O(Z_r^Ce)$ by \eqref{sbound25} and bounded
overlap, independently of the number of classes.
The summed error $\mathcal E$ in \eqref{aux25large} is at most
\[
 C S_r\mathcal F/T+ Z_r^{-100}e .
\]
Increasing $T$ first and then $R$ makes the exceptional measure
at threshold $Y$ below $\lambda e/10$.

Keep witnessed retained masks in each pair of classes. Their
$2^{b_P+10d_i}$-extensions still have bounded overlap. In the
auxiliary partition the strict future is fixed for nearby
witnesses and $C_{i-1}<5R/8$, $c_i\le R$, allowing boundedly
many bins of width $R/8$. Thus on a set $F$ of measure
$\gtrsim\lambda e$ we have
\[
               \left|\int V_D\,d\nu\right|>Y ,
\]
where $V_D$ is the recursively projected sum starting at the
first retained mask cell $D$. Indeed the unprojected initial
sum splits into removed and retained sums, each approximated
separately by the projection bound. The retained masks and all
successors are fixed on $D$ within the class pair. No initial
target precedes this first retained one.

Both tests of the retained sum use the same earlier cells.
Group $F$ by its two terminal classes and by $D$, say at depth $j$.
On each such path use only the earlier actual tests with
$t_0\le h'<j$ and positive increment.
Give the nominal cells $Q$ weight $\beta_Q=b_{h'}(Q)$.
The coverage is $\ge r/2$, and $\beta_Q\le4r$.
Count a cell once in its group. The total cost is
\begin{equation}\label{testcost25}
            \sum_{\rm groups}\sum_Q \beta_Q^2 |Q|/n_{h'}
                         \lesssim_\epsilon e .
\end{equation}
In fact $B_{h'}\le4r$ and $C_{h'}\le C_{j-1}<5R/8$
at its witness, so the fixed tails give boundedly many
classes of each kind. For fixed classes the first marked
ancestor strictly above $Q$ is unique by nesting, and is
the first target of any witness using this earlier cell.
By \eqref{realbound25} this gives \eqref{testcost25}.
Truncation at $r/2$ preserves coverage. For the generating
measures \eqref{aux25mark} keep the original weights.
Any doubled test tile meeting its witness group stays inside $D$
by the margin and depth gap, even for a tile from another
label. Longitudinal variation there is bounded by
$C\sum_{i\ge j}\sqrt{n_i}2^{.36d_{h'}-d_i}$ by line support and
contraction of disk projection. This is less than $2^{-d_{h'}}$
times any prescribed inverse power of $Z_r$.

The two tests also admit a common energy bound for their source
measures. Set $b=\rho^{-1}B_*/e$ and
$U=\min\{S_r b,\sqrt{\Lambda S_r b}\}+Z_r^{-60}$.
We claim
\begin{equation}\label{costenergy25}
 \sum_{\rm groups}\sum_Q
      \frac{\beta_Q^2}{n_{h'}}\iint G_Q(x)|V_D(x,v)|^2\,dx\,d\nu(v)
      \lesssim eU ,
\end{equation}
where $V_D$ is zero off $D$. The same bound holds for the integral
of $|V_D|^2$ against witness deposits at one disk position, using
fractions totaling at most $\one_F$ and normalized balls of radii
$\ge 2^{l(x)}$ inside $D$. For the smooth phased deposits in the
scalar test the error in \eqref{mlow25} is
$\lesssim S_r\mathcal F/T+Z_r^{-100}e$.

For the ordinary witness measures the active path condition
follows from \eqref{sbound25} at every marked level, after
transfer within the first small cube. For the first test
use the second measure in \eqref{aux25mark}, with mark $h'$,
distributed by $G_Q/|Q|$. Its total mass per generating cell
is comparable to the required mass. The far portion can be
truncated as in Section~\ref{sec:aux25}. The active path
estimate needs care since the full source need not belong
to the class of the witness. At any contributing marked
level $i$ with matching bin $P$, consider an original source
point $y$ before transfer. Each of its contributing earlier
marks $h'<i$ shares with its witness all strict successors.
It follows that
\[
       0\le B_i(y)-B_{h'}(y)\le4r,\qquad b_{h'}(Q)\le4r .
\]
The sum of $b_{h'}(Q)$ over the contributing marks is at most
$8r$, by starting at the earliest such mark. If $B_i(y)>8r$,
$\varpi(B_{h'}(y))\lesssim\varpi(B_i(y))$. Otherwise use the
right-endpoint bound $\int_0^{8r}\varpi$. Therefore, with
multiplicities bounded by \eqref{testcost25} and its proof,
\[
 \sum_{h'\ {\rm contributing}} b_{h'}(Q)\varpi(B_{h'}(y))
             \lesssim_\epsilon \frac{\varpi(B_i(y))}{\varpi(8r)} .
\]
Here $r\varpi(8r)$ is bounded for both $r\le1$ and $r\ge1$.
After integration on the actual part of a nominal cell this gives
an active density of at most $C b_i(Q_i)/\varpi(8r)$.
Its sum on each transferred path from the first target on is
$O(S_r)$, using the witnessing point and the fixed successors.
The squared active density cost $D$ summed over the classes
is thus $O(S_r e)$, by integration against the weights.
The same proof for the ordinary sources uses just the bound
$B_i(y)\le4r$ at the marked cells.

For the full trace use \eqref{aux25all} up to the terminal
level, where the active charge already covers the full charge.
Counting only sources whose start has been reached decreases
pre-transfer masses, and transfers preserve or decrease cell
masses from that start on. Thus \eqref{term25tr} holds with
polynomial bounds in $Z_r$ and normalization $C_\epsilon e$,
also for subsets and phases dominated by these weights.

For \eqref{mentry25} tag generating sources at $h'$ and ordinary
sources at $t_0$. Their summed original densities are dominated by
$C_\epsilon\one_E$ by \eqref{aux25mass} and the bounded multiplicities
in \eqref{testcost25}. Use the deposit estimate of
Proposition~\ref{raw25thm}, with each class's own source density.
For $G_Q/|Q|$ use dyadic dilates of $Q$ with geometrically
decaying masses and the variation bound $O(1/R_Q)$, also after
smooth truncation.
Include in each class
normalization the localized energies, active and intermediate
charges and $\sum_{i,P} n_i^{-C_4}|A^g_{iP}|$ for fixed large
$C_4$. The sum is $O(Z_r^C e)$, absorbed by increasing the
error power independently of the number of classes.

Now $|V_D|\le\min(T,\sum |U_i|)$ on the tested suffix.
The positive estimate \eqref{mpos25} gives the first bound
in $U$ by \eqref{ener25}, with localized inputs in the different
classes. Proposition~\ref{term25} gives
the second, since
\[
 \sqrt{D\mathcal F^+}+\sqrt{\Lambda D\mathcal F}
              \lesssim e\sqrt{\Lambda S_r b}.
\]
For the signed subtraction use \eqref{mlow25}, with its cap
chosen large enough as above. This proves the claims.

To see which test gives the stronger lower bound for the energy,
put
\[
              m=\rho r^2,\qquad H=1+\log Z_r .
\]
We show that
\begin{equation}\label{twolow25}
             U\gtrsim H^{-C} Y^2\max(m,m^{2/3}) .
\end{equation}
At each testing depth the log-side parameter $b_P$ is separated
by at least $\rho d_i/256$ between distinct bins. We use the
geometric estimates with $\rho/512$ throughout, allowing for integer rounding. All initial
tests have $n_{h'}\ge Z_r^K$, and the ratios between successive
testing depths are greater than two. Only the targets require
the larger ratio depending on $Z_r$.

Apply \eqref{scalartest26} with weights $\min(\beta_Q,r/2)$,
$L=r/8$ and the original lower scale $l$. The coverage is
$\ge4L$ and Section~\ref{scalar26} promotes $l$ to its
Lipschitz majorant, still giving admissible deposits.
The subtracted low frequencies cost at most
$C L(S_r\mathcal F/T+Z_r^{-100}e)$ by the preceding paragraph.
Since $S_r\lesssim Z_r^3$, $\mathcal F/e\lesssim Z_r^{41}$ and
$\lambda Y\gtrsim H^{-6}$, this is a small fraction of $LY|F|$.
The common high-pass square inequality and \eqref{costenergy25}
then imply
\[
        rY|F|\lesssim(\rho^{-1}|F|eU)^{1/2},
        \qquad U\gtrsim\lambda mY^2 .
\]
This proves \eqref{twolow25} for $m\ge1$.

For $m<1$ we need the angular distribution of the retained sum.
Use $|\int V_D\,d\nu|>Y$ and $|V_D|\le T$.
The part where $|V_D|\le Y/2$ contributes at most $Y/2$.
The remaining moduli are covered by $O(H)$ dyadic intervals.
Consequently there are a common $t\in[Y/2,2T]$ and subsets
of our groups of total volume $\gtrsim\lambda e/H$ such that
at all their points
\[
         \nu\{v:|V_D(x,v)|\ge t/2\}\ge z,
         \qquad z=c_4Y/(Ht) .
\]
Choose $c_4$ small enough for Theorem~\ref{joint26}. Then $z\ge Z_r^{-C}$ and
$J=\lceil1000(1+\log_2(1/z))\rceil\lesssim H$.
Since $1/\rho\le Z_r$, taking $K$ sufficiently large ensures
$n_{h'}\ge((\rho/512)z)^{-10^4(1+s)}$.

Apply Theorem~\ref{joint26} in each group at height $t/2$ with
$L=r/2$, $X=|V_D|$ and the original $l$. On the doubled roots,
contained in $D$, the oscillation is less than $2^{-d_{h'}}t/2$.
Use the fiber profiles and \eqref{dens:lift} of Section~\ref{raw25}.
At each radius position the valid fractions sum to at most one,
and the balls of radius $20a$ stay in $D$ with $a\ge2^{l(x)}$.
The witness estimate following \eqref{costenergy25} thus bounds
the integrated disk cost by $O(eU)$, including the oscillation
error. At threshold
\[
                 B_0=C_5 J^2 H U/\lambda ,
\]
the exceptional volume is $O(J^2eU/B_0)$ by the same Markov bound.
For large $C_5$ the volume with sufficient passing mass remains
$\gtrsim\lambda e/H$. If $tz$ exceeds a sufficiently large constant
times $J^6\sqrt{B_0}$, then \eqref{jointstrong26} and \eqref{testcost25} give
\[
    \frac{\lambda e}{H}
       \lesssim \rho^{-1} J^C\frac{e}{r^2}
                        \left(\frac{\sqrt{B_0}}{tz}\right)^3 .
\]
Since $tz=c_4Y/H$ and $\lambda\gtrsim H^{-3}$, this gives
$U\gtrsim H^{-C}m^{2/3}Y^2$. In the other case the definition
of $B_0$ already gives $U\gtrsim H^{-C}Y^2$.
This proves \eqref{twolow25}. The term $Z_r^{-60}$ in $U$ is
absorbed by increasing the fixed lower bound on $Z$,
since $m\ge Z_r^{-3}$ and $Y\gtrsim H^{-3}$.
For bounded smaller $Z$ one can use a fixed larger base in
the minimum depth hypotheses and adjust the constants.

It remains to recover the desired exponent of the height uniformly
in the scale. Put $a=v_2/2-1\in(0,1/2)$ and $M_m=\max(m,m^{2/3})$.
The minimum in the definition of $U$ yields both
$S_r b\gtrsim H^{-C}Y^2 M_m$ and
$S_r b\gtrsim H^{-C}\Lambda^{-1}Y^4 M_m^2$.
Take their geometric mean with weights $1-a,a$. Since
$Y\gtrsim h H^{-3}$, $b=\rho^{-1}B_*/e$ and
$S_r\lesssim r^2(r+r^{-1})^\epsilon$, we obtain
\[
 \frac{B_*}{e}
  \gtrsim H^{-C}\rho^2 h^{v_2}\Lambda^{1-v_2/2}
      (r+r^{-1})^{-\epsilon}
 \begin{cases}
      m^{v_2/3-1},&m\le1,\\
      m^{v_2/2-1},&m\ge1 .
 \end{cases}
\]
Now $r+r^{-1}\le\rho^{-1/2}(m^{1/2}+m^{-1/2})$ and
$H\lesssim1+\log Z_*+|\log m|$. Choose
$\epsilon/2<\min(1/10,1-v_2/3,v_2/2-1)$.
The powers left at zero and infinity absorb the logarithms
of $m$. We conclude that
\[
  e\lesssim (1+\log Z_*)^C \rho^{-21/10}
                  \Lambda^{v_2/2-1}h^{-v_2} B_*.
\]
When moderate crossings alone pay for a fixed fraction of $e$,
their estimate above is bounded by the second term of
\eqref{nonmax25}, since $h\ge1$, $\min(c,1)\le1$ and $u>v_2$.
This proves \eqref{nonmax25}.

We finish by checking that the choices above are compatible.
Fix $s,v_2,u$ first, then $\epsilon$ and the fixed exponents
in the raw estimate. In particular the local exponents
$\eta_{\rm raw},\delta_{\rm raw}$ in Section~\ref{raw25}
are chosen for a fixed sparsity exponent $1/2$. They are
independent of the density exponents $\eta,\delta$ used in this
section. Use polynomial bounds in $Z_r$ for the
initial data, the needed accuracy and $1/(\lambda Y)$.
Choose a sufficiently high power for $T$ in the raw and signed
comparisons, then a power for $R$ in the auxiliary cut.
With these fixed, choose the error powers in the comparisons,
the number of colors through $C_3$ and the lower depth power
$K$ large enough for the tests. Multiplying $K_r$ by a fixed
constant only changes constants in the lower bounds for
$\lambda,Y$. All powers required at this stage can use
$n_i^{1+1/10}$ as the volume factor and the fixed sparse
exponents of the comparison lemmas. Next choose the density
exponents $\eta,\delta$ sufficiently small for the depth
selection, respecting also the upper limits in the sparse
estimates. Finally increase $C_*$ and the fixed lower bound
for $Z$. The supplementary coefficient in $\mathcal B$ may
use any one fixed positive exponent independent of these
density choices.

The geometric and single-cube estimates in
Sections~\ref{extra25} and~\ref{sec:sup26} complete the proof
of Lemma~\ref{lem:fixed}.

\section{A joint geometric estimate for the two density ranges}\label{extra25}

How large can a set be if many directions give a large value
at each of its points? On suitable cubes the truncated values
for each direction are nearly constant along lines parallel to it.
A level set in the perpendicular plane thus gives rise to a
cylinder, and we must estimate how much these cylinders overlap.

The arguments in Sections~\ref{raw25} and~\ref{join25} require
two bounds with the same choice of cubes and radii.
Lemma~\ref{area26lem} suffices when the density is small compared
with $(tz)^2$. Near that threshold we use the agreement of the
profiles on different cubes to gain a power of $z$ in
Lemma~\ref{gain26lem}. The final part of this section selects
the cubes and radii for both estimates.

\begin{theorem}[The two geometric tests]\label{joint26}
Fix $1<s<6/5$ and a probability $\nu$ with logarithmic moment
of order $s$ bounded by $C_s$. In this section $\log$ means
$\log_2$. Let $0<z<z_0(s,C_s)$,
$J=\lceil1000(1+\log(1/z))\rceil$, and $0<\rho\le1$.
Take finitely many depths $d_h$ increasing by at least a
factor two and $n_h=d_h^s\ge(\rho z)^{-10^4(1+s)}$.
At depth $h$, take a list of $b$ separated by at least $\rho d_h$,
and cubes $Q$ of log side $\lfloor b+d_h/2\rfloor$ with bounded
overlap at fixed $(h,b)$. Write
\[
 \mathcal D=\sum_{h,b,Q}\beta_Q^2 |Q|/n_h,\qquad \beta_Q\ge0.
\]
For a bounded measurable set $F$ let $l:F\to\R$ be measurable.
Assume for $L>0$ that
\[
 \sum_{h,b,Q:\,b+.15d_h\ge l(x)+.01d_h}
       \beta_Q\one_Q(x)\ge L\quad(x\in F).
\]
Then one can select a finite family of roots $S$ with weights
$\eta_S$, each associated to an original $(h,b)$, log side
$p_S\in[b+.14d_h,b+.36d_h]$, and a list of at most $2J$
radii in $(0,2^{p_S}/100]$. One has $\sum_S\eta_S\one_S\le1$.
At $x\in F$ a root is called valid if it contains $x$ with
boundary distance at least $z2^{p_S}$ and all its radii
are at least $2^{l(x)}$. Outside a set of measure at most
$|F|/4$ the valid mass is at least $1-10^{-11}/J$.

Use a height $t>0$ and common values $X(x,v)\ge0$. Let $F_0$
be any measurable subset of the points of $F$ at which
$\nu\{v:X(x,v)\ge t\}\ge z$ and the valid roots satisfying the
following two conditions have total mass at least $1-10^{-10}/J$.
First, on such a root the planar functions $X_{Sv}\ge0$ satisfy
\[
 \big|\min(1,X_{Sv}(\pi_v y)/t)-\min(1,X(y,v)/t)\big|
        \le 2^{-d_h}\qquad(y\in S).
\]
Second, for every one of its prescribed radii $a$,
\[
 a^{-2}\int\!\int_{|u-\pi_v x|\le10a}
      X_{Sv}(u)^2\,du\,d\nu(v)\le H .
\]
Fix measurable data and representatives. In particular, each
$(S,v)$ uses one profile throughout its plane.
The constants may depend on $s$, the moment bound and the
fixed overlap bound for the original cubes. They are independent
of the test lists. Each estimate holds in its indicated regime.
\begin{align}
 |F_0|&\lesssim \rho^{-1}J^C\frac{\mathcal D}{L^2}
             z^{10^{-12}}\frac{H}{(tz)^2}
       &&\text{if } H/t^2\le z^{2-10^{-14}},\label{jointweak26}\\
 |F_0|&\lesssim \rho^{-1}J^C\frac{\mathcal D}{L^2}
             \left(\frac{\sqrt H}{tz}\right)^3
       &&\text{if } tz\ge C J^6\sqrt H .\label{jointstrong26}
\end{align}
\end{theorem}

We begin with a projection estimate common to both arguments.
Parameters such as $L,H,z$ are local to each argument.
Let $v_1,\ldots,v_m$ be unit vectors, $\pi_i$ the orthogonal
projection onto $v_i^\perp$, and $T$ a cube of side $R_T$
and weight $\eta_T>0$.

To track the different scales, index the tests by layers
$(h,j)$ with effective depth $D=D_{hj}$.
For each $j\ge0$ the depths increase by factors of at least two
in $h$. The original tests use only $j=0$. At each layer assume
that distinct log sides have spacing at least $c\rho D\ge1$,
$0<\rho\le1$, and that the cubes of any one side have bounded
overlap. Write
\[
  r_T=2^{-\varepsilon D},\qquad
  K_T=C_s m (1+j)^2\rho^{-1}\varepsilon^{-s}D^{-s},
  \qquad 0<\varepsilon\le1,\quad \varepsilon D\ge100 .
\]
Take a transverse radius $p_T\le r_T^{16}R_T$ common to
tests of one layer and side. Retiling by a fixed factor per
layer is allowed if the new sides, overlaps and radii meet
these conditions. Assume
\[
 \sup_{|\omega|=1}\sum_{i=1}^m
   \min\{M,\log(1/|v_i\cdot\omega|)\}^{s}\le C m,
 \qquad s>1 ,
\]
where $M$ exceeds the depths and log-side ranges of all retilings.

Take an invertible linear map $B$ with singular values in
$[\lambda,1]$, $\lambda\ge(\max_T r_T)^6$. Put
$w_i=Bv_i/|Bv_i|$, and let $\pi'_i$ project onto $w_i^\perp$.
Use one dyadic grid in the transformed coordinates. For each $T$
retain the cubes $D'$ of side
$S_T\in[2^{-15},2^{-14}]\lambda R_T$ meeting $B(T/2)$,
choosing the same dyadic side for equal $R_T$.
Then $1000D'\subset BT$ since the inverse image of this
dilate lies within distance $1001\sqrt3\,S_T/\lambda<R_T/4$
of a point of $T/2$. In particular for a given $T$
the sum of the volumes of the retained cubes is at most
$|\det B|\,|T|$. Their $1000$-fold dilates have bounded
overlap for this $T$, hence also for any fixed layer and side.
If $\sum_T\eta_T\one_T\le AL$, then
\begin{equation}\label{gov25}
    \sum_{T,D'}\eta_T\one_{1000D'}\lesssim AL .
\end{equation}

On each such cube we average in the transformed directions.
Choose a smooth nonnegative $\phi$ equal to one on $[-100,100]$
and supported in $[-200,200]$. For $G\in L^2(\R^3)$ and $z\in w_i^\perp$
write
\[
 u_{i,D'}(z)=S_T^{-1}\int_{\R}G(z+\tau w_i)
       \phi((\tau-x_{D'}\cdot w_i)/S_T)\,d\tau ,
\]
where $x_{D'}$ is the center of $D'$. Let $P_{i,T}$ denote
convolution in that plane by a smooth probability kernel supported
in the disk of radius $p_T$, obtained by dilation of a fixed
radial function. Then
\begin{equation}\label{gproj25}
 \sum_{T,D',i}K_T^{-1}\int_{10D'}
 |(1-P_{i,T})u_{i,D'}(\pi_i' y)|^2\,dy\lesssim\|G\|_2^2 .
\end{equation}
The associated band count is
\[
 \sup_{|\omega|=1}\sum_{h,j}K_{hj}^{-1}
    \#\{i:|v_i\cdot\omega|\le 2^{-\varepsilon D_{hj}}\}\le1 ,
\]
with $K_{hj}$ the common cost at that layer, on taking $C_s$
large enough. In fact for fixed $i,j$ the sum of $D_{hj}^s$
over contributing $h$ is bounded by a constant times
$\varepsilon^{-s}\min\{M,\log(1/|v_i\cdot\omega|)\}^s$.
In particular the count at the largest width is at most $\max_T K_T$.

To prove \eqref{gproj25}, vary $x_{D'}\cdot w_i$ in the
line average, calling the result after transverse subtraction
$F(z+aw_i)$ for center $a$. At $y\in 10D'$, one-dimensional
Sobolev bounds the integrand by the mean of
$C(|F|^2+S_T^2|\partial_{w_i}F|^2)(y+tw_i)$ over $|t|\le20S_T$.
Integrate in $y$, summing at each layer and side before averaging
in $t$. Bounded overlap gives the two full squared norms, whose
multipliers are bounded by
\[
 C\min(1,p_T|\xi|)(1+S_T|w_i\cdot\xi|)^{-2}.
\]
For $\xi\ne0$ set $\omega=B^{\mathsf T}\xi/|B^{\mathsf T}\xi|$,
$a_i=\min\{M,\log(1/|v_i\cdot\omega|)\}$.
When $a_i<M$ one has $b_i=|w_i\cdot\xi|/|\xi|\ge\lambda2^{-a_i}$.
Writing $x=\lambda R_T b_i|\xi|$ and
$q=r_T^{16}/(\lambda b_i)$, the bound becomes
$C\min(1,qx)(1+x)^{-2}$. If $a_i\le\varepsilon D$ and $a_i<M$,
then $q\le r_T^3$. Summing the squares in distinct sides
costs $O(r_T^6)$ by the two geometric tails in $x$.
For $a_i>\varepsilon D$ and $a_i<M$ the portion
$q^{-1}\le x\le1$, when present, has
$O(1+a_i/(\rho D))$ sides since $\log q\le a_i$.
Outside it the sum of squares is bounded by a constant, using
the same geometric estimate if $q<1$. At $a_i=M$ the total
number of sides is itself $O(1+M/(\rho D))$.
At fixed $j$ we have
\begin{align*}
 \sum_h D_{hj}^s 2^{-6\varepsilon D_{hj}}&\lesssim_s\varepsilon^{-s},\\
 \sum_{h:\,\varepsilon D_{hj}\le a_i}
     D_{hj}^s\left(1+\frac{a_i}{\rho D_{hj}}\right)
   &\lesssim_s\rho^{-1}\varepsilon^{-s}a_i^s .
\end{align*}
The second summation uses $s>1$. Divide by the costs as in
\eqref{gproj25}, sum over $i$ using the truncated moment at the
single normal $\omega$, and sum $(1+j)^{-2}$. This proves
\eqref{gproj25} by Plancherel. The projection proof works also
for any other fixed smooth compactly supported longitudinal
cutoff and an untransformed family of cubes with $S_T=R_T$,
using the identity map and the assumed equal-side overlap.

The projection estimate controls how much volume we lose when
selecting cubes along each fiber. In the transformed grid take
disjoint dyadic stops $P$ of side
$\ell_P$ and center $y_P$. Set $g=\sum_P(1+|\cdot-y_P|/\ell_P)^{-10}$,
so $\|g\|_1+\|g\|_2^2\lesssim\sum_P|P|$ by disjointness and maximal
function duality. Fix $T,i$, write $D=D'$, $s_T=S_T$, $p=p_T$,
$\pi'=\pi'_i$ and use $G=g$ in $u=u_{i,D}$. Throughout, $cD$ and
$c\pi'D$ denote concentric dilates. For $0<d\le p$ and $b_T>0$
we select stops among $P\subset D$ with $\ell_P<d$ so that
\begin{equation}\label{fiberloss28}
 \sum_{\rm discarded}|P|\lesssim b_T^{-1}
  \int_{10D}|(1-P_{i,T})u(\pi'y)|^2\,dy .
\end{equation}
If $f\ge0$ on $w_i^\perp$ has average $\lesssim h_i$ on disks
of radius at least $p$, then
\begin{align}\label{fiber28}
 &\sum_{\rm retained}\ell_P\int f(z)
    (1+|z-\pi'y_P|/\ell_P)^{-100}\,dz \notag\\
 &\qquad\lesssim s_T b_T\int_{10\pi'D} f
                    + h_i\int_{1000D}g .
\end{align}

Put $L_D=M_p*(u\one_{50\pi'D})$ with
$M_p(z)=C p^{-2}(1+|z|/p)^{-10}$ dominating the kernel of
$P_{i,T}$. Let $g_P^*$ be the line average defining $u$ with
only terms $P'\subset D$, $\ell_P\le\ell_{P'}<d$ in $g$.
Retain $P$ if $g_P^*(\pi'y_P)\le C_1(b_T+L_D(\pi'y_P))$.
Translating by $R$ changes the two functions by factors at most
$(1+|R|/\ell_P)^{10}$ and $(1+|R|/p)^{10}$ respectively.
Since $L_D\ge|P_{i,T}u|$ on $\pi'D$, failure implies
$u>2(b_T+|P_{i,T}u|)$ throughout $\pi'P$ for large fixed $C_1$.
On this exceptional set $Z\subset\pi'D$,
$u\lesssim b_T^{-1}|(1-P_{i,T})u|^2$. Disjointness and
$g\gtrsim1$ on the stops bound the discarded volume by
$C s_T\int_Z u$, proving \eqref{fiberloss28} by the fiber lengths
$\gtrsim s_T$ in $10D$ above $\pi'D$.

For $z\in10\pi'D$ and $P'\subset D$, the $P'$ term in $u$
is comparable to
$(\ell_{P'}/s_T)(1+|z-\pi'y_{P'}|/\ell_{P'})^{-9}$
by integration on the plateau of the cutoff. Group retained
$P$ by $1+|z-\pi'y_P|/\ell_P\in[2^j,2^{j+1})$.
At a smallest side in any finite subsum of this group,
$g_P^*(z)\lesssim 2^{20j}(b_T+L_D(z))$ by the translation bounds.
Thus the sum of the corresponding $\ell_{P'}$ is
$O(s_T2^{29j}(b_T+L_D(z)))$. Multiply by $2^{-100j}$, sum,
and use monotone convergence. The $L_D$ integral against $s_T f$
costs $\lesssim h_i\int_{1000D}g$ since $M_p*f\lesssim h_i$
by annular summation and the cutoffs keep the input in $1000D$.
Outside $10\pi'D$, the same disk bound on annuli of radii
$\gtrsim s_T\gg p$ costs $O(h_i\sum_{P\subset D}|P|)$, proving
\eqref{fiber28}.

We use this selection to bound the set of points with many hits
in each of three transverse groups. Take disjoint lists
$I_1,I_2,I_3$ satisfying
\[
 |\det(w_{i_1},w_{i_2},w_{i_3})|\ge\kappa>0
         \qquad (i_a\in I_a).
\]
Write $I=I_1\cup I_2\cup I_3$.
Let $U_{Ti}\subset v_i^\perp$ have density at most $h_i$
in every disk of radius $p_T$. Set
\[
 H_0=\sum_{i\in I}h_i,\qquad
 \mathcal M_0=\sum_T\eta_T^2 K_T R_T\sum_{i\in I}|U_{Ti}|.
\]
Assume $\sum_T\eta_T\one_T\le AL$ with $A\ge1$. At each
$x\in E$ take measurable weights
$0\le c_T(x)\le\eta_T\one_{T/2}(x)$ of sum $L>0$.
In each list suppose there are at least $t>0$ directions
at $x$ for which the total weight of tests with
$\pi_i x\in U_{Ti}$ is at least $.99L$. If
$A H_0\le c_\kappa t$ for a sufficiently small constant,
then
\begin{equation}\label{gcost25}
 |E|\lesssim_\kappa
 \frac{\sqrt{A H_0}}{L^2 t^{5/2}}
 \min\left\{\mathcal M_0,\ H_0\sum_T\eta_T^2 K_T|T|\right\}.
\end{equation}
Put $E'=BE$, $B_i=\pi_i'B|_{v_i^\perp}$ and
$U'_{Ti}=B_iU_{Ti}$. Then $\pi_i' B=B_i\pi_i$, and
the singular values of $B_i$ lie in $[\lambda,1]$ by taking
distances from the lines. The preimage of a disk of radius
$p_T$ is an ellipse with both semiaxes at least $p_T$, coverable
by disks of that radius of comparable total area. Hence $U'_{Ti}$
has density $O(h_i)$ on disks of radius $p_T$ or larger.

For planar $V_i\subset w_i^\perp$ the volume where each list
has at least $u$ hits $\pi'_iy\in V_i$ is at most
$C_\kappa u^{-3/2}(\sum_{i\in I}|V_i|)^{3/2}$
by Guth's multilinear Kakeya theorem~\mbox{\cite[Theorem~1.3]{Guth}}.
Indeed, approximate the $V_i$ of finite area by unions of
disjoint grid squares of side $l$. Cover each column by a cylinder
of radius $2l$ and dilate to unit radius. The volume factor $l^3$
cancels the three square roots of $l^{-2}$ in the counts.
Repeated cylinders may have their centers perturbed by $l/4$.
Pass to the limit by almost everywhere convergence along a
subsequence, Fubini and Fatou.

On the tile $D'$ of a test $T$ take $E_{T,D'}\subset E'\cap D'$
where each list has at least $t/2$ hits of $U'_{Ti}$.
The weighted sum $\sum_{T,D'}\eta_T |E_{T,D'}|$ is at least
$.9 L|E'|$. Indeed in each list the average missing fraction
of the specified directions under $c_T/L$ is at most $.01$,
so at most $.02$ of the weight has fewer than half the hits.
Each contributing $T/2$ is covered by its tiles after transformation.
For every cube $P\subset D'$ of side at least $p_T$, restricting
the profiles to $\pi'_iP$ in the preceding volume bound gives
\[
 |E_{T,D'}\cap P|\lesssim_\kappa (H_0/t)^{3/2}|P|.
\]
We may assume $H_0>0$, since null profiles lift to null sets.
Stop on the maximal dyadic cubes $P$ of $E'$-density greater than
$a=C_1(AH_0/t)^{3/2}<1$. They cover $E'$ up to null sets,
have density at most $8a$, and satisfy $\sum_P|P|\le |E'|/a$.
Discard incidences with $\ell(P)\ge p_T$, writing $\ell$ for
side length. By nesting the smaller of $P,D'$ has side at least
$p_T$, since $p_T\ll S_T$. Applying the last bound there and
using \eqref{gov25} gives loss at most
$C_\kappa (H_0/t)^{3/2}AL|E'|/a$. This is at most $.1 L|E'|$
for large $C_1$.

For $P\subset D'$ of side below $p_T$, apply \eqref{fiberloss28}
with $d=p_T$ and $b_T=C_2\eta_T K_T/(Lt)$. Discard the $i$-hit
on each failed stop. Each lost volume has weight $\eta_T$
and density at most $8a$. Since $\eta_T/b_T=Lt/(C_2 K_T)$,
\eqref{gproj25} gives total loss
$\lesssim a Lt\|g\|_2^2/C_2\lesssim Lt|E'|/C_2$.
For large $C_2$ we still have weighted volume $\gtrsim L|E'|$
where every list retains at least $t/4$ hits.

On each stop interpolate the trivial bound $8a|P|$ and
the multilinear bound on the retained $U'_{Ti}\cap\pi'_iP$
with powers $1/3,2/3$. The resulting bound is
$C_\kappa a^{1/3}\ell_P/t$ times the sum of these planar areas.
Since the weight in \eqref{fiber28} is bounded below on $\pi'_iP$,
that estimate with $f=\one_{U'_{Ti}}$ gives
\[
 L|E'|\lesssim_\kappa\frac{a^{1/3}}t
 \sum_{T,D',i\in I}\eta_T\left(
 S_T b_T |U'_{Ti}\cap10\pi'_iD'|+h_i\int_{1000D'}g\right).
\]
By \eqref{gov25} the second term costs
$C_\kappa a^{-2/3} A H_0 L|E'|/t$, absorbed for large $C_1$.
For the first count the $10D'$ meeting a transformed
line. Their intersections with that line lie in a segment of
length at most $\sqrt3 |Bv_i|R_T$, by pulling back to $T$.
Such a segment meets at most $C(1+|Bv_i|R_T/S_T)$ dilates
by covering it with balls of radius $S_T$ and using packing.
Since $S_T\le |Bv_i|R_T$ and
$|\det B|=|Bv_i||\det B_i|$, this yields
\begin{equation}\label{eq:geometric-line-charge}
\sum_{D'\ {\rm from}\ T} S_T |U'_{Ti}\cap10\pi'_iD'|
       \lesssim |\det B| R_T |U_{Ti}|.
\end{equation}
The determinant identity follows by expanding in orthonormal
bases with final vectors $v_i$ and $w_i$. Substitution of $b_T$,
division by $L|\det B|$, and $a^{1/3}=C_1^{1/3}\sqrt{AH_0/t}$
give the area bound. Restricting each $U_{Ti}$ to $\pi_i(T/2)$
preserves the required hits, and disk covering then gives
$|U_{Ti}|\lesssim h_i R_T^2$, proving \eqref{gcost25}.

The next two lemmas dispense with the assumption of three given
transverse groups. Write $r=\max_T r_T$, $K=\max_T K_T$. On restriction to a
sublist of directions of size $m'$ use $m'$ in the incidence
estimates, retaining the original $K_T,r,K$. On restricting
the tiles we may likewise keep the original upper bounds $r,K$. Indeed
\eqref{gproj25} and the band count
$\sup_\omega\#\{i:|v_i\cdot\omega|\le r\}\le K$
are inherited by positivity. Integrating the latter gives
$m'r\le K$. Thus $r\le C^{-20/19}$ in any nonempty problem
at threshold $b\ge C(m')^{1/20}K^{19/20}$.
\begin{lemma}[Area and volume]\label{area26lem}
Take $m$ directions and tiles as above with
$\sum_T\eta_T\one_T\le A L$, $A\ge1$. For each $i,T$ let $f_{Ti}$
be a planar indicator of density at most $h_i$ in every disk
of radius $p_T$ as in \eqref{gproj25}. Set $H=\sum_i h_i$.
At $x\in E$ take one measurable choice of coefficients
$0\le c_T(x)\le\eta_T\one_{T/2}(x)$ of sum $L$.
For at least $b$ indices require
$\sum_T c_T(x) f_{Ti}(\pi_i x)\ge .99 L$. If
\[
 C\sqrt A\big(\sqrt{mH}+m^{1/20}K^{19/20}\big)\le b\le m ,
\]
then
\begin{equation}\label{area26}
 |E|\lesssim \frac{\sqrt{A m H}}{L^2 b^3}
  \min\left\{\sum_{T,i}\eta_T^2K_T R_T\int f_{Ti},
                H\sum_T\eta_T^2 K_T |T|\right\}.
\end{equation}
\end{lemma}
For the next estimate set $\rho_T=r_T^{32}R_T$ and allow
\[
 0<\delta_T\le r_T^{100}R_T,\qquad 0<d_T\le r_T^{100}\delta_T,
\]
constant at each layer and side. Keeping the individual planar
areas gives (G1) in Section~\ref{single26}.
\begin{lemma}[Compatible profiles]\label{gain26lem}
Let $\sum_T\eta_T\one_T\le A$, $A\ge1$.
Take functions $f_{Ti}, f^0_{Ti}\in[0,1]$ on $v_i^\perp$
whose measurable nonzero sets (called supports below) have density at most $h_i$ in every disk of
radius $\delta_T,d_T$ respectively. Restrict both to the
disk of radius $R_T$ about the projected tile center.
Let $0\le F_i\le1$ be functions on $\R^3$ common to all tiles.
Suppose the following hold on a measurable event $E$.
\begin{enumerate}
\item There is a common measurable choice
$0\le c_T(x)\le\eta_T\one_{T/4}(x)$ with sum one and
\[
 \sum_{T:d_T\ge u}|c_T(x)-c_T(y)|\le10^{-6}
       \quad(x,y\in E,\ u>0,\ |x-y|\le r^{-40}u).
\]
\item For each $x\in E$ there are at least $k$ directions $i$,
each satisfying on tests of $c_T(x)$-mass at least $1-10^{-6}$
\[
 f_{Ti}(\pi_i x)=f^0_{Ti}(\pi_i x)=1,\quad
 |f_{Ti}(\pi_i y)-F_i(y)|\le r^{10}\quad(|y-x|\le\delta_T).
\]
\end{enumerate}
Set $z=k/m$, $H=\sum_i h_i$ and $\sigma=10^{-12}$.
If $z>0$ is sufficiently small and
\[
 A\le z^{-10^{-15}},\quad H\le z^{-2\sigma} k^2/m,\quad
 K/m\le z^{2-\sigma},\quad r\le z^{19/10},
\]
then
\begin{equation}\label{gain26}
 |E|\lesssim z^{10^{-11}}\mathcal A,\qquad
 \mathcal A=k^{-2}\sum_{T,i}\eta_T^2 K_T R_T
                   |\{f_{Ti}\ne0\}|.
\end{equation}
\end{lemma}

Both lemmas use the direction hypotheses only through the strip
count and \eqref{gproj25}, including its untransformed form and
the retiling specified below. By disk covering,
$\mathcal A\lesssim k^{-2} H\sum_T\eta_T^2 K_T|T|$.
Only the first profile enters the area cost.

Both proofs begin with the same angular selection. At each
point choose the specified number of hits, rounding up
in a fixed order. Restrictions to sublists preserve their
properties with the same $c_T$. Use the stronger common hits
in Lemma~\ref{gain26lem}, retaining ordinary support hits when
applying Lemma~\ref{area26lem}. All angular choices can be fixed
for each of the finitely many index patterns before taking
measurable unions. To check measurability of the closed-ball
test, the centers whose $\delta_T$-balls meet a failure set $N$
lie between its open and closed $\delta_T$-neighborhoods. The
difference is null by the density theorem, since at distance
$\delta_T$ from $N$ one finds an interior ball of radius
$\epsilon/4$ within distance $\epsilon$ by moving $\epsilon/2$
toward a nearest point of $\overline N$, $0<\epsilon<\delta_T$.

To separate the directions into two lists, let $n$
be the current angular list size,
$p_i$ its probability weights with $p_i\ge 1/(3n)$, and $b$ the
hit threshold. Thus $b=k$ in the rare fraction argument.
Write $\Gamma$ for the horizontal partition size, fixed and
small in the induction, and equal to $\gamma_0$ in the rare
fraction argument. In both cases $K\ll \Gamma b$ with an
arbitrarily small constant by the respective hypotheses.
In finitely many fixed orthogonal frames orient the directions
up to sign so that in one of the frames $\gtrsim b$ hits
lie in an affine chart $(1,x,u)$, $|x|,|u|\le2$.
For each frame a single generic small rotation in $(x,u)$
separates different points by their first coordinates, with
the bounds enlarged to three. Every remaining tie consists
of at most $K$ indices. The ties of total probability exceeding
$\Gamma$ cost in all at most $K/\Gamma$ hits in this frame.
Partition the other ties, in order, ending an interval upon
accumulating probability $\Gamma$ and allowing a shorter
last interval. There are $O(1/\Gamma)$ intervals, of individual
probability at most $2\Gamma$ and summed squares $O(\Gamma)$.

Charge separately an interval containing at least $\eta b$
hits, fixing small $\eta>0$ before $\Gamma$. Intervals
with fewer than $c\Gamma b$ hits for small fixed $c$ account
for less than half
the hits remaining in the frame. Thus, with $\epsilon=10^{-12}$,
at least $10\epsilon^{-2}$ intervals are active by the choice
of $\eta$. Pick one $X$ of shortest horizontal length and
one $Y$ at distance at least $2\epsilon^{-2}$ times that length,
using the intervening active intervals on the more populated
side. Each active interval has length greater than $r$, since
the strip $|x-x_0|\le r$ is contained in the band with normal
proportional to $(-x_0,1,0)$ and the hit count exceeds $K$.
For $x_0$ the midpoint of $X$, set $D=\epsilon\,\operatorname{dist}(x_0,Y)$,
$t=(x-x_0)/D$. Then $D\gtrsim r$, $D\le 10$ and
\[
 |t_i|\le\epsilon\quad(i\in X),\qquad
 |1/t_i|\le\epsilon\quad(i\in Y).
\]
These coordinates are fixed for each pair, regardless of
which interval has larger mass.
For $q=(c_0,b_0)$ in the parameter plane use the residuals
\[
 L_i(q)=c_0+t_i b_0-u_i\quad(i\in X),\qquad
 L_i(q)=b_0+(c_0-u_i)/t_i\quad(i\in Y).
\]
Since the matrix has diagonal one and off-diagonal entries
bounded by $\epsilon$, opposite lines meet at a bounded point
within $4h$ of $q$ if both residuals are $\le h$ in modulus.
Each residual is $2$-Lipschitz. Place mass $p_i p_j$ at each
such intersection, adding coincidences. Writing $\nu$ for this
measure and $P_X(q,h),P_Y(q,h)$ for the strip probabilities
$|L_i(q)|\le h$, we have
\[
 \nu(\R^2)\le1,\qquad
 \nu(B(q,5h))\ge P_X(q,h)P_Y(q,h).
\]

Temporarily replace the two probability lists by the uniform
probabilities on the selected hits in $X$ and $Y$, respectively.
For this probability of intersections take the smallest dyadic
$h_N$ for which a ball has mass at least $.9$. For $i\in X$,
$|L_i(q)|\le r$ implies membership in the original width-$r$
band with normal proportional to
$(-c_0+b_0x_0/D,-b_0/D,1)$. Its norm before normalization
is at least one. Thus a ball of radius at most $r/2$ has
probability at most $K/\#\{\text{selected hits in }X\}<.9$.
This proves existence and $r/2<h_N\lesssim1$.
Cover the witnessing ball by a bounded number of balls of
radius $10^{-9}h_N$. One of their centers $q$ captures a
fixed positive fraction of the probability at this radius.
Consequently each list has $\gtrsim\Gamma b$ selected hits
with $|L_i(q)|\le10^{-8}h_N$. The full pair of lists also has
$\gtrsim\Gamma b$ selected hits with $|L_i(q)|>h_N/16$.
Otherwise at least $.98$ of each hit list would have residual
at most $h_N/16$ and a ball of radius $h_N/2$ would contain
at least $.98^2>.9$ of the intersection probability.
In all counting below return to the original probabilities
$p_i$ and measure $\nu$.

Group the far hits by the size of the residual. Let $h_j=2^{-j}$, using
$h_N\le h_j\le C$ with a fixed
large upper bound covering every far hit by one of the shells
$h_j/16<|L_i(q)|\le h_j/8$. At each such $j$ round
$P_X(q,h_j),P_Y(q,h_j)$ up to dyadic numbers. Record the
ordered pair in the original order, writing $U\ge V$ for
the larger and smaller entries, with any tie broken in a
fixed way. Each ordered bin consists of consecutive indices
$s,\ldots,t$ by monotonicity. We have $V\gtrsim\Gamma b/n$.
A selected bin gives near hits with
$|L_i(q)|\le10^{-8}h_t$ in both families and its far hits obey
\[
 h_t/16<|L_i(q)|\le h_s/8.
\]
For the induction put $z_0=b/n$, $B_0=1+V/z_0$ and $R=U/V$.
There is a bin with at least $\sigma b$ far hits,
$\sigma=c_2(B_0R)^{-1/100}$, since the sum of these fractions
over the two orders and dyadic $V\gtrsim\Gamma z_0$, $R\ge1$
is at most $C_\Gamma c_2$. Here $\Gamma$ is fixed.
For the rare fraction argument let $h_*$ be the smallest
dyadic $h$ at which the larger of $P_X(q,h),P_Y(q,h)$
is at least $w$. Use zero if every radius qualifies and
infinity if none does. If $h_N\ge h_*$ the number
of ordered bins is $O((1+|\log w|)^2)$ since
$V\gtrsim\gamma_0 z$, $z=k/m$ and $(w/2)^{400}<z\le w^{400}$.
Thus some bin supplies at least $\gamma_0^2 k$ far hits
for small $w$, using $\gamma_0(1+|\log w|)^2=o(1)$.
In this case $U\ge w$ by monotonicity.

The count in a single bin must be uniform in the number of
radii. For this purpose we arrange the centers in a tree,
allowing one of the strip masses to jump.
For each fixed bin let the selected data have a common
description at their respective radii $h$. Suppose that the
strip masses at $h$ are at least $a_X,a_Y>0$, while those
at $10^{-3}h$ are at most $b_X,b_Y$ with
$b_X\lesssim a_X$, $b_Y\lesssim a_Y$. All data have their
prescribed near hits in the strips at $10^{-8}h$.
For far bins use $h=h_t$ and take $a_X,a_Y$ to be the two
rounded entries divided by two, $b_X,b_Y$ the entries themselves.
In the case $h_N<h_*<\infty$ take $h=h_*$ and fix the family
whose strip at $h$ has mass at least $w$. If this family is
$X$, take $a_X=w$, $a_Y=y/2$, $b_X=x$, $b_Y=y$, where $x,y$
are the rounded masses at $10^{-3}h$. Here $x,y\le 2w$ by
the definition of $h_*$. The opposite choice exchanges the
roles in the counts only.

Use four nested dyadic grids by shifting each coordinate
at scale $2^j$ by either $0$ or $(-1)^j2^j/3$ (successive
shifts differ by a multiple of the smaller side). Choose a
square $D$ of side $128h$ containing $B(q,10h)$, possible by
boundary separation. In each grid these squares form a finite
forest under inclusion. Each carries $\nu$-mass at least $a_Xa_Y$,
so there are at most $1/(a_Xa_Y)$ leaves. Form chains starting
at roots and children of branching vertices and ending at
the first branch or leaf. Their number is at most twice the
leaf count. Choose $q_\infty$ in each chain's smallest square.
Partition the data at each $D$ into a fixed bounded number
of pieces so that their centers in one piece differ by at most
$10^{-10}h$. Choose an actual center $q'$ in each piece, and
take the near lists at radius $10^{-7}h$ there, which cover
all prescribed near hits of the piece. Write $p_X,p_Y$ for
their respective masses. For a family call the piece drifting
if the corresponding coordinate of $q'-q_\infty$ exceeds
$\beta h$ in modulus, $\beta=10^{-5}$, using the first
coordinate for $X$ and second for $Y$. The error in the
residual change relative to this coordinate change is at
most $200\epsilon h$ because $|q'-q_\infty|\le200h$.
For the $X$-drifting pieces one has
\[
 \sum p_X a_Y\lesssim1 .
\]
Indeed pair the $X$ near list with the $Y$ strip at radius
$h$ about $q'$. Their intersections are in $D$ but at
distance greater than $\beta h/4$ from $q_\infty$, since
$|L_i(q_\infty)|\ge(\beta-200\epsilon-10^{-7})h>\beta h/2$
for the near $X$ lines. Fix $l$ with $200\cdot2^{-l}<\beta/4$.
If $D'$ is $l$ vertices below $D$ on its chain, the intersections
avoid $D'$. Thus $p_Xa_Y\le\nu(D)-\nu(D')$. Telescoping along
the unique-child edges counts each mass outside a vertex's
children at most $O(l)$ times including piece multiplicity.
Those masses sum to at most one. The last $l$ vertices cost
$O(l a_Xa_Y)$ per chain by $p_X\le b_X\lesssim a_X$.
This proves the claim and symmetrically $\sum p_Y a_X\lesssim1$.
For the nondrifting pieces of one family on a chain use the
union of that family's near lists. Its mass is at most $b_X$
or $b_Y$ as appropriate. In fact at the largest such radius
$h$ a representative contains that union in its $10^{-3}h$
strip, by $2(\beta+200\epsilon)+10^{-7}<10^{-3}$.

In particular charging the $X$ list separately on its drifting
pieces and once per chain otherwise has total squared
probability
\[
 O\left(\frac{b_X}{a_Y}+\frac{b_X^2}{a_Xa_Y}\right),
\]
and the symmetric estimate holds for $Y$. This gives
$O(V/U)$ for the smaller family of a far bin. In the
jump case with $X$ of mass at least $w$ at $h$, it gives
$O(y/w)$ for $Y$ and $O(x/y)$ for $X$. These estimates do
not multiply by the number of radii.

In a far bin this count lets us divide the chains into pieces
that can be treated with fixed triples. For $0<\vartheta<1$,
charge any drifting family with near
probability below $\vartheta$ times its rounded entry to
that list. Its squared probabilities sum over both families
to $O(\vartheta U/V)$ by the drift count. The other pieces
having a drifting family number at most $C/(\vartheta UV)$.
On each such piece take the two near lists at $q'$ and the
union of the two families with residuals at $q'$ in the range
$[h_t/32,h_S/4]$, where $h_S$ is the largest $h_s$ in the
piece. This covers all required far hits by the center
diameter. Its mass is at most $U+V$ by comparison to the
center attaining $h_S$.

For each chain retain the pieces on which neither family
drifts. Let $h^{(j)}$ be the distinct radii $h_t$ in decreasing
order and define the nested lists
\[
 A_j=\{i\in X\cup Y: |L_i(q_\infty)|\le 4\beta h^{(j)}\}.
\]
Their initial mass is at most $U+V$ by comparison with a
representative at the first radius, and $A_j$ contains the
required near hits at that radius. Starting at $l$, take the
longest segment $[l,p]$ with mass of $A_l\setminus A_p$
at most $\vartheta U$, and restart at $p+1$. There are at
most $1+2/\vartheta$ segments, since the differences
$A_l\setminus A_{p+1}$ for all nonfinal segments are
disjoint and each has mass greater than $\vartheta U$.
The loss lists $A_l\setminus A_p$ have summed squared
probabilities $O(\vartheta U^2)$ per chain, hence
$O(\vartheta U/V)$ over the forest. Charge to a loss list
if either family loses at least half its prescribed near
count on restriction to $A_p$. In every other case use
$X\cap A_p$, $Y\cap A_p$ and the fixed third list
\[
 \{i\in X\cup Y:h^{(p)}/32\le |L_i(q_\infty)|\le h_S/4\},
\]
where $h_S$ is the largest $h_s$ in the segment. The residual
change from a datum of this segment to $q_\infty$ is at most
$2\beta h_t$. As $h^{(p)}\le h_t\le h_s\le h_S$, this gives
coverage of the far hits and, by comparison with the datum
attaining $h_S$, mass at most $U+V$ for the third list.
Hence there are $O(1/(\vartheta UV))$ fixed triples in all.

We choose a change of coordinates for each triple so that the
determinant bound is uniform. Let $q=(c_0,b_0)$ and $h$ be its
chosen center and lower radius parameter, so that the
two near groups have $|L_i(q)|\le4\beta h$ and the third
group has $|L_i(q)|\ge h/32$. Use the linear maps
\[
 U_0(a,x,u)=(a,(x-x_0a)/D,u),\qquad
 F_{q,h}(a,t,u)=(a,t,1000(u-c_0a-b_0t)/h).
\]
Normalize $F_{q,h}U_0$ by its operator norm only, keeping
the axes fixed. The centers and radii are bounded, including
$q_\infty$ by the square diameters. Also $D\gtrsim r$ and
$h\ge h_N>r/2$ for the datum furnishing this radius.
The norm before normalization is $O(1/(Dh))$ and the inverse
norm is $O(1)$ by the displayed formulas. Thus the least
singular value after normalization is at least $c r^2\ge r^6$
for sufficiently small $r$. For the unnormalized map
$F_{q,h}U_0$, in the $X$ family divide the
image of $(1,x,u)$ by one and in the $Y$ family by $t$.
The two near groups are within $.041$ of $e_1,e_2$ respectively,
and the third group, on dividing by its third coordinate,
is within $.04$ of $e_3$. Normalizing directions up to sign
therefore gives a determinant bounded below by a fixed positive
constant, independent of spatial tests.

For $h_N<h_*<\infty$ one has $h=h_*\lesssim1$, since all
residuals at the datum center are bounded and a finite first
crossing must occur once a whole family is included. For the
large-mass bins in this case take a maximal $10^{-8}h$-separated
set of actual centers at each $h$. Both near lists at radius
$10^{-7}h$ about a selected center cover the required hits
of all its assigned centers. The disks of radius $h/50$ about
the selected centers have bounded overlap. Indeed if two meet,
$h'\le h/4$ would give
$h'+2(h+h')/50<h/2$, carrying a family of mass at least $w$
from the smaller radius to the half-radius of the larger,
a contradiction. At comparable radii use separation and
planar area. Each disk has $\nu$-mass at least $xy/4$ by
the intersection estimate at $10^{-3}h$. Thus when
$x\ge w^{1+4\cdot10^{-5}}$ and $y\ge w^{1+2\cdot10^{-5}}$
there are $O(w^{-2-6\cdot10^{-5}})$ charts per horizontal
pair. Each near family is within $.001$ of its axis up to
sign in the normalized coordinates.

Finally write $B=F_{q,h}U_0/\|F_{q,h}U_0\|$ in the common
orthogonal frame for this pair. For $\zeta=B^{-\mathsf T}\xi$
put $\omega=U_0^{-\mathsf T}\xi$. If $\xi\ne0$ and
$|\zeta_h|\le2|\zeta_3|/5$, where $\zeta_h=(\zeta_1,\zeta_2)$,
then $\omega_3\ne0$ and
\[
 (-\omega_1/\omega_3,-\omega_2/\omega_3)
     =q-\frac{h}{1000}\frac{\zeta_h}{\zeta_3}.
\]
The left side is common to all charts of this pair and lies
in $B(q,h/50)$, proving the required overlap.

\begin{proof}[Proof of Lemma~\ref{area26lem}]
Apply the preceding angular selection with threshold $b$ and put
\[
 M_i=\sum_T\eta_T^2 K_T R_T\int f_{Ti},\quad
 M=\sum_iM_i,\qquad
 \mathcal R=\frac{\sqrt A\, M\sqrt{mH}}{L^2b^3}.
\]
As in \eqref{gcost25}, restricting to $\pi_i(T/2)$ gives finite
areas and recovers the volume bound from the area bound.
If $H=0$ or $M=0$ the event is null.
Give each direction probability $(1/m+h_i/H+M_i/M)/3$.
A list of probability $u$ has cardinality, density and cost
at most $3u$ times the respective totals. For threshold $cb$
with fixed $c>0$, induction on this list costs at most
$9c^{-3}u^2 F\mathcal R$ if $F$ is the induction constant and
$3u\le\min(1/2,c,c^{20})$. Indeed both terms of
$C\sqrt A(\sqrt{mH}+m^{1/20}K^{19/20})$ shrink sufficiently
with $K=\max K_T$ unchanged. If the threshold exceeds the
list size its event is empty.
For the far bins put $z_0=b/m$ and write $w=U$, $z=V$ for
the rounded bin masses, $R=w/z$, $B_0=1+z/z_0$ and
$\sigma=c_2(B_0R)^{-1/100}$. Then $z\gtrsim z_0$,
$\sigma\gtrsim z_0^{1/100}$ and $AH/b\le z_0/C^2$.
By \eqref{gcost25}, triples at threshold $\gtrsim\sigma b$,
of total probability $O(w)$, meet the smallness condition and
cost $O(\sigma^{-5/2}w^{3/2}\sqrt{z_0}\,\mathcal R)$ each.
After fixing a sufficiently small
horizontal partition size, the drift bounds on
$R>C_*B_0^{1/100}$ cost $O(\sum_{z,R}R^{-1})=O(C_*^{-1})$
per pair in units of $F\mathcal R$. On the other bins use
$\vartheta=c_3B_0^{-1/10}$, giving summed squared probabilities
$O(\sum_{z,R}\vartheta R)=O(c_3 C_*)$.
Here is the order of the choices. Fix the near threshold fraction
$\eta$ first. Choose the horizontal mesh $\Gamma$ so that
$2\Gamma\le\eta^{20}/3$ and $C\eta^{-3}\Gamma$ is as small
as needed. The lower fraction retained in the two near lists
can now be fixed at $c_N\Gamma$ for an absolute $c_N>0$.
Choose $C_*$ sufficiently large and then $c_3$ sufficiently
small. The probabilities of the smaller lists in the unbalanced
case and of the discarded lists in the drift argument can thus
each be made at most $(c_N\Gamma)^{20}/3$. Moreover, after
multiplication by $(c_N\Gamma)^{-3}$ and the fixed number of
horizontal pairs, the two sums just estimated take up, together
with the first subdivision, less than half the induction budget.
Increase the threshold constant $C$ now. Multiplying the triple
price by $O(1/(\vartheta w z))$ leaves, in units of $\mathcal R$,
\[
 C_{\Gamma,c_2,c_3} B_0^{-1/2+1/10+1/40} R^{1/2+1/40},
\]
since $z\gtrsim_\Gamma z_0$. The dyadic sum for
$R\le C_*B_0^{1/100}$ converges, as
$-1/2+1/10+1/40+(1/2+1/40)/100<0$. Taking $F$ large enough
to absorb this sum closes the induction.
\end{proof}

\begin{proof}[Proof of Lemma~\ref{gain26lem}]
We first reduce the angular selection to an estimate for one
horizontal pair. Use selected mass one, $z=k/m$,
$w\in[z^{1/400},2z^{1/400})$ dyadic, $\gamma_0=w^{10^{-7}}$
and $P_0=z^{-\sigma}$ with $\sigma=10^{-12}$. Use the probabilities in
the area bound, with $M_i$ computed on $\{f_{Ti}\ne0\}$,
so $M=k^2\mathcal A$. We may assume $H,M>0$.
By \eqref{area26}, $tk$ hits on a list of probability $u$ cost
\[
 C\sqrt A P_0\,t^{-3}u^2\mathcal A
 \quad\text{if } u/t\lesssim\gamma_0,\quad
 t\gtrsim\gamma_0^2 .
\]
The two threshold conditions follow respectively from
\[
  \sqrt A P_0\gamma_0=o(1),\qquad
  m^{1/20}K^{19/20}/k\le z^{9/10-19\sigma/20}\le z^{4/5}.
\]
Indeed $\sqrt A z^{4/5}=o(\gamma_0^2)$.
A fixed transverse triple at these thresholds costs
$C\sqrt A P_0 t^{-5/2}\sqrt z\,\mathcal A$ even with the
full density and cost, since $AH/(tk)\le AP_0^2z/t=o(1)$.

The horizontal ties lose $O(K/\gamma_0)=o(k)$ hits, the
exceptions have summed squared probabilities $O(\gamma_0)$
and there are $O(\gamma_0^{-2})$ ordered pairs. In the case
$h_N\ge h_*$ write $u\ge v$ for the rounded masses in a far bin.
Then $u\ge w$. For $v<w^2$ the smaller near lists have summed
squares $O(v/u)=O(w)$ by the drift count and one nondrifting
list per chain. Otherwise segmentation at $w^5$ gives
$O(w^5u/v)=O(w^3)$ for the loss lists and
$O(1/(w^5uv))=O(w^{-9})$ fixed triples. The near thresholds
are $\gtrsim\gamma_0 k$ and triple thresholds
$\gtrsim\gamma_0^2 k$.

For $h_N<h_*<\infty$ put $h=h_*$ and suppose $X$ has mass at
least $w$ at $h$. Both masses at $h/2$ are smaller than $w$.
Let $x,y$ be the rounded masses at $10^{-3}h$.
The drift count above gives summed squares $O(y/w)$ for $Y$
and $O(x/y)$ for $X$. Thus $y<w^{1+2\cdot10^{-5}}$ or,
in the complementary case, $x<w^{1+4\cdot10^{-5}}$ costs
$O(\sqrt A P_0\gamma_0^{-3} w^{2\cdot10^{-5}}\mathcal A)$
per bin. If $h_*=\infty$ both lists have probability below $w$
and the same bound suffices.

For the remaining centers the disk argument above gives
$O(w^{-2-10^{-4}})$ charts per horizontal pair. Each near list
has probability at most $w$, hence size $O(wm)$, density sum
$O(wH)$ and cost $O(wM)$. Their $\gtrsim\gamma_0 k$ common hits exceed
$c w^{1/10^6}k$. Below we bound the sum of the event volumes
in these charts of one pair by $Cw^{1/200}\mathcal A$.
Combining that estimate with the preceding prices gives a bound
in units of $\mathcal A$ of
\[
 C\sqrt A P_0\left(\gamma_0+
 \gamma_0^{-2}(1+|\log w|)^2
 \left(\gamma_0^{-3}w^{2\cdot10^{-5}}+
    w^{-9}\gamma_0^{-5}\sqrt z+w^{1/200}\right)\right).
\]
Indeed there are only $O((1+|\log w|)^2)$ bins per pair since
each positive mass used in the counts is $\gtrsim\gamma_0 z$.
With $\sqrt A P_0\lesssim w^{-5\cdot10^{-10}}$ this is
$O(z^{10^{-11}})$. 

It remains to prove the asserted volume estimate for a fixed
horizontal pair. Put $L=w^{-1/10^4}$, $\gamma=w^{1/10^6}$ and $\tau=w^{1/8}$.
In each of the $O(Lw^{-2})$ charts $\alpha$, let
$I_\alpha=X_\alpha\cup Y_\alpha$. Its matrix $B=B_\alpha$
has singular values in $[r^6,1]$, and
$v_i'=Bv_i/|Bv_i|$ lies up to sign within $1/25$ of
$e_1,e_2$ in the respective lists. By the dual overlap above,
the cones
$\mathcal C_\alpha=\{\xi\ne0:|\zeta_h|\le 2|\zeta_3|/5,\ 
\zeta=B^{-\mathsf T}\xi\}$ have multiplicity $O(L)$.
For $f_{Ti}$ as in Lemma~\ref{gain26lem}, covering gives
$\int_{B(u,R)} f_{Ti}^p\lesssim\min(h_i,1)R^2$
for $R\ge\delta_T$ and $p\ge1$.

To use the overlap of the cones on the individual projection
planes, let $\pi_i,\pi_i'$ be the orthogonal projections onto $H_i$
and $H_i'=(v_i')^\perp$, and write $B_i=\pi_i'B|_{H_i}$.
As above $\pi_i'B=B_i\pi_i$, $r^6|u|\le|B_i u|\le|u|$
and $|\det B_i|=|\det B|/|Bv_i|$. For $\xi\in H_i$,
$B_i^{-\mathsf T}\xi=B^{-\mathsf T}\xi$, since the latter
belongs to $H_i'$ and pairs with $B_i u$ to give $\xi\cdot u$.
Choose a smooth even degree-zero symbol $\chi$ off the origin,
one on $|\zeta_h|\le|\zeta_3|/5$ and zero on
$|\zeta_h|\ge 2|\zeta_3|/5$. Let $\psi$ be a smooth radial
cutoff, one on the unit ball and zero outside the double ball.
On $H_i$ let $C_{i\alpha,\ell}$ have symbol
\[
 \chi(\zeta)\big(1-\psi(\ell\zeta/4)\big),
 \qquad \zeta=B_i^{-\mathsf T}\xi,\qquad \ell>0 .
\]
The value at zero is zero. Define
$U_{Ti\alpha}=\sup_{0<\ell\le d_T}|C_{i\alpha,\ell}f_{Ti}|$.
It suffices to take countably many dense scales including
all dyadic sides. Differences from a fixed-scale output
have smooth symbols on compact annuli locally in $\ell>0$,
so are pointwise continuous in $\ell$ by Fourier inversion.

In the coordinates $z'=B_i u$ factor off
$\chi(\zeta)(1-\psi(d_T\zeta))$, since $|\zeta|>4/\ell$
on the nonzero set. The remaining high passes are bounded
maximally by the absolute value plus a constant times the
Hardy--Littlewood maximal function. The fixed factor satisfies
uniform Mikhlin estimates on all transformed planes~\mbox{\cite{Hormander,Stein93}}. Pulling back and, at two, applying
Plancherel to the fixed factors in the original plane with
the cone overlap gives
\begin{align}
 \|U_{Ti\alpha}\|_p &\lesssim_p \|f_{Ti}\|_p
        &&(1<p<\infty),\notag\\
 \sum_{\alpha:i\in I_\alpha}\|U_{Ti\alpha}\|_2^2
     &\lesssim L\|f_{Ti}\|_2^2 .\label{conic25global}
\end{align}

For every $u\in H_i$ the corresponding local estimates are
\begin{align}
 \int_{B(u,10\rho_T)}U_{Ti\alpha}^p
     &\lesssim_p h_i\rho_T^2\quad(p=3/2,14),\notag\\
 \sum_{\alpha:i\in I_\alpha}\int_{B(u,10\rho_T)} U_{Ti\alpha}^2
     &\lesssim L h_i\rho_T^2 .\label{conic25local}
\end{align}
For the input in $B(u,20\rho_T)$ use the preceding bounds and
the disk estimate. For the other part, the kernel away from
the origin satisfies, for $|B_i y|\ge\ell$ and $N>2$,
\[
 |K_{i\alpha,\ell}(y)|\le C_N|\det B_i|\ell^{-2}
                          (|B_i y|/\ell)^{-N}.
\]
Indeed integration by parts on dyadic annuli $R\gtrsim1/\ell$
gives $C_NR^2(1+R|B_i y|)^{-N}$ before the determinant factor.
Sum in $R$, then over spatial annuli of radii $\ge10\rho_T$
using $|B_i y|\ge r^6 |y|$ and the disk bound. The far part
is at most
$C_N\min(h_i,1) r^{-12}(d_T/(r^6\rho_T))^{N-2}$.
As $d_T/(r^6\rho_T)\le r_T^{162}$, $N=4$ gives
$O(r^{50}\min(h_i,1))$, harmless even after summing over
$O(Lw^{-2})$ charts since $r\le w^{760}$.
In particular the $3\rho_T$-neighborhoods of
\[
 \mathcal B_{Ti\alpha}=\left\{u:\int_{B(u,4\rho_T)}
              U_{Ti\alpha}^2>\tau h_i\rho_T^2\right\}
\]
have multiplicity $O(L/\tau)$ at fixed $T,i$ by inclusion of
the witnessing disks in a disk of radius $10\rho_T$.
For $h_i=0$ all these bad sets are empty.

We also need to pair two profiles at the scale of a stopping
cube. Let $P$ be the inverse image by $B$ of a cube of side
$\ell=\ell_P$ and center $Bx_P$. Set $z_i=\pi_i'Bx_P$.
For a profile used with this stop define
\[
 d_{TiP}=\ell^{-2}\int_{H_i'} f_{Ti}(B_i^{-1}z')
                 (1+|z'-z_i|/\ell)^{-100}\,dz'.
\]
Choose a nonnegative Schwartz function $\Phi\ge1$ on the
centered unit cube with Fourier support in the unit ball,
by taking the squared modulus of a suitably rescaled
band-limited Schwartz function nonzero at zero and multiplying
by a constant. Put $\Phi_P(y)=\Phi(B(y-x_P)/\ell)$ and
$W_P(y)=(1+|B(y-x_P)|/\ell)^{-10}$. For $i\in X_\alpha$,
$j\in Y_\alpha$ and arbitrary tests $T,S$ we have
\begin{align}
 &\left|\int_{\R^3}\Phi_P(y)
 \left[f_{Ti}(\pi_i y)f_{Sj}(\pi_j y)
    -(C_{i\alpha,\ell} f_{Ti})(\pi_i y)
     (C_{j\alpha,\ell} f_{Sj})(\pi_j y)\right]dy\right|
 \notag\\[-2pt]
 &\hspace{35mm}\lesssim |P|d_{TiP}d_{SjP}.\label{conic25pair}
\end{align}
First take Schwartz profiles. Fourier inversion on the two
planes imposes $|\zeta+\omega|\le\ell^{-1}$ in transformed
frequencies $\zeta\in H_i'$, $\omega\in H_j'$.
Since $|\zeta_1|\le|\zeta|/25$ and $|\omega_2|\le|\omega|/25$,
if either length exceeds $1000/\ell$ both exceed $999/\ell$ and
$|\zeta_2|<.042|\zeta|$, $|\omega_1|<.042|\omega|$. Both
conic symbols equal one there. Hence we may insert the factors
$\psi(\ell\zeta/1000)$ and $\psi(\ell\omega/1000)$ throughout.
The resulting symbols are uniformly smooth and compactly
supported after scaling. Their Schwartz kernels bound the first
factor at $y$ by $C d_{TiP}(1+|B(y-x_P)|/\ell)^{100}$ and
similarly for the second. Integration against $\Phi_P$ gives
\eqref{conic25pair} since $|P|=\ell^3/|\det B|$. Approximate
nonnegative profiles in planar $L^2$ by nonnegative Schwartz
functions. Cauchy--Schwarz and the bounded line integrals
of $\Phi_P$ give convergence for each fixed cell.

In chart $\alpha$ consider the points of $E$ with at least
$c\gamma k$ common hits in each of its two lists. We seek to
bound the sum of their measures over this family of charts.

We first exclude points where the local conic energy is too
large for the comparison of profiles. Fix a chart and split the
weight at a witness into halves in decreasing order of $\rho_T$.
Use the first half for the
reference. Call a direction bad at a reference if its projection
has distance at most $\rho_T$ from $\mathcal B_{Ti\alpha}$.
If at least $c\gamma k/4$ of the common directions in this
chart are bad each on mass at least $10^{-4}$ of the first
half, restrict to exactly $\lceil c\gamma k/4\rceil$ such
directions. Integrating their count over that half shows that
a fixed positive mass has at least $c'\gamma k$ such directions
with an absolute $c'>0$. Use a mesh of side $\rho_T/10$ on each
reference test, keeping cubes $Q$ meeting $T/4$.
For $x_Q$ the center of $Q$, put
$J_{TQ\alpha}=\{i\in I_\alpha:
\operatorname{dist}(\pi_i x_Q,\mathcal B_{Ti\alpha})\le 2\rho_T\}$.
This set contains all required indices on $Q$. By \eqref{conic25local},
\begin{equation}\label{eq:ref-chart-count}
 \sum_\alpha\one_{\{i\in J_{TQ\alpha}\}}\lesssim L/\tau
 \qquad\text{for fixed }T,Q,i.
\end{equation}

For each such $T,Q$ retile all potential second-half tests $S$
with $\rho_S\le\rho_T$. Use fixed meshes of side $\rho_S/100$
independent of the reference and chart. Take the fourfold
dilates $D$ of cells meeting $S/4$ and $Q$. They lie inside $S$,
and $\delta_S\le r_S^{16}\operatorname{side}(D)$.
This changes side lengths by a constant factor per layer and
preserves bounded overlap at each layer and side. Assign twice
the second-half weight to the dilate of the cell containing the
witness, using capacities $2\eta_S$ of overlap $O(A)$.
Each required direction retains mass at least $1-2\cdot10^{-6}$.
Write $U_{Si}=\{f_{Si}\ne0\}$. Apply \eqref{area26} to
$U_{Si}\cap\pi_iD$ for $i\in J_{TQ\alpha}$ at threshold
$c'\gamma k$. The required lower bound divided by this
threshold is at most
\[
 C\sqrt A\,\gamma^{-1}
       (wP_0+w^{1/20}z^{4/5})=o(1)
\]
using the list size $O(wm)$ and density sum $O(wH)$. The cost
for this reference and chart is therefore at most
\[
 C\,\frac{\sqrt A\,w\sqrt{mH}}{\gamma^3 k^3}
    \sum_{S,D}\eta_S^2K_S\operatorname{side}(D)
       \sum_{i\in J_{TQ\alpha}} |U_{Si}\cap\pi_iD|.
\]
Sum with weight $\eta_T$, which counts each deleted point
with at least a fixed positive weight by the first-half choice.
For fixed $S,D,i$, sum over charts first by \eqref{eq:ref-chart-count}.
For each eligible $T$ only $O(1)$ reference cubes $Q$ meet $D$,
since $\rho_T\ge\rho_S$, and $D\subset T$ by the margin of $T/4$.
Thus the sum of the remaining reference weights is $O(A)$.
Finally, for fixed $S,i$,
\[
 \sum_{D\ {\rm from}\ S}\operatorname{side}(D)
        |U_{Si}\cap\pi_iD|\lesssim R_S |U_{Si}|.
\]
Indeed, each line parallel to $v_i$ meets
$O(R_S/\operatorname{side}(D))$ dilates, by the same packing
argument as in \eqref{eq:geometric-line-charge}. The entire loss
is at most
\[
 C A^{3/2}\frac{L}{\tau}
    \frac{w\sqrt{mH}}{\gamma^3 k^3} M
 \lesssim A^{3/2}LwP_0\tau^{-1}\gamma^{-3}\mathcal A.
\]

For the remaining points we need a distribution estimate for
quantiles taken with the same weights in all directions. Suppose
that at a point $y$ a common choice of weights of sum one
bounded by $3\eta_T\one_{T/3}(y)$ works for all the positive
quantiles $V_{i\alpha}(y)$ in its chart, as constructed below.
Let $V_{Ti\alpha}=U_{Ti\alpha}\one_{\mathcal B_{Ti\alpha}^c}$.
More precisely, for each positive quantile the tests satisfying
$V_{Ti\alpha}(\pi_i y)\ge V_{i\alpha}(y)$ have mass at least
$.995$ for that one choice of weights.
For dyadic $u>0$ put
\[
 g_{Ti\alpha}=\one_{\{V_{Ti\alpha}>u\}},\qquad
 W_{\alpha u}=\frac{u}{k}\#\{i\in I_\alpha:V_{i\alpha}>u\}.
\]
The squared averages of $u g_{Ti\alpha}$ at radius $\rho_T$
are bounded by $C\tau h_i$: a disk with a nonzero contribution
has a good center within its radius. The $3/2$ and $14$ estimates
give the alternative $C b(u)h_i$ with
$b(u)=\min(u^{1/2},u^{-12})$. Hence the density bounds for the
indicators can be taken to be $C(\tau b(u))^{1/2}h_i/u^2$.
Write
\[
 M_u=\sum_{T,\alpha,i\in I_\alpha}
       \eta_T^2 K_T R_T\,u^2\int g_{Ti\alpha}.
\]
By \eqref{conic25global},
$M_u\lesssim L k^2\mathcal A\min(1,u^{-12}w^{-1})$.
Indeed $\sum_{T,i}\eta_T^2K_T R_T\int f_{Ti}^2\le k^2\mathcal A$
by the definition of $M$, and the sum on each $I_\alpha$ is
$O(w k^2\mathcal A)$ by the probabilities. Apply the joint
square estimate to the
first sum and the individual $L^{14}$ estimates on the
$O(Lw^{-2})$ charts to the second, using $f_{Ti}^{14}\le f_{Ti}^2$.
Define
\[
  D_u=C A wP_0\tau^{1/4}b(u)^{1/4},\qquad
B_u=C A u w^{1/20}z^{4/5}.
\]
If $v>D_u+B_u$, the direction count $vk/u$ exceeds both
thresholds in \eqref{area26}. For the second use
$(wm)^{1/20}K^{19/20}/k\le w^{1/20}z^{4/5}$, a consequence
of $K/m\le z^{2-\sigma}$ that suffices throughout this calculation.
For the first use $\sqrt{mH}\le P_0 k$ and the bounds within
each chart. Summing \eqref{area26} gives
\[
      \sum_\alpha|\{W_{\alpha u}>v\}|
        \lesssim D_u M_u/(k^2 v^3).
\]

For $D_u<v\le D_u+B_u$ the corresponding estimate with
$M_u/(k^2v^2)$ suffices. Here are details of this step since
it is sensitive to the choice of line cutoff. In each test
restrict the indicator to the disk of radius $R_T/3$ about
the projected center and insert a smooth longitudinal factor
equal to one up to $R_T/3$, supported up to $.36R_T$.
A point of $T/3$ is within $\sqrt3 R_T/6$ of the center.
The resulting sum of columns with coefficients $C\eta_T u/k$
therefore majorizes $W_{\alpha u}$ by the common quantile
property. Smooth each planar indicator at $\rho_T$ with a
compactly supported probability as in \eqref{gproj25}.
The low part of the column remains in $T$ since
$.36^2+(1/3+\rho_T/R_T)^2<1/4$. Its pointwise contribution,
summed in each chart, is at most $D_u/2$ by Cauchy--Schwarz
in the directions and the weighted overlap, with $C$ large.
For the remaining part pair against an $L^2$ function $G$.
The adjoint of a column on the restricted disk is $R_T$
times the high pass of its normalized longitudinal average.
Integrating the squared average on the projected disk, then
multiplying by $R_T$, costs at most a constant times its
squared integral on $10T$, since each relevant fiber has
length at least $R_T$ in $10T$. Cauchy--Schwarz with
\eqref{gproj25} thus gives a squared norm bounded by
\[
  C\sum_{T,i\in I_\alpha}\eta_T^2 K_T R_T\,
                 u^2\int g_{Ti\alpha}/k^2 .
\]
Use the untransformed form of \eqref{gproj25} and sum this
estimate over the charts. Chebyshev's inequality proves the
required quadratic bound.

On the disjoint union of charts these inequalities give
\[
 \|(W_{\alpha u}-D_u)_+\|_{3,\infty}
       \lesssim [(D_u+B_u)M_u/k^2]^{1/3}.
\]
The sum of the right sides is bounded by
$C(A LwP_0\tau^{1/4}\mathcal A)^{1/3}$.
Indeed the terms from $D_u$ use the first estimate on $M_u$
and $\sum_u b(u)^{1/12}<\infty$. The terms from $B_u$
use the second estimate for $u>1$ and the first otherwise,
with $z^{4/5}w^{1/20-1}\le w^{1+1/32}$.
Use the equivalent norm
$\sup_{0<|E|<\infty}|E|^{-2/3}\int_E|\cdot|$
and $\sum_uD_u\lesssim AwP_0\tau^{1/4}$.
For every $a\ge0$, $a\le 2\sum_{u<a}u$ with dyadic $u>0$.
Thus $k^{-1}\sum_{i\in I_\alpha}V_{i\alpha}
\le 2\sum_u W_{\alpha u}$.
Consequently for $V_\alpha=k^{-1}\sum_{i\in I_\alpha}V_{i\alpha}$
and $t\ge C A wP_0\tau^{1/4}$ we get
\begin{equation}\label{quantile28}
 \sum_\alpha |\{V_\alpha>t\}|
 \lesssim A L wP_0\tau^{1/4}\mathcal A\,t^{-3}.
\end{equation}
A supremum over stops is allowed since for any strict superlevel
one can choose the first stop attaining that level at each point,
and all quantiles there use that one choice of weights.

To construct these weights, we stop separately in each chart.
After the reference deletion write $E_\alpha$ for each remaining
event, $D_*=\sum_\alpha|E_\alpha|$ and $E'_\alpha$ for the
event after two further deletions. Put
$S=\sum_\alpha S_\alpha$, $S_\alpha=\sum_P|P|$, where $BP$ are
the disjoint maximal dyadic stops of density exceeding
$a=w^2\tau^{1/8}$ for $BE_\alpha$. Thus
$S_\alpha\le |E_\alpha|/a$ and
$|E_\alpha\cap P|\le 8a|P|$. Write $g=G_\alpha\circ B^{-1}$,
where $G_\alpha=\sum_P W_P$ as defined above. In particular
$g\gtrsim 1$ on the transformed stops and
$\|g\|_2^2\lesssim |\det B|S_\alpha$ by maximal function duality.
All losses $10^{-4}$ in the first half below are in units of
the original total mass one.

We first discard points carrying too much weight on tests at
scales below the side of the stop. Write $h_T(x)$ for the portion of $c_T(x)$ in the first half
in decreasing order of $\rho_T$, using fixed tie breaking.
At least $c\gamma k/2$ common directions per list have already
survived the reference test, each losing at most $10^{-4}$
of this half to the $\rho_T$-neighborhoods of the bad sets.
If $\sum_{d_T\le\ell_P}h_T(x)>10^{-4}$, each such direction has
$f^0_{Ti}(\pi_i x)=1$ on at least $10^{-4}-10^{-6}$ of this
small-scale mass, by compatibility. Charge with $h_T\le\eta_T$.
Use dyadic tiles $D$ in the grid of $BP$, at side
$s_T\in[2^{-15},2^{-14}]\lambda R_T$, meeting $B(T/4)$.
Then $1000D\subset BT$. The smaller of the intersecting
dyadic cubes $D,BP$ has side at least $d_T$, since
$\lambda\ge r^6\ge r_T^6$. On this smaller cube the integral
of each $f^0_{Ti}\circ B_i^{-1}$ along the cylinders is
$\lesssim h_i$ times its volume by the ellipse covering used in
\eqref{gcost25} and Fubini. The weighted overlap of the tiles
is at most $A$, so the total discarded volume is bounded by
$C A wH S/(\gamma k)=o(D_*)$, since $S\le D_*/a$,
$H/k\le P_0^2 z$ and $z\le w^{400}$.

For $d_T>\ell_P$ each participating $BP$ lies in a tile $D$.
Apply the fiber estimate to the transformed stops $BP$ with
$p=\delta_T$, $d=d_T$ and $b_T=C_2\eta_T K_T/(\gamma k)$.
Multiplying \eqref{fiberloss28} by $8a\eta_T/|\det B|$ and
summing by \eqref{gproj25} gives total lost hit mass
$\lesssim C_2^{-1}\gamma k|E_\alpha|$ in the chart. Discard
points with at least $c\gamma k/4$ directions losing more than
$10^{-4}$ each. For large $C_2$ the deletions leave total
volume $\ge D_*/2$ and at least $c\gamma k/4$ qualifying
directions per list there.

To bound the local profile averages by the fiber estimate, put
$d_P=k^{-1}\sum_{T,i}\eta_T d_{TiP}$ over retained triples
with $i\in I_\alpha$. The left hand side of \eqref{fiber28}
for $f=f_{Ti}\circ B_i^{-1}$ is exactly
$\sum_{\rm retained}|BP|d_{TiP}$ for each $T,i,D$. Multiply by
$\eta_T/(k|\det B|)$. In the first term on the right,
$f\le\one_{B_i U_{Ti}}$, so \eqref{eq:geometric-line-charge}
sums the projected areas over $D$ at cost
$C|\det B|R_T |U_{Ti}|$. Substituting $b_T$ leaves
$C(\gamma k^2)^{-1}\sum_{i\in I_\alpha} M_i
\lesssim w\mathcal A/\gamma$ per chart. There are $O(Lw^{-2})$
charts. For the remaining term use \eqref{gov25},
$\sum_{i\in I_\alpha}h_i\lesssim wH$ and
$\int g\lesssim|\det B| S_\alpha$.
This gives
\[
 \sum_{\alpha,P}|P|d_P\lesssim
        L\mathcal A/(w\gamma)+AwH S/k .
\]

Stability allows us to pass from weights at each retained point
to a single choice on the stop. Put
$h^+_T(x)=h_T(x)\one_{\{d_T>\ell_P\}}$.
At any retained point its sum lies in $[.4999,.5]$.
If one restricts the original weights to these larger tests
first and then takes up to $.5$ in the same order, the new list
dominates $h^+$ coordinatewise and differs in $\ell^1$ by at
most $.0001$. Taking up to a fixed mass in order is
$2$-Lipschitz in $\ell^1$. Indeed the remaining list is
coordinatewise nondecreasing under increases and its total is
the positive part of total minus capacity, so it is
$1$-Lipschitz by comparison with the coordinatewise minimum.
Since $\operatorname{diam}P\le2r^{-6}\ell_P<r^{-40}\ell_P$,
stability gives
\[
 \|h^+(x)-h^+(x')\|_1\le 2\cdot10^{-4}+2\cdot10^{-6}
\]
at two retained points. Normalize $h^+(x')$ for one fixed
point to obtain $p_T\le 3\eta_T$. For a qualifying direction
at $x$, the four required conditions fail on at most
$10^{-4}+10^{-4}+10^{-6}$ of $h^+(x)$. Thus the mass satisfying
them under $p_T$ is at least
$(.4999-.000201-.000202)/.5>.998$.
For each $i$ use the union $\mathcal S_{iP}$ of these good tests
of positive $p_T$ over its qualifying points. For every nonempty
such union its $p_T$ mass is at least $.998$.

For the comparison of profiles, recall that the weights
$p_T$ are supported on tests meeting the stop
in $T/4$ with $d_T>\ell=\ell_P$. For $T\in\mathcal S_{iP}$
some $x_T\in P$ satisfies
\[
 \operatorname{dist}(\pi_i x_T,\mathcal B_{Ti\alpha})>\rho_T,
 \qquad |f_{Ti}(\pi_i y)-F_i(y)|\le r^{10}
            \quad (|y-x_T|\le\delta_T).
\]
The function $F_i$ is common and the witnesses may differ.
Write $V_{Ti\alpha}=U_{Ti\alpha}\one_{\mathcal B_{Ti\alpha}^c}$.
For $|B(y-x_P)|\le r^{-10}\ell$ and $\mathcal S_{iP}\ne\varnothing$
take $q_{iP}(y)$ to be the largest $u\ge0$ for which
$V_{Ti\alpha}(\pi_i y)\ge u$ on at least $.995$ of the full
$p$-mass, and put it equal to zero elsewhere. With a finite
list of tests this is a measurable order statistic. The region
is contained in $T/3$ for every positive-weight test by
$\|B^{-1}\|\le r^{-6}$ and $\ell<d_T\le r_T^{200}R_T$.
We claim, for every $T\in\mathcal S_{iP}$,
\begin{equation}\label{conic25diff}
 \int\Phi_P(y)
  \left(|(C_{i\alpha,\ell}f_{Ti})(\pi_i y)|-q_{iP}(y)\right)_+^2dy
 \lesssim r^{12}|P|.
\end{equation}
Indeed for $T,S\in\mathcal S_{iP}$ the difference of their
transformed input profiles is bounded by $2r^{10}$ on the
disk of radius $r^{-20}\ell$ about $z_i$. For a point $z'$
in this disk use the common lift
$y=x_P+B^{-1}(z'-z_i)$. Its distance from either witness is
at most $C r^{-26}\ell$, smaller than both comparison radii
by $d_T/\delta_T\le r_T^{100}$ and the corresponding inequality
for $S$. On the region defining the quantile all such profiles
avoid the bad sets by the same distance estimate and
$\delta_T<\rho_T$.

For $1\le R\le 2r^{-10}$ split the transformed difference at
radius $10R\ell$ about $z_i$. In the spatial ball
$|B(y-x_P)|\le R\ell$ the near part has squared output integral
at most $C r^{20}R^3|P|$ by the transformed planar $L^2$
bound and integration on line segments of length at most
$2R\ell$. For the far part use the kernel bound in transformed
coordinates. Up to radius $r^{-20}\ell$ the $2r^{10}$ input
bound gives pointwise cost $O(r^{10})$. Beyond that radius
the bound two costs $O(r^{20(N-2)})$, with $N=4$ sufficient.
Multiply the integral bounds on dyadic annuli by the Schwartz
decay of $\Phi$ and sum. This bounds the weighted squared
difference on the quantile region by $C r^{20}|P|$.
Outside that region, for each single profile the same argument
using the input bound one gives $C R^3|P|$ on every ball
$R\ge1$ before weighting. Summing with decay $R^{-10}$
from $R\asymp r^{-10}$ upwards costs $O(r^{70}|P|)$.

On the quantile region the full mass for which
$V_{Si\alpha}(\pi_i y)\le q_{iP}(y)$ is at least $.005$.
At least $.003$ remains on restriction to $\mathcal S_{iP}$.
There $V_{Si\alpha}(\pi_i y)\ge
|(C_{i\alpha,\ell}f_{Si})(\pi_i y)|$ because $\ell<d_S$.
The squared positive part in \eqref{conic25diff} is consequently
bounded by $1/.003$ times the $p_S$-weighted sum of the
squared output differences with $S\in\mathcal S_{iP}$.
Integrating proves \eqref{conic25diff}.

To sum the pairings over both lists, note that for
$J=X_\alpha,Y_\alpha$ and $y\in E'_\alpha\cap P$ we have
\[
 \sum_{i\in J}\sum_{T\in\mathcal S_{iP}}p_T f_{Ti}(\pi_i y)
       \gtrsim\gamma k .
\]
Define $V_\alpha(y)=\sup_P k^{-1}\sum_{i\in I_\alpha}q_{iP}(y)$.
Sum \eqref{conic25pair} with weights $p_Tp_S$ over the indicated
sets for the two lists. Positivity and $\Phi_P\ge1$ on $P$
give a lower bound $c(\gamma k)^2|E'_\alpha\cap P|$ for the
input integral. The sum of the errors in \eqref{conic25pair}
is at most $C k^2 |P|d_P^2$. For each list the absolute
conic sum is bounded by $kV_\alpha$ plus a function with
$L^2(\Phi_P\,dy)$ norm at most $C m r^6|P|^{1/2}$, by
\eqref{conic25diff} and the triangle inequality. It follows
by Cauchy--Schwarz and $\Phi_P\lesssim W_P$ that
\[
 |E'_\alpha\cap P|\lesssim\gamma^{-2}
 \left(|P|d_P^2+\int W_P V_\alpha^2+z^{-2}r^{12}|P|\right).
\]
Set $t_0=C A wP_0\tau^{1/4}$. The supremum defining
$V_\alpha$ satisfies \eqref{quantile28}, using the weights of
one witnessing stop at each point of the strict superlevel set.
The stops cover $E'_\alpha$ up to null sets and are disjoint
for fixed $\alpha$. Hence $G_\alpha=\sum_P W_P$ satisfies
$\sum_\alpha\|G_\alpha\|_p^p\lesssim_p S$ for $1\le p<\infty$.
For $p>1$ pair with a test function, dominate each weighted
integral by the integral over $P$ of its maximal function in
$B$ coordinates, and apply disjointness and the maximal theorem.
In particular on the disjoint union of charts,
$\|G\|_{L^{3,1}}\lesssim S^{1/3}$ by the $L^2,L^4$ bounds.
The distribution estimate bounds
$\|V^2\one_{\{V>t_0\}}\|_{L^{3/2,\infty}}$
by $C(A LwP_0\tau^{1/4}\mathcal A)^{2/3}$.
Taking the minimum of the pair bound with $8a|P|$,
using $\min(a,\gamma^{-2}d_P^2)\le\sqrt a\,d_P/\gamma$
and applying Lorentz H\"older~\cite{BS} gives
\begin{equation}\label{eq:conic-closing}
\begin{aligned}
 D_* &\lesssim \frac{\sqrt a}{\gamma}
     \left(\frac{L\mathcal A}{w\gamma}+\frac{AwH}{k} S\right)
  +\frac{t_0^2+z^{-2}r^{12}}{\gamma^2}S\\
 &\hspace{17mm}
  +\gamma^{-2}(A LwP_0\tau^{1/4}\mathcal A)^{2/3} S^{1/3}.
\end{aligned}
\end{equation}
In \eqref{eq:conic-closing} use $A\le z^{-10^{-15}}$,
$H/k\le P_0^2z$ and $r\le z^{19/10}$.
With $S\le D_*/a$, the linear terms in $D_*$ have coefficients
bounded by a constant times
\[
 \frac{AP_0^2 z}{\gamma\tau^{1/16}}
 +\frac{A^2P_0^2\tau^{3/8}}{\gamma^2}
 +\frac{z^{20}}{\gamma^2 w^2\tau^{1/8}} .
\]
They tend to zero since $(w/2)^{400}<z\le w^{400}$ and
$AP_0\lesssim w^{-5\cdot10^{-10}}$. Absorb these terms,
then apply Young's inequality with exponents $3,3/2$ to
the term containing $D_*^{1/3}$. This gives
\[
 D_*\lesssim L\big(\gamma^{-2}\tau^{1/16}
             +A P_0\gamma^{-3}\tau^{3/16}\big)\mathcal A
       \lesssim w^{1/200}\mathcal A.
\]
Indeed the smaller of the two resulting powers of $w$ is
at least $1/128-10^{-4}-2\cdot10^{-6}>1/200$.
The prior reference-test deletion, with cost
$O(A^{3/2}LwP_0\tau^{-1}\gamma^{-3}\mathcal A)$,
also fits this bound. This proves the estimate for one
horizontal pair and completes the proof of Lemma~\ref{gain26lem}.
\end{proof}

\begin{proof}[Proof of Theorem~\ref{joint26}]
The choice of roots and radii will be independent of the values $X$ and their
disk integrals. The two incidence estimates \eqref{area26}
and \eqref{gain26} will be applied to the same tiles at each rank.

Suppose $|F|>0$. The lists are countable by spacing and bounded
overlap. If necessary truncate to finite lists with coverage
$L/2$ outside a subset of measure $\le |F|/8$. Relabel this
level $L$, changing costs by a fixed factor. The next selection
loses at most $|F|/8$ more, and the incidence bounds hold on all
qualifying points.
Put $\tau=10^{-13}/J$, $\theta=1-\tau/100$,
$q=\theta^{1/(s+2)}$ and $c_*=.01(1-q)$.
Replace each $\beta_Q$ by $\min(\beta_Q,L)$, preserving the
coverage and decreasing the cost. With $R_{hb}=2^{\lfloor b+d_h/2\rfloor}$
use the spatial weights
\[
 a_{hb}(x)=\min\left\{L,\sum_Q \beta_Q
        (1+\operatorname{dist}(x,Q)/R_{hb})^{-12}\right\}.
\]
These are bounded by $CL$, and
$\sum_{h,b}\|a_{hb}\|_2^2/n_h\lesssim\mathcal D$.
Indeed they are dominated up to a constant by convolving
$\sum_Q\beta_Q\one_Q$ with the normalized polynomial kernel at
side $R_{hb}$. Apply bounded overlap at this side and Young's
inequality.

Use copies $j\ge0$ through the last $j_h$ with
$D=D_{hj}=q^jd_h\ge\sqrt{d_h}$. Give the copy log side and
ideal weight
\[
 p_{hbj}=\lfloor b+.35d_h-.20D\rfloor,\qquad
              \theta^j a_{hb}(x).
\]
Order all copies by decreasing log side with fixed ties.
At a point take their ideal weights in order, stopping at total
$L$ with fractional use allowed. Write $c_{hbj}(x)$ for
the amounts taken. At every covered point the initial copies
$j=0$ in the covering assumption supply at least $L$ above $l(x)$.
In fact $p_{hb0}\ge l(x)+.01d_h-1$ for each contributing
pair and the truncations at $L$ preserve a lower bound of $L$
for the sum. Thus every positive amount taken at this point
has $p_{hbj}\ge l(x)$.

At such a point call a positive copy short if $p_{hbj}<l(x)+2c_*D$.
For a fixed pair $(h,b)$ there is at most one short positive copy, since
$p_{hb,j+1}-p_{hbj}\ge .20(1-q)D-1>2c_*D$.
If $j$ is short, all $k>j$ of this pair were fully taken, so
\[
 c_{hbj}(x)\le(\theta^{-1}-1)\sum_{k=j+1}^{j_h}c_{hbk}(x)
                   +\theta^{j_h}a_{hb}(x).
\]
The first terms sum to at most $\tau L/50$.
For the others we have $|b-l(x)|\le d_h$ and hence at most
$C/\rho$ choices of $b$ per depth. As
$q^{j_h}<q^{-1}d_h^{-1/2}$, their total is at most
$C_s L\rho^{-1}\sum_h d_h^{-(s+2)/2}\le\tau L/50$.
Here and below the minimum depth in the theorem absorbs fixed
powers of $J$ in these estimates, uniformly in $\rho$.

Translate a common spatial dyadic grid uniformly modulo the
largest side. For each copy and each tile $S$ of log side
$p_{hbj}$ use $\theta^j\inf_S a_{hb}$ in place of the ideal
weight. This is between $1-\tau/10$ and $1$ times the ideal
weight anywhere in the tile, since $2^{p_{hbj}}/R_{hb}\lesssim
2^{-.15d_h}$. With the same order and cap, the amount taken
is constant on $S$ by nesting. It is at least
$(1-\tau/10)c_{hbj}(x)$ at every $x\in S$, because the
earlier weights can only decrease. Divide it by $L$ to define
$\eta_S$. The sum of these weights through any point is at
most one. Only tiles meeting $F$ are needed, so the list is
finite. The expected integral on $F$ of the original amounts
within distance $\tau^2 2^{p_{hbj}}/1000$ of their tile boundary
is at most $.006\tau^2 L|F|$. Fix a translation attaining this
bound. By Markov's inequality outside $|F|/8$ the lost amount
is at most $\tau L/4$. Since $\tau^2/1000\ge z$ for small $z$,
the remaining nonshort interior roots have normalized mass
at least $1-\tau$ there.

For each root we choose a list of radii that will serve for
both incidence estimates. For $R_S=2^{p_{hbj}}$ set
\[
 \varepsilon=\frac{c_*}{10^5 J},\qquad
 r_S=2^{-\varepsilon D},\qquad
 \frac{K_S}{m}=C_s(1+j)^2\rho^{-1}\varepsilon^{-s}D^{-s}.
\]
For each rank $0\le a<J$ put
\[
 R_{Sa}=r_S^{3000a+1} R_S,\qquad
 \delta_{Sa}=r_S^{1000}R_{Sa},\qquad d_{Sa}=r_S^{2000}R_{Sa}.
\]
The last two numbers at each rank are the prescribed radii. They are at
most $R_S/100$ and have log at least
$p_{hbj}-3000J\varepsilon D\ge l(x)$ on every nonshort
selected copy. This proves the assertion on validity.
Writing $r=\max_S r_S$ and $K=\max_S K_S$, we have
$r\le z^{1000}$ and $K/m\le z^{20}$. Indeed $c_*\asymp_s\tau$,
$D\ge\sqrt{d_h}$ and $j\lesssim_s J(1+\log d_h)$.
Moreover
\begin{equation}\label{transfercost26}
 \mathcal C=\sum_S\eta_S^2(K_S/m)|S|
 \lesssim_s J^{C_s}\rho^{-1}\mathcal D/L^2 .
\end{equation}
At each $(h,b,j)$ the sum of $\eta_S^2|S|$ is at most
$L^{-2}\theta^{2j}\|a_{hb}\|_2^2$, and
$\sum_j(1+j)^2q^{(s+4)j}\lesssim_s\tau^{-3}$.
For fixed $j$ the effective depths are geometrically separated.
At fixed $(h,j)$ the log sides for distinct $b$ have spacing
at least $\rho d_h-1\ge\rho D/2$, and tiles of equal side
have disjoint interiors. Passing to side $R_{Sa}$ for a fixed
rank shifts all log sides at this layer by the same number.
All the constants in the projection and angular bounds therefore
apply with the indicated costs.

With the radii fixed we may pass to finite lists of directions.
Clip all values at $t$, which preserves the hit condition and
the comparison and only decreases disk integrals. We may take
$H>0$ by a limit from above when $H=0$. Take $m$ independent
directions with law $\nu$, using the first $m$ of one infinite
sample, and work on the subset of $F_0$ with
at least $zm/2$ hits and with all the originally qualifying
disk bounds holding with $2H$ for the sample. Almost surely
this subset has volume tending to $|F_0|$ by the strong law
and Fubini, since the tests are finite. For a fixed finite
moment cutoff exceeding all required depths and ranges of log
sides, the truncated moment is uniformly bounded for all
normals eventually almost surely. This follows by applying
the strong law on a finite net and uniform continuity of the
truncated integrand. All retiled sizes below can be specified
before sampling. Write $X_i,X_{Si},\pi_i$ for sampled data.
The estimates are uniform in $m$, which may be arbitrarily
large compared with $J/z$.

To make the weights at each rank stable under small changes of
the point, give each root
capacity $\eta_S\chi_S(x)$, where $\chi_S$ is
one at interior distance at least $zR_S$ from the boundary,
zero outside and at distances below $zR_S/2$, with values in
$[0,1]$ and Lipschitz constant $O((zR_S)^{-1})$.
At rank $a$ take a window of mass $b_0=1/(2J)$ from remaining
capacities in decreasing order of $d_{Sa}$ with fixed ties.
Write $p_{Sa}(x)$ for the portion used, splitting at the last
root if needed. The windows exist because the qualifying
roots carry mass at least $1-10^{-10}/J$. In any window the
nonqualifying fraction is at most $2\cdot10^{-10}$.

In each $S$ at this rank take cubes $T\subset S$ of side
$R_{Sa}$ with centers on a grid of mesh $R_{Sa}/8$. Use a
smooth partition of unity on the support of $\chi_S$ subordinate
to the concentric quarters of these cubes. For instance normalize
all translates of a bump positive on the concentric cube of
relative side $.15$ and supported in the quarter, then omit
cubes not contained in $S$. This omission has no effect on
the support of $\chi_S$. Denote the functions by $\psi_T$.
Take $K_T=K_S$, $r_T=r_S$,
\[
 \eta_T=\eta_S/b_0,\qquad c_T(x)=p_{Sa}(x)\psi_T(x)/b_0.
\]
The selected mass is one, with $c_T\le\eta_T\one_{T/4}$.
The weighted overlap is $O(J)$, and at each layer and side
the ordinary overlap is bounded. For each rank,
\begin{equation}\label{tilescost26}
       \sum_T\eta_T^2 K_T |T|\lesssim J^2 m\mathcal C .
\end{equation}

To check stability, fix $u>0$, $|x-y|\le r^{-40}u$, and put
$I_l=\{S:d_{Sl}\ge u\}$ for $0\le l\le a$.
These are decreasing sets, each an initial segment in its own
order at stage $l$. As in the transfer of first-half weights,
the unused capacities on an initial segment are an $\ell^1$
contraction. Starting with $I_0$,
apply this map and restrict to $I_{l+1}$ at each step.
No omitted element can affect that step's allocations on $I_l$.
Taking the difference of input and output at rank $a$ gives
\[
 \sum_{S\in I_a}|p_{Sa}(x)-p_{Sa}(y)|
 \le2\sum_{S\in I_0}\eta_S|\chi_S(x)-\chi_S(y)|
 \lesssim z^{-1}r^{1960}.
\]
Here $R_S\ge r^{-2000}u$ on $I_0$ and the root weights
through either point sum to at most one. On $I_a$ also
$R_{Sa}\ge r^{-2000}u$, so the sum of the changes of
$\psi_T$ in a root is $O(r^{1960})$ by bounded overlap and
the derivative bound. Hence
$\sum_{T:\,d_{Sa}\ge u}|c_T(x)-c_T(y)|
\lesssim Jz^{-1}r^{1960}\le10^{-6}$.

These weights let us group the hits by the rank at which the
disk bounds hold. Assign a hit $X_i(x)\ge t$ to the first rank at which at least
$1-10^{-6}$ of the normalized window consists of qualifying roots
passing both inequalities
\[
 p^{-2}\int_{|u-\pi_i x|\le5p}X_{Si}(u)^2\,du\le 2^a(2H),
       \qquad p=\delta_{Sa},d_{Sa}.
\]
At the final rank at most $C10^6 2^{-J}m$ directions fail, by
averaging the radius-ten bounds over that window and using the
bound on its nonqualifying fraction. Thus some rank has at least
$zm/(4J)$ assigned hits. Use that rank with a deterministic tie rule.
If $a>0$, each of these directions failed a radius-five test
on at least $10^{-6}-2\cdot10^{-10}$ of the preceding window
on qualifying roots. Averaging the fraction of assigned directions
that fail gives a fixed positive fraction of that window on
which at least $k=\lceil c zm/J\rceil$ such directions fail,
for an absolute sufficiently small $c>0$. At rank zero keep
any $k$ assigned hits without a reference.

For each preceding reference root $S$ use a grid of cubes $Q'$
of side $d_{S,a-1}/10$ meeting the support of its cutoff.
For this root and cube consider only the event just described,
with $x\in Q'$ and $S$ qualifying and used at the preceding rank.
At its center form the fixed list of indices failing either
preceding test with radius factor seven. It contains the
indicated failures and has cardinality $m'\lesssim2^{-a}m$
by the bound with factor ten at any witness in this event.
Indeed the diameter of $Q'$ is smaller than either test radius.
Use only current tiles meeting $Q'$ and no larger than it.
Every tile with positive $c_T(x)$ remains, since for its root $S'$
\[
 R_{S'a}=r_{S'}^{1000}d_{S',a-1}
             \le r^{1000}d_{S,a-1}
\]
by the preceding order, including a split last root. Restriction
to this fixed family thus preserves mass and stability on the
reference event. At rank zero use $m'=m$ and all tiles.

Write $M_{Q'}$ for the sum in \eqref{tilescost26} on this
restricted family, and $\omega_{Q'}=\eta_S/b_0$.
Each point assigned to this rank is counted with total weight
bounded below by a positive constant. Conversely, for each
current tile $T$ the sum of the weights of eligible reference
cubes is $O(J)$. Indeed the reference cubes lie inside their
roots by the cutoff margin, with disjoint interiors within
each root. Each eligible cube meets $T$ and has side at least
that of $T$, so it occupies volume $\gtrsim |T|$ in $3T$.
Integrate the weighted overlap there. Thus
\begin{equation}\label{referencecost26}
        \sum_{Q'}\omega_{Q'} M_{Q'}\lesssim J^3m\mathcal C .
\end{equation}
At rank zero use one unrestricted family with weight one.

To obtain profiles satisfying the density and compatibility
conditions, let $\zeta$ be Lipschitz on $[0,1]$, zero up to $1/2$, one
from $3/4$ and valued in $[0,1]$. Use $F_i=\zeta(X_i/t)$.
In tile $T$ start with $\zeta(X_{Si}/t)$, restrict to the
disk of radius $R_{Sa}$ about the projected center and keep
only centers satisfying the rank-$a$ test with radius factor
one at $\delta_{Sa}$. Denote this profile by $f_{Ti}$, and
use $d_{Sa}$ instead for $f^0_{Ti}$. Each support has density
at most $C2^a H/t^2$ in every disk of the corresponding radius.
Indeed a disk's intersection with the support is covered by a
bounded number of disks of the same radius centered on the
support, where the filter gives this assertion by Chebyshev.
For each of the $k$ indicated hits both profiles equal one on
at least $1-10^{-6}$ of the selected mass at $x$. Moreover
$|f_{Ti}(\pi_i y)-F_i(y)|\le r^{10}$ for $|x-y|\le\delta_{Sa}$
on those tiles. The radius-one filter continues to pass by
inclusion in the radius-five disk and $x\in T/4$ ensures the
support margin. The comparison uses $2^{-d_h}\le r_S^{20}$
and $\delta_{Sa}\le r_SR_S$. Thus all these hits are common
to the required fraction of the mass.

It remains to apply the two incidence estimates to these profiles.
On the reference list the density sum $H'$ is at most
$C m H/t^2$. For \eqref{gain26} keep the original $m$ directions,
setting all data and density bounds to zero off the list.
Put $z'=k/m\asymp z/J$. In the range of \eqref{jointweak26},
\[
 H'\lesssim m z^{2-10^{-14}}\le m(z')^{2-10^{-13}}
\]
after allowing the fixed factor in the first bound and taking
$z$ small. The overlap is $\lesssim J\le(z')^{-10^{-15}}$
with the same convention, $K/m\le(z')^{10}$ and $r\le(z')^{100}$.
Use the original upper bounds $r,K$ after restriction, so the
scale in the stability inequality does not change.
By disk covering, $\mathcal A\lesssim H' M_{Q'}/k^2$, so
\eqref{gain26} costs at most
\[
 C(z/J)^{10^{-11}}J^2\frac{H}{(tz)^2}\frac{M_{Q'}}m
\]
in volume. By \eqref{referencecost26} the total cost over all
$J$ ranks is at most
\[
 C J^6(z/J)^{10^{-11}}\mathcal C H/(tz)^2 .
\]
Now \eqref{transfercost26} gives \eqref{jointweak26}.

For \eqref{jointstrong26} use just the $m'$ directions of the
reference list and the indicators of the supports of $f_{Ti}$.
The disk radius $\delta_{Sa}$ is at most $r_T^{200}R_T$.
Use the volume term in \eqref{area26} with the inherited
original costs $K_T$. The threshold
\[
 k\ge C\sqrt J\left(\sqrt{m'H'}+(m')^{1/20}K^{19/20}\right)
\]
holds since the expression on the right divided by $m$ is
$O(\sqrt J(\sqrt H/t+z^{19}))$, whereas $k/m\asymp z/J$
and $tz\ge C'J^6\sqrt H$. A nonempty reference event has
$m'\ge k$ by construction.
With selected mass one, \eqref{area26} gives the bound
\[
 C\sqrt J\,\frac{H'\sqrt{m'H'}}{k^3}M_{Q'}
 \lesssim J^{7/2}2^{-a/2}
          \left(\frac{\sqrt H}{tz}\right)^3\frac{M_{Q'}}m .
\]
Sum by \eqref{referencecost26} and the geometric series in $a$,
then use \eqref{transfercost26}. Taking the sampling limit in
both estimates proves the theorem.
\end{proof}

\section{Single-cube estimates and tests at variable radii}\label{sec:sup26}

We pass from the geometry of a single cube to an estimate for
averages over one time interval. Both endpoint arguments use
this estimate. We then bound the sets discarded in the stopping
argument and treat tests whose smallest radius varies with
the point.

\subsection{Single-cube estimates with a strip count}
\label{single26}
Applying the geometry of Section~\ref{extra25} to a single cube
gives area estimates that retain the individual profile energies.
For indicator functions, the projection bound and
Lemma~\ref{area26lem} give (G3), and Lemma~\ref{gain26lem}
gives (G1). Combining these bounds on the level sets of general
profiles yields (G2). All three estimates are independent of $s$.

In a unit cube $Q$ take $m$ directions with at most $K$ in each
band $|v_i\cdot\omega|\le r$, $|\omega|=1$, $0<r\le1$.
For $0<\delta\le r^{200}$ and $0\le f_i\le1$ in $v_i^\perp$ set
\[
 M_i=\int f_i^2,\quad h_i=\sup_x\frac1{\pi\delta^2}
 \int_{B(x,\delta)}f_i^2,\quad
 M=\sum_i M_i,\quad H=\sum_i h_i.
\]
Write $\mathcal V(k)=|\{x\in Q:\sum_i f_i(\pi_i x)\ge k\}|$,
$z=k/m$, $\mathcal A=KM/k^2$, $\sigma=10^{-12}$ and
$\theta=10^{-11}$. The estimates are
\begin{enumerate}
\item[(G1)] For indicators with $0<z\le a_0$ and
$K+H\le z^{-\sigma} k^2/m$, one has
$\mathcal V(k)\lesssim z^\theta\mathcal A$.
\item[(G2)] If $2<u<3$ and $k\ge C_u\sqrt{m(K+H)}$, then
\[
 \mathcal V(k)\lesssim_u\mathcal A(\sqrt{m(K+H)}/k)^{u-2}.
\]
\item[(G3)] For indicators with
$k\ge C(\sqrt{mH}+m^{1/20}K^{19/20})$, one has
$\mathcal V(k)\lesssim\mathcal A\sqrt{mH}/k$.
\end{enumerate}
Here $a_0>0$ is sufficiently small. We may assume $0<k\le m$,
$0<M<\infty$ and $H>0$. By scaling to a cube of side $R$ the
physical density radius is $\delta R$ and $M$ on the right
is replaced by $R$ times the sum of the physical planar
integrals.

To verify the projection bound for both indicator estimates,
take a cube $T$ of side eight concentric with the unit cube.
Use weight one, $A=1$, selected mass one and $K_T=K$.
The bound $mr\le K$ follows by averaging the strip count in
$\omega$. The hypotheses of (G3) imply $r\le K/m\le C^{-20/19}$,
and those of (G1) imply $r\le z^{2-\sigma}$, so in either case
$r$ is as small as needed.
For this single test \eqref{gproj25} holds for any $p_T\le r^{16}R_T$.
Indeed for fixed $\xi\ne0$ use the band with normal
$B^{\mathsf T}\xi/|B^{\mathsf T}\xi|$. Outside this band
$|w_i\cdot\xi|\ge\lambda r|\xi|$ for $w_i=Bv_i/|Bv_i|$.
The two Sobolev multipliers in the proof of \eqref{gproj25}
are bounded there by
\[
 C\min(1,p_T|\xi|)(1+S_T|w_i\cdot\xi|)^{-2}
 \lesssim r^{16}/(\lambda^2r)\le r^3 .
\]
Inside the band use the constant bound. Their squared sum
is $O(K+mr^6)=O(K)$, also for the untransformed cutoff and for
each sublist with the same $K$. Thus \eqref{gcost25} and
Lemma~\ref{area26lem} apply with this range of $p_T$.
Indeed their proofs use the band count, this projection bound
and $p_T\ll S_T$ only. Using $p_T=\delta$ and $Q\subset T/4$
gives (G3) by the area part of \eqref{area26}.

For (G1) we apply Lemma~\ref{gain26lem} to the same test $T$ with
$r_T=r$, $\eta_T=1$, $K_T=K$ and $c_T(x)=1$ throughout the
event in $Q$. Take
\[
 \rho_T=8r^{32},\qquad \delta_T=8r^{100},\qquad d_T=8r^{200}.
\]
Use $f_{Ti}=f^0_{Ti}=f_i$ restricted to the disk of radius
eight about the projected center and put $F_i(y)=f_i(\pi_i y)$.
The restrictions leave the profiles unchanged within $\delta_T$
of every $x\in Q$. Hence compatibility holds with zero error,
and the constant coefficients satisfy the stability condition.
Since $d_T\ge\delta$, covering by disks of radius $\delta$
bounds both densities by $C h_i$.

All projection estimates needed here hold by the preceding
argument. In particular the reference retiling uses one layer of
equal sides $4\rho_T/100$, with bounded overlap, and
$\delta_T\le r^{16}(4\rho_T/100)$. The same band bound $K$
therefore applies with the new side. Finally
\[
 K/m\le z^{2-\sigma},\qquad r\le z^{2-\sigma}\le z^{19/10},
 \qquad CH\le z^{-2\sigma}k^2/m
\]
for sufficiently small $a_0$. The area in \eqref{gain26}
is at most $8KM/k^2$, which proves (G1).

For general profiles we apply the two indicator estimates
on each dyadic shell. Let $Q_0$ be a unit cube and use $g_i$
in the definition of $\mathcal V$ in place of $f_i$.
We seek (G2) in the form
\begin{equation}\label{bandprofile26}
 \left|\left\{\sum_i g_i(\pi_i x)\ge k\right\}\cap Q_0\right|
   \lesssim_u K M k^{-2}D_0^{u-2},
 \qquad D_0=\sqrt{m(K+H)}/k\le c_u .
\end{equation}
Take $2<u<3$ and choose $\epsilon>0$ with
$2\epsilon<\sigma$ and $3\epsilon<(3-u)\theta$.
Drop values below $k/(2m)$, and on each remaining dyadic
shell $\eta/2<g_i\le\eta$ write $a=k/(m\eta)\le2$.
The events with at least $l=c k a^\epsilon/\eta$ hits
of the shell indicators cover the level set upon taking the
union over $\eta$, since $\sum_\eta\eta l<k/2$ for small
fixed $c=c_\epsilon$. Also $l/m=c a^{1+\epsilon}\le a_0$,
the small fraction in (G1). Let $M_\eta$ be the squared
profile mass in the shell. Its indicator area sum is at most
$4M_\eta/\eta^2$, and
\[
 K+4H/\eta^2\le 4D_0^2 m a^2
              \le (l/m)^{-\sigma} l^2/m .
\]
The second inequality uses $(1+\epsilon)(2-\sigma)<2$
and small $c_u$ after fixing $c$. Thus (G1) gives cost at
most $C K M_\eta k^{-2}a^{\theta-2\epsilon}$.
A second bound is $C K M_\eta k^{-2}D_0 a^{-3\epsilon}$.
Indeed for $D_0\le c' a^\epsilon$ apply (G3), since
$m^{1/20}K^{19/20}\le\sqrt{mK}$ for $K\le m$.
Otherwise the first bound suffices. Take the geometric mean
with weights $3-u,u-2$. The power of $a$ is positive by
the choice of $\epsilon$, and $\sum_\eta M_\eta\le M$.
This proves \eqref{bandprofile26}.

For the other range we retain the second estimate without
interpolation. For each $\lambda>0$ we have
\begin{equation}\label{eq:near-cubic}
 \mathcal V(k)\lesssim_\lambda K M k^{-2}D_0(m/k)^{3\lambda}
 \quad\text{if}\quad D_0\le c_\lambda(k/m)^\lambda .
\end{equation}
Indeed use $l=c_\lambda' k a^\lambda/\eta$ in the same covering,
with $c_\lambda'$ fixed first. Since $a\ge k/m$, we have
$\sqrt{m(K+4H/\eta^2)}\le 2 k D_0/\eta\ll l$.
Hence (G3) applies to each shell and costs
$C_\lambda K M_\eta k^{-2}D_0 a^{-3\lambda}$.
Sum using $a^{-1}\le m/k$. This argument uses no moment
hypothesis.

\subsection{The single-band estimate and its normalization}
\label{sec:bandfix26}
We first pass to a finite list of directions, then partition
the spatial cubes according to the size of the projected
profiles. The subdivision separates two tasks. The sum of the local
averages controls the measure discarded at each step, while the
individual averages determine when to apply (G2) or (G3).

\begin{lemma}\label{lem:line28}
Let $\nu$ be a probability on $\mathbb S^2$ with bounded logarithmic moment of order $s>1$
and $|c(v)|\le1$.
\begin{enumerate}
\item For fixed large $T$, $N=T^s$ and $C_*>0$, there are
equal-weight lists $\nu_m=m^{-1}\sum_i\delta_{v_i}$, $m\to\infty$,
and coefficients $|c_i|\le1$ such that $\nu_m\to\nu$ and
$m^{-1}\sum_i c_i\delta_{v_i}\to c\nu$ weakly, with
\begin{equation}\label{sample28}
 \sup_{|\omega|=1}\#\{i: |v_i\cdot\omega|\le e^{-U/C_*}\}
 \lesssim_{s,C_*}m U^{-s},\quad C_0\log(2N)\le U\le T .
\end{equation}
\item Tile space by cubes $W$ of side $a$. For $H_i\in L^2$
with Fourier support in $|v_i\cdot\xi|\le C/a$, take continuous
representatives along almost all fibers. Then
\begin{equation}\label{fiberline28}
 \sum_{i,W}a\int_{v_i^\perp}
 \sup_{\{t:z+t v_i\in\overline W\}}|H_i(z+t v_i)|^2\,dz
 \lesssim_C\sum_i\|H_i\|_2^2,
\end{equation}
with empty suprema set to zero.
\end{enumerate}
\end{lemma}
\begin{proof}
Partition the sphere into cells of vanishing diameter below
$e^{-T/C_*}$. Replace nonnull cells by representatives with
coefficients the conditional means of $c$, rounding the
probabilities to rationals with total error tending to zero
below $T^{-s}$. This gives both weak limits. The moment
bound at twice the band width yields \eqref{sample28}.

For \eqref{fiberline28}, reproduction by a Schwartz kernel on
the line and Cauchy--Schwarz bound the squared supremum by
\[
 C_M\int_\R |H_i(z+t v_i)|^2
  (1+\operatorname{dist}(z+t v_i,W)/a)^{-M}\,\frac{dt}{a}.
\]
The suprema are measurable by continuity along the fibers.
For fixed $i,z$ only boundedly many closed cubes meet each
segment of length $a$, so the weights for cubes meeting the
line sum uniformly if $M>2$. Integrate and sum.
\end{proof}

Both the time averages and the directional distribution
estimates require local control of these profiles. A single
subdivision will provide that control. On disjoint root cubes $W$ take
nonnegative profiles $P_{iW}$ on $v_i^\perp$, $1\le i\le m$,
and put $F=\sum_{W,i}\ell(W)\int P_{iW}^2$.
Subdivide $J$ times, using relative side $\delta_j$ at step
$j=0,\ldots,J-1$. For fixed $H_0,L>0$ discard children $Q$
for which
\[
 \sum_i b_i(Q)>2^{j+1}H_0,\qquad
 b_i(Q)=\ell(Q)^{-2}\int_{\pi_i(10Q)}P_{iW}^2 .
\]
If $w\ge0$ has average at most $\rho$ on these cubes, the
discarded $w$-mass is $O(\rho F/H_0)$. Indeed at each
generation $\sum_{Q,i}|Q|b_i(Q)\lesssim F$, since a line meets
$O(\ell(W)/\ell(Q))$ tenfold dilates per root.

For every surviving point assign each $i$ to the first step
$j$ with $b_i(Q_{j+1})\le t_j=2^{(L+1)(j+1)}H_0/m$ on its
chain. At most $m2^{-LJ}$ remain unassigned. At a parent
$P=Q_j$ keep only the indices failing the preceding individual
test there (all at $j=0$). Restrict each profile to $\pi_i P$
and to centers where its squared integral on the disk of radius
$\delta_j\ell(P)$ is at most $t_j(\delta_j\ell(P))^2$.
This keeps the assigned values, since the centered disk lies
in $\pi_i(10Q_{j+1})$. The filtered profiles satisfy
\begin{equation}\label{filtered28}
 m'\le m2^{-Lj},\qquad H'\lesssim_L 2^j H_0,\qquad
 \sum_{P,i}\ell(P)\int P_{iW,\mathrm{filtered}}^2\lesssim F
\end{equation}
at this generation. For $j>0$ the parent passed the test for the sum, so
$m't_{j-1}\le2^j H_0$. This proves the list bound, which is
automatic at $j=0$. Cover the retained part of each disk by
a bounded number of disks of the same radius with retained
centers. The sum $H'$ of the suprema of the squared averages
is thus at most $C m't_j\lesssim_L 2^j H_0$. The
last bound is the same line count as above.

We first apply this subdivision to an average over a single
time interval. For $D\ge1$ put $\chi_D(\xi)=\psi(2^{-D}|\xi|)-\psi(4|\xi|)$.
Given the probability $\nu$ and the
coefficient $c$ in Lemma~\ref{lem:line28}, let $F_I$ have symbol
\begin{equation}\label{up:eq:avg}
 \chi_D(\xi)|I|^{-1}\int_I\int c(v)\psi(e^t v\cdot\xi)\,d\nu(v)\,dt ,
 \qquad I\subset[T,2T],\quad T\ge2,\quad |I|>0.
\end{equation}
For the normalized even kernel in Section~\ref{sec:cz25} we
also write $\mathcal A_I=F_I$. Set $N=T^s$, $B=T/|I|$ and
\[
 \mathcal E_T(g)=V(g)=N\int|\widehat g(\xi)|^2
      \nu\{|v\cdot\xi|\le8e^{-T}|\xi|\}\,d\xi .
\]

\begin{proposition}[Common interval estimate]\label{up:prop:block}
Let $s>1$, $u>1+3s/2$, $u\ne3$, and set
$p_0=\min(u,3)$, $\beta=1+p_0/2$. For $g\in L^2$, $|g|\le1$,
and $y>0$,
\begin{equation}\label{bandavg26}
 |\{|F_Ig|>y\}|\lesssim_{s,u} B^{3s/2} N^{-\beta}y^{-u} V(g).
\end{equation}
In particular if $B\le10$ and $v>\max(3,1+3s/2)$, then
\begin{equation}\label{up:eq:energyv}
 \|\mathcal A_I g\|_v^v\lesssim_{s,v}N^{-5/2}\mathcal E_T(g).
\end{equation}
Both conclusions hold for the empirical lists of
Lemma~\ref{lem:line28} with $C_*=10^4$ in \eqref{sample28}.
\end{proposition}

\begin{proof}
The gain in $N$ is $N^{-1-u/2}$ below $u=3$ and
$N^{-5/2}$ above it. To obtain the latter we can afford a small
loss in $y$ in \eqref{eq:near-cubic}. When $u<3$ take $\lambda=0$,
and when $u>3$ choose
$\lambda=(u-3)/6$. Thus $p_0+3\lambda\le u$ and
$(1+\lambda)(p_0-2)\le u-2$.
Uniformity in $D$, the time interval and the sample size is
essential. For large $T$ use \eqref{sample28} with $C_*=10^4$.
Write $F_I g=m^{-1}\sum_i h_{i,I}$, with $h_{i,I}$ the term of \eqref{up:eq:avg} for $v_i$ including
$c_i$, and compute $V$ with this same list. Since $\chi_D$
vanishes for $|\xi|\le1/4$, the contributing directions
lie in the strip used in $V$. The radial convolution is a
difference of two dilates of fixed Schwartz kernels and the
line convolutions have uniform mass. Plancherel and the strip
count at $U=T$ give
\[
 \begin{aligned}
 \|h_{i,I}\|_\infty&\le C_0,&
 \sum_i\|h_{i,I}\|_2^2&\lesssim m V(g)/N,\\
 \|F_I g\|_2^2&\lesssim N^{-2}V(g),&
 V(g)&\lesssim\|g\|_2^2 .
 \end{aligned}
\]
Thus the best constant $A$, enlarged to at least one, in
\eqref{bandavg26} for fixed $T,D$ and sample, uniform over
$g,I,y$, is finite, at most $C N^{\beta-2}$. For bounded $T$
the same proof with the trivial strip count suffices directly.

Divide $I$ into $R$ equal children, $R$ a large fixed integer.
Either a child exceeds $Ry/8$ in modulus or two nonadjacent
children exceed $y/4$, since otherwise the mean of the
moduli is at most $y/2$. The former event costs at most
$8^u R^{1+3s/2-u}A$ times the right side of \eqref{bandavg26}
without its constant. Choose $R$ so that this is at most $A/4$.
For a nonadjacent pair in increasing time order let
$U=|I|/R$, $B'=T/U$. We bound its intersection by
\[
 (\omega A+C_\omega)(B')^{3s/2}N^{-\beta}y^{-u}V(g)
\]
for any fixed $\omega>0$. It suffices to work with $0<y\le C_0$.
The quadratic bound suffices if $U<\sqrt T$ or
$y^{1+\lambda}\le C_{\rm cut}(B')^{s/2}N^{-1/2}$. Indeed the ratio
to the required estimate is bounded by a constant times
$N^{(p_0-2)/2}y^{u-2}/(B')^{3s/2}$. In the first case
$(B')^{3s/2}\ge N^{3/4}$, and in the second the numerator
is at most $C(B')^{s(p_0-2)/2}$ by the choice of $\lambda$.
We fix $C_{\rm cut}$ below depending on $\omega$.

Rescale $x_{\rm old}=a x$ where $a=\exp(\inf I_2)$ for the
later child. Put $V'=a^{-3}V(g)$ and call the two rescaled
events $E_1,E_2$. On every cube $P$ of side $\ell\ge e^{-U/2}$
one has
\[
 |E_1\cap P|\le \rho |P|,\qquad
 \rho=C A(B')^{3s/2}N^{-\beta}y^{-u}.
\]
Indeed the line scales in the first child are at most $e^{-U}$
in the new units and the radial scales are at most $4/a$.
Replacing $g$ by $g\one_{3aP}$ costs $O_M(e^{-MU/2})$ on
$P$ by the Schwartz tails, less than $y/8$ for large $T$.
Apply the definition of $A$ in original coordinates and
$V(g\one_{3aP})\lesssim a^3|P|$. The local volume estimate thus uses the recursive
constant $A$, while the global energy remains that of $g$.

Tile by unit cubes $W$ and take $g_{iW}$ to be $C_0^{-1}$
times the fiber supremum of $|h_{i,I_2}(a x)|$ in $\overline W$.
The rescaled longitudinal frequency is at most two. Thus
\eqref{fiberline28} gives $\sum_{W,i}\int g_{iW}^2\lesssim mV'/N$.
On $E_2\cap W$ the profiles sum to more than $my_0$,
$y_0=y/(4C_0)$.

Choose $L>10(s+1)+20/(p_0-2)$ and the first $J\ge1$ with
$2^{-LJ}\le y_0/4$. Starting at $W$ subdivide successively
with relative sides $\delta_j=1/\lceil r_j^{-200}\rceil$,
$r_j=\exp(-10^{-5}U2^{-j})$, $0\le j<J$.
Since $J\le C+(\log_2 N)/(2L)$ we have $U2^{-J}\gg\log(2N)$
for large $T$, and
$\sum_{j<J}\log(1/\delta_j)\le .004U+J\log 2\le U/2$.
Thus the density bound holds down to the last generation
and the band count at $r_j$ is at most
$K_j=C_s m(B')^s2^{sj}/N$, by sampling at $.1 U2^{-j}$.

Apply the common subdivision to $g_{iW}$ with $w=\one_{E_1}$
and $H_0=C'_\omega m/N$. The discarded mass is
$O(\rho mV'/(NH_0))$, absorbed by the $\omega A$ term for
large $C'_\omega$. Unassigned directions contribute at most
$my_0/4$. Thus on the remaining intersection some step
contributes more than $k_j=2^{-j-2}my_0$.
By \eqref{filtered28} each parent has list size at most
$m_j=m2^{-Lj}$ and density sum at most $H_j=C_L2^jH_0$. Hence
\[
 \sqrt{m_j(K_j+H_j)}\lesssim_{\omega,L}
     m2^{-(L-s)j/2}(B')^{s/2}N^{-1/2}.
\]
Use the actual list size at each parent, capping $K_j$ by it
and omitting lists of size below $k_j$. The ratio of threshold
to list size is at least $k_j/m_j\gtrsim y$. Moreover
\[
 \frac{\sqrt{m_j(K_j+H_j)}}{k_j}
 \lesssim_{\omega,L} 2^{(1-(L-s)/2)j}
             \frac{(B')^{s/2}}{y\sqrt N}
 \le C_{\omega,L} C_{\rm cut}^{-1} y^\lambda .
\]
Choosing $C_{\rm cut}$ last, we can apply \eqref{bandprofile26} if
$u<3$ and \eqref{eq:near-cubic} if $u>3$. On returning from a
unit cube to $P$, each planar squared integral acquires a factor
$\ell(P)$. Using \eqref{filtered28}, the total volume is bounded by
\begin{align*}
 &C_{\omega,L}y^{-3\lambda}(mV'/N)
       \sum_{j<J} K_j k_j^{-p_0}
              [m_j(K_j+H_j)]^{(p_0-2)/2}\\
 &\qquad\lesssim_{\omega,L}(B')^{sp_0/2}N^{-\beta}
 y^{-p_0-3\lambda} V'
       \sum_{j\ge0}2^{j(s+p_0-(L-s)(p_0-2)/2)} .
\end{align*}
The series converges, $sp_0/2\le3s/2$ and $p_0+3\lambda\le u$.
Undoing the dilation multiplies $V'$ by $a^3$. There are at
most $R^2$ pairs and $B'=RB$. Thus, after choosing $R$ as above,
\[
 A\le 1+\tfrac14 A+R^{2+3s/2}(\omega A+C_\omega).
\]
Take $\omega$ with $\omega R^{2+3s/2}<1/4$, then fix the
discard threshold and $C_{\rm cut}$. This bounds $A$
independently of $T,D$ and the sample.

The weak limits in Lemma~\ref{lem:line28} and the continuity
of the integrated symbol give $L^2$ convergence by dominated
convergence. For almost every $\xi$ the energy strip boundary
is $\nu$-null by Fubini, so the energies converge too. Fatou
on strict level sets along an almost everywhere converging
subsequence proves \eqref{bandavg26}. Finally choose
$\max(3,1+3s/2)<u<v$ and integrate \eqref{bandavg26}
against $v y^{v-1}\,dy$ up to the uniform supremum bound.
This gives \eqref{up:eq:energyv} for $B\le10$.
\end{proof}

To deduce \eqref{single25} for $1<s<6/5$ and $1+3s/2<u<3$,
we rescale each original band separately.
Put $D=D_i$, $\lambda=\lambda_{ib}$,
$g(x)=C^{-1}f_{ib}(2^\lambda x)$, where the convolution
bound for $\Delta_{b,D}$ gives $|g|\le1$. The rescaled
frequency $2^\lambda\xi$ has length in $[1/2,2^D]$ on the
original band, so $\chi_D$ is one there. Translate time
by $-\lambda$ and multiply by $\log_e2$. Split the resulting
interval at $6D\log_e2$ and use $T=3D\log_e2$ or $6D\log_e2$
on the respective parts. Both are at least two, and each
piece lies in $[T,2T]$. If its length in the original time
is $r'D>0$, then $B\le6/r'$, $N\asymp N_i$, and
\[
 V(g)\lesssim 2^{-3\lambda}N_i
   \int |\widehat f_{ib}(\xi)|^2
       \nu\{|v\cdot\xi|\le8\cdot2^{-3D}|\xi|\}\,d\xi .
\]
The corresponding $z_{ib}$ at $2^\lambda x$ equals
$C r'\sqrt{N_i} F_Ig(x)$. Thus \eqref{bandavg26} gives
the original-volume bound by the last integral times
$C h^{-u}(r')^{u-3s/2}$, since
$2^{3\lambda}2^{-3\lambda}=1$ and
$N_i^{u/2-\beta+1}=1$. Split the threshold between the two
pieces, use $r'\le r$ and sum the integrals over the disjoint
radial supports. This proves \eqref{single25}.

\subsection{Directional distribution estimates for the deletions}
The two deletions use the same subdivision. At each step we
retain the original list for (G1), whereas (G3) exploits the
smaller number of remaining directions.

Let $1<s<6/5$, $n=d^s$ with $d$ large, and let $\nu$ be a
probability measure with bounded logarithmic moment of order $s$.
Take disjoint cubes $C$ of common log side $b+ud+O(1)$, with
$u=.57$ or $.8$. Suppose $0\le w\le1$ is integrable, supported
on their union, and has average at most $D/n$ on subcubes of log
side at least $b+(u-.06)d$. Assume that on each $C$ we have
measurable profiles satisfying
\[
 |X(x,v)|\le P_{Cv}(\pi_v x),\qquad
 \sum_C\ell(C)\iint P_{Cv}(z)^2\,dz\,d\nu(v)\le F<\infty ,
\]
where $\pi_v$ is projection onto $v^\perp$. By \eqref{fiberline28}
we can take $F\lesssim\iint|X|^2$ when the longitudinal
frequency satisfies $|v\cdot\xi|\lesssim2^{-b-d}$.

\begin{proposition}\label{onehit24}
For $0<t\le C'\sqrt n$ put $A_t(x)=t\nu\{v:|X(x,v)|\ge t/2\}$.
For $0<\epsilon<\min(\theta,\sigma)/1000$, with $\theta,\sigma$
as in Section~\ref{single26}, the one-shell estimate is
\begin{equation}\label{eq:boot24shell}
 \int w A_t\lesssim t^{-\epsilon}
 \big(\|w\|_1+(1+D)F/n\big).
\end{equation}
If $0<r<1$, $n\ge r^{-10}$ and $D\lesssim r^{1.9}$, the
one-hit estimate at small density is
\begin{equation}\label{onehit24bound}
 \int w A_t\lesssim r^{1/10}\|w\|_1+r^{3/10}F/n .
\end{equation}
The constants may depend on $s,\epsilon,C'$, the implicit
density constant and the moment bound.
\end{proposition}

\begin{proof}
For \eqref{eq:boot24shell} it suffices to treat large $t$,
since $A_t\le t$. This estimate also gives \eqref{onehit24bound}
when $r$ is bounded away from zero and $t\ge1$. For $t<1$
and such $r$ use $A_t\le1$. We may therefore assume $r$ small
in the second case. Set
\[
 (z,h)=
 \begin{cases}
 (t^{-\epsilon},t^\epsilon)&\text{in \eqref{eq:boot24shell}},\\
 (r^{1/10},r)&\text{in \eqref{onehit24bound}} .
 \end{cases}
\]
Levels below $z$ cost at most $z\|w\|_1$. For $z\le l\le t$ put
\[
 H_*=h\max(1,l^{3/2}),\qquad
 J=\lceil M^{-1}\log_2(16t/l)\rceil .
\]
Choose a fixed integer $M>100(1+s)$ large enough that
$2^{(s+2)J}\lesssim t^\epsilon$ in the first case.
Since $t/l\lesssim n^{.51}$ in both cases, $d2^{-J}\to\infty$.
For $0\le j<J$ subdivide each parent at relative side
$2^{-\lceil200cd2^{-j}\rceil}$ and use band width $2^{-cd2^{-j}}$,
where $0<c<10^{-4}$ is fixed. The loss in log side is at most
$400cd+J$, so the density bound holds throughout.

First take an equal-weight list of $m$ directions satisfying
the band bounds $K_j\lesssim m2^{sj}/n$ at the indicated widths.
Apply the common subdivision with $L=M$, $H_0=mH_*$, $\rho=D/n$
and energy at most $mF$ for the empirical probability.
The discarded $w$-mass is $O(DF/(nH_*))$. At most
$m2^{-MJ}\le ml/(16t)$ directions remain unassigned.
Thus on $\{A_t>l\}$ outside this loss some step contributes
at least $k_j=c_0 2^{-j}ml/t$ hits, where
$0<c_0<\min(1/8,a_0)$ is fixed. Use the indicators of filtered
profiles at level $\ge t/2$. By \eqref{filtered28}, on each parent
the list size and density sum satisfy
\[
 m'\le m2^{-Mj},\qquad H_j\lesssim_M m2^j H_*/t^2 .
\]
At each step the sum of the indicator areas times the respective
parent sides is $O(mF/t^2)$.

For \eqref{eq:boot24shell} pad the list with empty sets to restore
all $m$ original directions. Then $k_j/m\le a_0$ and
\[
 \frac{K_j+H_j}{k_j^2/m}
 \lesssim_M t^{2\epsilon}\max(l^{-2},l^{-1/2})
 \le (k_j/m)^{-\sigma}
\]
with room for the implicit constant when $t$ is large.
Indeed for $l\le t^{1/2}$ we compare $t^{4\epsilon}$ with
$t^{\sigma/2}$, and for $l>t^{1/2}$ use $t^{2\epsilon-1/4}$.
Apply (G1) and sum the area costs using
$\sum_{j<J}2^{(s+2)j}\lesssim t^\epsilon$. Since $w\le1$,
\[
 \int_{\{A_t>l\}}w\lesssim
 \left(D/H_*+t^\epsilon(l/t)^\theta l^{-2}\right)F/n .
\]
Integrating from $z$ to $t$ costs
$O(Dt^{-\epsilon}+t^{2\epsilon-\theta})F/n$ as required.

For \eqref{onehit24bound} use (G3) on the unpadded list,
omitting parents with $m'<k_j$. Indeed,
\begin{align*}
 \sqrt{m'H_j}/k_j
    &\lesssim_M 2^{-(M-3)j/2}\sqrt{H_*}/l,\\
 (m')^{1/20}K_j^{19/20}/k_j
    &\lesssim 2^{(20+19s-M)j/20}n^{-19/20}t/l .
\end{align*}
Both bounds are sufficiently small by $l\ge r^{1/10}$ and
$n\ge r^{-10}$. Multiplying the area sum by
$K_j\sqrt{m'H_j}/k_j^3$ costs at most
$C_M 2^{(3+s-(M-1)/2)j}(\sqrt{H_*}/l^3)F/n$.
Summing over $j$ and integrating over $z\le l\le t$,
including the discarded mass, costs at most
\[
 C_M(D/r+\sqrt r(1+z^{-2}))F/n\lesssim r^{3/10}F/n .
\]

For general $\nu$ take independent samples. For fixed $d,t,z$
only finitely many widths occur. Finite nets of normals at
each width, doubling the width in the moment bound, and the
strong law give the band counts eventually. Applying the same
law after spatial integration gives convergence of both the
profile energy and $\int w A_t$.
\end{proof}

\subsection{The preliminary deletions and unbounded target sets}

We prove the sparse deletions used in
Sections~\ref{raw25} and~\ref{join25} using only the small-density
estimate \eqref{onehit24bound}. At fixed $i,P$ put $d=d_i$,
$n=n_i=d^s$, $b=b_P$. Let $w$ be the indicator of the
\emph{matched active points actually deleted} at one step.
For either the nominal or the mother deletion, $w$ has average
at most $n^{-1-\eta}$ on every cube of the corresponding grid
partition. Covering gives average $O(n^{-1-\eta})$ on all cubes
of log side at least $b+.61d$. This does not require a lower
bound for the proportion of active subcubes inside a nominal cube.

Apply Proposition~\ref{onehit24}, specifically
\eqref{onehit24bound}, with $b'=b+.10d$ and $r_0=n^{-\eta/2}$.
Indeed $n\ge r_0^{-10}$ for $0<\eta<1/10$ and
$n^{-\eta}\le r_0^{1.9}$. The profile cubes have side
$L=2^{b+.90d}$. Since $L|v\cdot\xi|\lesssim 2^{-.10d}$,
\eqref{fiberline28} controls the profile energy $F_{iP}$ on
all cubes meeting the support of $w$ by the global directional
energy.
When using localized energies in Section~\ref{raw25}, the
contribution from outside the $2^{b+2d}$ neighborhood of the
mask is $O_N(n2^{-Nd})$ times the total volume of the profile
cubes, by increasing the decay order. Their volume summed over
bins is at most $C2^{3d} n^{C_0}e_0$ as in that section.
Hence the same localized bound holds up to $O(2^{-d}e_0)$
summed over bins.

For $0<u\lesssim\sqrt n$ the estimate now reads
\[
 u\int w\,\nu\{|U_{iP}|\ge u\}
 \lesssim r_0^{1/10}\|w\|_1+r_0^{3/10}F_{iP}/n .
\]
Below $r_0^{1/10}$ use the trivial estimate. Above it there
are $O_\eta(1+\log(1/r_0))$ dyadic levels since
$\|U_{iP}\|_\infty\lesssim\sqrt n$. Consequently
\[
 \iint w(x)|U_{iP}(x,v)|\,d\nu(v)\,dx
 \lesssim_\eta n^{-.04\eta}
 \big(\|w\|_1+F_{iP}/n\big).
\]
The masses sum to at most the original set measure at each
depth by label disjointness. Summing the energies as in the
respective applications and using geometric growth of $n_i$
gives the claimed arbitrary power saving in the size parameter
by increasing the minimum depth.

If $F$ has finite measure and is unbounded in
Proposition~\ref{raw25thm}, intersect the target set of each
group with a large ball for the use of Theorem~\ref{joint26}.
Keep the full masks, weights and classes unchanged. The bound
for the measure of these target sets is independent of the
ball because the valid fractions used for the disk tests
still sum to at most one. Monotone convergence then gives
the asserted estimate for the original groups.

\subsection{The scalar density estimate at one depth}
We prove the two scalar density bounds used in
Section~\ref{join25}. We require $1<s<2$, $d=d_i\gg1$,
$n=d^s$, $D=D_i$, $d\le8D$ and $\|f_i\|_\infty\le1$.
Work with one of the two time averages and at most one bin $P=P(b)$
per original band in the fixed residue class. Write
\[
 g_b=\kappa_b(1-\mathcal P_{b_P+.01d})\Delta_{b,D}f_i,
 \quad X_{btv}=\sqrt n\,c(v)P_{tv}g_b,
\]
\[
 F=\sum_b\av_{t\in J_b}\int\|X_{btv}\|_2^2\,d\nu(v),
\]
where $|\kappa_b|\le1$ includes the scalar coefficient, and
$J_b$ is the nonempty time interval in this average. It has length
comparable to $d$, is contained in $[\lambda_{ib}+3D,\lambda_{ib}+7D]$
and starts at or above $b_P+d$. These facts and disjoint radial
supports give $F\lesssim nB_i$, $\sum_b\|g_b\|_2^2\lesssim
\|f_i\|_2^2$ and $\|g_b\|_\infty\lesssim1$ by the kernel bounds.

Let $G_b$ be unions of disjoint cubes of a common side for each
$b$, at least $2^{b_P+.04d-1}$, all contained in a set $G$ of
finite measure. For $0<\zeta\le1$, put $X_{bv}=\av_{t\in J_b}X_{btv}$.
We claim that
\begin{equation}\label{scalarcut26}
 \sum_b\int_{G_b}\left|\int X_{bv}\,d\nu(v)\right|^2
 \lesssim \frac{\zeta F+\sqrt{F|G|}}{n}
             +2^{-\zeta d}\sum_b\|g_b\|_2^2 .
\end{equation}
On a cube of side $R$ multiply by a translated and dilated
Schwartz function of modulus at least one there with frequency
support in $|\xi|\le 1/(100R)$. Before multiplication we have
$|\xi|\ge2^{-b_P-.01d}$ and $|v\cdot\xi|\le 2^{1-b_P-d}$.
Afterwards $|v\cdot\xi|/|\xi|\lesssim 2^{-.03d}$.
Plancherel and angular Cauchy--Schwarz give a factor $C/n$
on squaring. For each $b$ the sum of squared cutoffs is bounded
by $H=C M\one_G$, by summing the decaying tails over annuli
and using disjointness at a common side. Thus it suffices to
estimate $\sum_b\iint H|X_{bv}|^2$ before division by $n$.
Here $\|H\|_\infty\lesssim1$ and $\|H\|_2^2\lesssim |G|$.

Expand the square. The part $|t-t'|\le\zeta d$ costs $O(\zeta F)$
by the time density. For $t<t'-\zeta d$ transfer $P_{tv}$ onto
$H\overline{X_{bt'v}}$. The commutator with $\overline{X_{bt'v}}$
applied to $H$ has $L^2$ norm at most
$C2^t\|H\|_\infty\|\partial_v X_{bt'v}\|_2
\lesssim \sqrt n\,2^{t-t'}\|g_b\|_2$
by the first kernel moment. Pairing with $\sqrt n c(v)g_b$
gives the last error in \eqref{scalarcut26} after division.
The opposite ordering is conjugate.

Replace $P_{tv}H$ in the remaining pairing by $\mathcal P_t H$.
The difference averaged over $J_b$ with the indicator
$\one_{\{t<t'-\zeta d\}}$ has symbol bounded by
$C\min(1,L/d)$, where $L=\log_2(1/|v\cdot\xi'|)$.
Indeed the cutoff in $t$ is translated by $L$, and the difference
is supported in an interval of length $L+1$. For $L<1$ its
size is $O(L)$ by the mean value theorem. Hence at most
$C(1+L/D)$ bands contribute by the spacing $32D$.
The sum of squares is bounded uniformly in the truncations by
\[
 C(1+L/D)\min(1,L/d)^2\lesssim_s (L/d)^s .
\]
Thus its integral in $v$ is $O(1/n)$. Plancherel and
Cauchy--Schwarz against $\sqrt n c(v)g_b\overline{X_{bt'v}}$
give a cost $O(\sqrt F\|H\|_2)$.

For the isotropic term, the original angular strip gives
$\|\int\overline{c(v)}X_{bt'v}\,d\nu(v)\|_2^2
\lesssim n^{-1}\int\|X_{bt'v}\|_2^2\,d\nu(v)$.
The same cost follows once we check
\[
 \sum_b\int |g_b|^2\sup_{t\in J_b}|\mathcal P_t H|^2
                     \lesssim \|H\|_2^2 .
\]
At a point where the supremum exceeds $y$, its dyadic cube of
log side $\lfloor\inf J_b\rfloor$ lies in $\{MH>c'y\}$ by
Schwartz decay. On every maximal dyadic cube $Q$ in this set,
sum $\int_Q|g_b|^2$ over bands with $\inf J_b<\log_2\ell(Q)+1$,
where $\ell(Q)$ is side length. For $f_i\one_{5Q}$ the sum is
$O(|Q|)$ by disjoint radial supports. For the exterior part,
all kernels defining $g_b$ have scales at most $2^{\lambda_{ib}+9D}$
since $b_P+d\le\inf J_b$. Their convolutions have rapid integral
decay beyond this scale, uniformly in the smaller radii.
There is at most one band with $\lambda_{ib}+9D\ge\log_2\ell(Q)$
because $\inf J_b\ge\lambda_{ib}+3D$ and the spacing is $32D$.
Use the supremum bound there and sum the other tails geometrically.
Integrating the resulting bound $C|\{MH>c'y\}|$ against $2y\,dy$
proves the assertion and \eqref{scalarcut26}.

For the initial deletion every discarded small cube lies in
$G=\{M\one_E>n^{-1+\delta}/27\}$, taking the uncentered cube
maximal operator. Indeed the triple of the offending intersecting
cube contains the small cube. Thus $|G|\lesssim n^{1-\delta}e$.
Take $\zeta=n^{-\delta}$, $0<\delta<1/20$, and sum over
$O(\Lambda)$ slots and the two time averages. The three terms
cost at most
\[
 C\Lambda\left(n^{-\delta}B_i+n^{-\delta/2}\sqrt{eB_i}
                       +2^{-\sqrt d}\|f_i\|_2^2\right).
\]

\subsection{Scalar tests with a variable lower radius}\label{scalar26}

The scalar tests in Sections~\ref{sec:aux25} and~\ref{join25}
use the increasing sides of Theorem~\ref{joint26}, with
fixed parameters and no loss in the number of ranks.

Let $F$ be the disjoint union of finitely many bounded measurable
sets $F_\gamma$. Work with a separate list of cubes in each group,
as in Theorem~\ref{joint26}, with spacing $\rho d_h$,
$n_h=d_h^s$ and $s>1$. Use the same moment hypothesis on $\nu$.
The depths grow by factors of at least two and the least testing
depth $d_{\min}$ is sufficiently large as a power of $2/\rho$.
All lists may be taken finite. In each group let $l$ specify the
lower log radius of deposits. Suppose
\[
 \sum_{h,b,Q:\, b+.15d_h\ge l(x)+.01d_h}
       \beta_Q\one_Q(x)\ge 2L\qquad (x\in F_\gamma).
\]
We can truncate the weights at $2L$ without loss, or use any
given weights bounded by $4L$. Write
$R_Q=2^{\lfloor b+d_h/2\rfloor}$,
$G_Q=(1+\operatorname{dist}(\cdot,Q)/R_Q)^{-8}$.
Let $V_\gamma(x,v)$ be a common complex function in the group,
with $|V_\gamma|\le 3T$ and
$|M_\gamma(x)|>Y>0$ on $F_\gamma$, where
$M_\gamma(x)=\int V_\gamma(x,v)\,d\nu(v)$.
One can set $V_\gamma$ equal to zero off its first target cell.
We specify the local oscillation and deposit hypotheses below.
With $\mathcal E$ the bound for the signed sum of all admissible
deposits as in Section~\ref{sec:aux25}, we prove
\begin{equation}\label{scalartest26}
 LY|F|\lesssim_s L\mathcal E+
 \left(\rho^{-1}|F|\sum_\gamma\sum_{h,b,Q}
       \frac{\beta_Q^2}{n_h}\iint
         G_Q(x)|V_\gamma(x,v)|^2\,dx\,d\nu(v)\right)^{1/2}.
\end{equation}

To choose averaging radii that respect the pointwise lower
bound, we first majorize the prescribed radius in each group
$\gamma$ by a Lipschitz function. Set
\[
  2^{\lambda(x)}=\sup_{y\in F_\gamma}(2^{l(y)}-|x-y|)_+ .
\]
This is finite by the coverage and finite lists. It is positive
on $F_\gamma$ and is $1$-Lipschitz before taking logarithms.
In particular $\lambda\ge l$, and
\begin{equation}\label{scalarsep26}
 \lambda(x)>\lambda(y)+2\quad\Longrightarrow\quad
 |x-y|\ge 2^{\lambda(x)-1}.
\end{equation}
For a fixed $x$ take any $y$ contributing more than half the
supremum. The cubes counted in the coverage at $y$ satisfy
$\operatorname{dist}(x,Q)\le2^{l(y)}\le2^{b+.14d_h}$
and $b+.15d_h\ge\lambda(x)+.01d_h-1$.
Thus the initial copies through $x$, with spatial weights
\[
 a_{hb}(x)=\sum_Q\beta_Q
        (1+\operatorname{dist}(x,Q)/R_Q)^{-12},
\]
supply at least $1.9L$ in total at log sides
$\lfloor b+.15d_h\rfloor\ge\lambda(x)$.
The indicated weights are $O(L)$ by fixed-side packing.
No choice of $y$ enters the operators.

Use $q^{s+2}=\theta=.995$, $c=.01(1-q)$ and the copies
\[
 D=q^j d_h\ge\sqrt{2d_h},\qquad
 p_0=\lfloor b+.35d_h-.20D\rfloor,\qquad j=0,1,\ldots .
\]
Take $\theta^j a_{hb}$ in decreasing order of $p_0$ up to mass
$L$ with fixed ties. At each $x\in F_\gamma$ the mass taken is
$L$, all at $p_0\ge\lambda(x)$. The part with
$p_0<\lambda(x)+2cD$ costs at most $.02L$. Indeed, as in the
root selection, there is at most one such positive copy per pair
$(h,b)$. All larger $j$ of that pair have been taken in full.
Thus the short amount is bounded by $(\theta^{-1}-1)$ times
the total mass taken, plus
$C_s L\rho^{-1}\sum_h d_h^{-(s+2)/2}$ from the last copies,
using $|b-\lambda(x)|\le d_h$ on the short ones.
The latter sum is small by the depth assumption.

On a translated common dyadic grid take the infimum of each
weight on each tile of log side $p_0$ before applying this same
priority rule. The new weights are constant on their tiles
and are at least $.99$ times the original amounts taken there
by nesting and $2^{p_0}/R_Q\lesssim 2^{-.15d_h}$.
The sum through any point is at most $L$. Under uniform
translation the expected integral of the original amounts
within $2^{-12}$ times the side of a tile boundary is at most
$6\cdot2^{-12}L|F_\gamma|$. Fix a translation attaining this
bound. Subdivide each tile into cubes of relative side $2^{-16}$,
keeping those meeting its indicated interior. Use their fourfold
dilates $P$ with the weight $\zeta_P$ of the tile. Their doubles
remain inside that tile. Omit doubles missing $F_\gamma$.
Writing $p=p_0-14$ for the log side of $P$, we have
\[
 \sum_P\zeta_P\one_{2P}\lesssim L,\qquad
 \sum_{\substack{P:\,x\in P/2\\\lambda(x)<p-cD}}\zeta_P
       \ge L/2
 \quad\text{on at least half of }F_\gamma .
\]
This follows by Markov's inequality and $cD>14$.
For later use, at each fixed $(h,b,j)$ and any
$0\le\chi_P\le\one_P$,
\begin{equation}\label{scalarenvelope26}
 \left(\sum_P\zeta_P\chi_P\right)^2
 \lesssim \theta^{2j} a_{hb}^2
 \lesssim \theta^{2j}\sum_Q\beta_Q^2G_Q .
\end{equation}
The second inequality uses Cauchy--Schwarz with the remaining
power $16$ of the spatial weight, summable at fixed side.

To bound the error from spatial averaging, choose a common
random $u$ for all $P$ corresponding to a fixed
triple $(h,b,j)$, uniformly among the even integers in
$[p-cD,p-cD/2]$.
Let $A_u$ be convolution with a smooth even probability bump
of radius $2^u$, and $L_{p,v}$ convolution along $v$ with a
smooth even probability bump of radius $2^{p-cD/4}$. Both
are dilations of fixed compactly supported kernels.
Put $B_{p,u,v}=(1-A_u)L_{p,v}$. For $g$ supported on $F_\gamma$
write $g_{<u}=g\one_{\{\lambda<u\}}$. We claim
\begin{equation}\label{scalarsq26}
 \sum_{h,b,j}\frac{D^s}{(1+j)^2}
    \mathbb E_u\int\|B_{p,u,v}g_{<u}\|_2^2\,d\nu(v)
       \lesssim_s \rho^{-1}\|g\|_2^2.
\end{equation}
Fix $j$, omitting $(1+j)^{-2}$. At this $j$ the $D$ increase
geometrically, and the $p$ at one depth have spacing at least
$\rho D/2$ and at least one. For common input $g$ the claim
holds uniformly in $u$. In fact
\[
 |\widehat B_{p,u,v}(\xi)|
 \lesssim \min(1,2^u|\xi|)
             (1+2^{p-cD/4}|v\cdot\xi|)^{-2}.
\]
For $\xi\ne0$ put $a_v=\log_2(1/|v\cdot\xi'|)$.
When $a_v\le cD/8$, put $y=2^{p-cD/4}|v\cdot\xi|$.
The bound is at most $C 2^{-cD/8} y(1+y)^{-2}$,
so its squares sum in $p$ to $O(2^{-cD/4})$.
Otherwise the squares sum to $O(1+a_v/(\rho D))$ by counting
$p$ between the two transitions, using $u\le p-cD/2$,
and summing geometric tails. Multiplying by $D^s$ and summing
in $h$ costs $O_s(\rho^{-1}(1+a_v^s))$, since $s>1$.
The moment assumption and Plancherel give the common-input bound.

It remains to estimate $g-g_{<u}$. Write
$g_a=g\one_{\{a\le\lambda<a+2\}}$ for $a\in2\mathbb Z$.
Work in each of three residue classes of $a/2$ modulo three.
Within one class distinct groups of labels have spatial
separation at least $2^{\max(a,a')-1}$ by \eqref{scalarsep26}.
For fixed $(p,u)$ the inputs with $a>p+20$ have disjoint
supports even after $B_{p,u,v}$. Square first and apply the
common-input estimate separately to each $g_a$.

Consider $u\le a\le p+20$. Take smooth annular projections
$\Delta_k$ supported on $|\log_2|\xi|+k|\le2$ with squared
symbols summing to a quantity comparable to one off zero.
On this annulus
\[
 D^s\int|\widehat B_{p,u,v}(\xi)|^2\,d\nu(v)
 \lesssim_s \left(\frac D{D+(p-k)_+}\right)^s
                 2^{-3(k-u)_+/2}.
\]
Indeed when $p-k\ge3cD/8$, the strip
$|v\cdot\xi|/|\xi|\le 2^{-(p-k)/6}$ has measure
$O_s((p-k)^{-s})$. Off the strip the line multiplier decays
exponentially in $p-k$ since $p-k-cD/4\ge(p-k)/3$.
In the other case $k-u\ge cD/8$ and a portion of the squared
high-pass factor absorbs $D^s$.

Apply this bound by Plancherel to the entire indicated sum
before estimating its projected norm. For the labels $a\le k+20$
Cauchy--Schwarz costs $O(1+(k-u)_+)$, absorbed by decreasing
$3/2$ to $1$ in the last exponent. For $a>k+20$ use
\[
 \left\|\Delta_k\sum_a g_a\right\|_2^2
 \le\sum_a\|\Delta_k g_a\|_2^2+
 C\sum_a2^{-2(a-k)}\|g_a\|_2^2 .
\]
Indeed for a point in label range $a$ the absolute kernel of
$\Delta_k^*\Delta_k$ integrated over all the other ranges
is at most $C2^{-2(a-k)}$ by separation and Schwartz decay.
Use $2|g(x)g(y)|\le |g(x)|^2+|g(y)|^2$ off the diagonal.
This argument does not require separation after applying the
line average to these labels.

For fixed $a,k$ it remains to sum over $h,b$ the coefficients
\[
 \one_{\{a\le p+20\}}\left(\frac D{D+(p-k)_+}\right)^s
   \mathbb E_u\!\left[\one_{\{u\le a\}}2^{-(k-u)_+}\right].
\]
Necessarily $a-20\le p\le a+cD$, giving $O_s(\rho^{-1})$
possibilities at one depth. Put $d=(a-k)_+$.
For $d>D$ use $p-k\ge d-20$ to bound the coefficient by
$C_s(D/d)^s$. For $d\le D$ the expectation is at most
$C_s(1+d)/D$ by counting the even integers between $k$ and
$a$ and summing the geometric tail below $k$.
These bounds sum geometrically to $O_s(1)$ over the depths.
Finally sum over $k,a$, using
$\sum_k\|\Delta_k g_a\|_2^2\lesssim\|g_a\|_2^2$ and
$\sum_{k<a-20}2^{-2(a-k)}\lesssim1$. Summing the result in
$j$ with weights $(1+j)^{-2}$ proves \eqref{scalarsq26}.

To use the square estimate in the signed pairing, we need
to insert the line average with a small error. Assume that on
each $2P$ the oscillation of $V_\gamma$ along $v$
over distances at most $2^{p-cD/4}$ is at most $\epsilon Y$
for almost every $v$, with $\epsilon$ sufficiently small.
Take $T2^{-c\sqrt{2d_{\min}}/4}\le\epsilon Y$.
Choose $\chi_P$ supported in $P$, equal to one on $P/2$,
between zero and one, with gradient $O(2^{-p})$. Take
$g=\one_{F_\gamma}M_\gamma/|M_\gamma|$, zero off $F_\gamma$.
Then the sum over groups and tiles of
$\zeta_P\iint\chi_P V_\gamma\overline{g_{<u}}$
is at least $LY|F|/4$ for every choice of radii.
In the corresponding pairing with $A_ug_{<u}$, only sources
in $2P$ contribute. Give each source there with $\lambda<u$
the fraction $\zeta_P/(C L)$, with $C$ from the doubled
overlap bound, and its indicated phase. These fractions sum
to at most one and $u\ge l$ on every portion. We require
the deposit at radius $2^u$ to stay inside the first target
cell. This holds in both applications because the witnesses
are inside that cell by the prescribed margin and the earlier
test sides are much smaller than that margin. Also
$|\nabla\chi_P|\lesssim2^{-u}$. Thus the modulus of the
\emph{sum} of the subtracted pairings is at most
$C L\mathcal E$.

In either pairing insert $L_{p,v}$ on the input. Moving it
onto $\chi_P V_\gamma$ by symmetry costs at most
$C(\epsilon Y+T2^{-cD/4})$ times $\zeta_P|F_\gamma\cap2P|$
per tile. In fact the combined supports of the two averaging
kernels enlarged from $P$ lie inside $2P$, and the cutoff
changes by $O(2^{-cD/4})$. The total error is absorbed by
the doubled overlap bound. The remaining difference pairs
$V_\gamma\sum_{P:\,(h,b,j)}\zeta_P\chi_P$ against
$B_{p,u,v}g_{<u}$. Average in $u$ and apply Cauchy--Schwarz
over the groups, triples, spatial points and directions.
By \eqref{scalarsq26} the squared input factor is bounded by
$C_s\rho^{-1}|F|$. For the other factor use
\eqref{scalarenvelope26} and
\[
 \sum_j(1+j)^2 D^{-s}\theta^{2j}
 \le n_h^{-1}\sum_{j\ge0}(1+j)^2 q^{(s+4)j}
 \lesssim_s n_h^{-1}.
\]
This proves \eqref{scalartest26}. In Section~\ref{sec:aux25}
use $L=R/4$ and the auxiliary increments as weights.
In Section~\ref{join25} use $L=r/8$ and the actual earlier
increments truncated at $r/2$. In each case take the spacing
of the testing list, allowing a fixed factor for rounding.

\section{Radial recombination and the angular energy}\label{upperstart}\label{up:radial}

Above the transition we first sum over frequency annuli at a
fixed depth. The resulting estimate retains an angular energy
that is summable over the depths. We also bound the measure of
the set where the sum is large although every individual
annular average is small.

For Sections~\ref{upperstart}--\ref{upperend} set
$n=3$, $d=2$, $s>6/5$, $\beta=2+1/d=5/2$, $Q=\beta s$.
Work with the normalized even part as in Section~\ref{sec:cz25}.
Use \eqref{eq:radial} for $D=2^j$. In natural logarithmic
time the two rescaled intervals are $[3D,6D]\log2$ and,
for odd $a$, $[6D,7D]\log2$. Take $T=3D\log2$ and $4D\log2$
respectively, so $T/|I|\le4$. Since $\chi_D(2^{-aD}\xi)=1$
on the support of $d_{a,D}$, for either $I$ it suffices to study
$\sum_{a\in\mathcal J} M_a\Delta_{a,D} f$ and restore $|I|$
afterwards. Here $\mathcal J$ is any finite list of relevant indices,
$M_a$ has symbol $m_a(\xi)$ given by \eqref{up:eq:avg} at
$2^{-aD}\xi$, and $N=T^s\asymp D^s$. Denote the ball maximal
operator by $\mathcal M$. Fix
\[
 \max(3,1+3s/2)<v_-<Q<v_+<\infty ,
\]
which is possible since $s>6/5$.
\subsection{Uniform estimates for the annular sums}
Allow arbitrary finite restrictions of the two annular lists in
$Y_j$. Define
\[
 E_j(f)=\sum_{c=3,4}\mathcal E_{c2^j\log 2}(f)
       +2^{-js(v_--\beta)}\|f\|_2^2 .
\]
For $|f|\le1$, $f\in L^2$ and $v\in\{v_-,Q,v_+\}$ we claim
\begin{equation}\label{up:eq:Epair}
 \|Y_j f\|_v^v\lesssim 2^{j(v-Q)} E_j(f),
 \qquad \sum_{j\ge0} E_j(f)\lesssim\|f\|_2^2 .
\end{equation}

We estimate one interval at a time.
Put $R_a=2^{(9-a)D}$. Differentiating the symbols gives
\begin{equation}\label{up:eq:derivative}
 R_a^{-|\nu|}\|\partial^\nu m_a\|_\infty\lesssim_{\nu,s} N^{-1}
\end{equation}
for every multi-index $\nu$. Each derivative has cost at most
$C_\nu 2^{(7-a)D}$ per order and contributing directions still
satisfy $|v\cdot\xi|/|\xi|\le8e^{-T}$. Consequently on any cube
$C$ of side $R_a$ centered at $x_C$ we have
\begin{equation}\label{up:eq:local2}
 \int_C |M_a g|^2\lesssim N^{-2}
 \int_{\R^n}|g(y)|^2 W_C(y)\,dy,\qquad
 W_C(y)=(1+|y-x_C|^2/R_a^2)^{-2n}.
\end{equation}
Indeed write $g=P h$ with
$P(y)=(1+|y-x_C|^2/R_a^2)^n$. Expand $P(y)$ around $x$ in the
convolution formula. On $C$ the coefficient of $(y-x)^\nu$
is bounded by $C_n R_a^{-|\nu|}$. The corresponding convolution
operator has symbol a constant times $\partial^\nu m_a$.
Apply \eqref{up:eq:derivative} and Plancherel to $h$.

For Schwartz $f$ set $g_a=\Delta_{a,D}f$, $X_a=|M_a g_a|^2$
and $Z=\sum_{a\in\mathcal J}X_a$. The cutoffs $d_{a,D}$
and $\chi_D(2^{-aD}\cdot)$ satisfy uniform square function bounds
on $L^p$, $1<p<\infty$, by Khintchine's inequality~\cite{Kh} and
the Mikhlin theorem~\cite{Stein93} for their signed sums. The
latter follows from bounded overlap and uniform derivative bounds.
We use the corresponding synthesis inequality by duality.

We will use the following weighted form of \eqref{up:eq:local2}.
If $1<u<\infty$ and $h_a,h\ge0$ satisfy
$\sup_C h_a\lesssim\inf_C h$ on each cube of side $R_a$, then
\begin{equation}\label{up:eq:weighted}
 \sum_a\int X_a h_a
 \lesssim N^{-2}\int\sum_a |g_a|^2\,\mathcal M h
 \lesssim N^{-2}\|f\|_{2u}^2\|h\|_{u'}.
\end{equation}
Indeed, in each tiling by such cubes,
$\sum_C W_C(y)\inf_C h\lesssim\mathcal M h(y)$ by replacing
infima by averages and summing on annuli. Apply \eqref{up:eq:local2},
then use H\"older's inequality, the maximal theorem and the square
function bound.

Set $u=v/2$ and $H_a=\sum_{i\in\mathcal J,\,i\le a-13}X_i$.
Telescoping the $u$-th powers of the partial sums and using
Young's inequality on the preceding twelve terms gives
\[
 Z^u\lesssim_u\sum_{a\in\mathcal J}(X_a^u+X_a H_a^{u-1}).
\]
The diagonal terms satisfy
\[
 \sum_{a\in\mathcal J}\|M_a g_a\|_v^v
 \lesssim N^{-\beta}\sum_{a\in\mathcal J}\mathcal E_T(g_a)
 \lesssim N^{-\beta}\mathcal E_T(f).
\]
Indeed $\|g_a\|_\infty\lesssim1$ by the convolution kernel bound,
so that \eqref{up:eq:energyv} applies after division by a fixed constant.
Dilation of the symbol leaves this estimate unchanged because the
energy weight is homogeneous of degree zero. The second inequality
uses $\sum_a|d_{a,D}|^2\lesssim1$.
The Fourier support of $H_a$ lies in $|\xi|\le R_a^{-1}$ because
$2\cdot 2^{(a-12)D}\le R_a^{-1}$. Reproduction by a smooth
frequency cutoff and $0\le H_a\le Z$ imply
$\sup_C H_a\lesssim\inf_C\mathcal M Z$ for $\ell(C)=R_a$.
Use \eqref{up:eq:weighted} with $h_a=H_a^{u-1}$,
$h=(\mathcal M Z)^{u-1}$ and apply the maximal theorem to obtain
\[
 \|Z\|_u^u\lesssim N^{-\beta}\mathcal E_T(f)
       +N^{-2}\|f\|_v^2\|Z\|_u^{u-1}.
\]
By Young's inequality we can absorb the last term at the cost of
$C N^{-v}\|f\|_v^v\le C N^{-v}\|f\|_2^2$. Hence synthesis gives
\[
 \left\|\sum_{a\in\mathcal J} M_a g_a\right\|_v^v
 \lesssim \|Z\|_u^u
 \lesssim N^{-\beta}\mathcal E_T(f)+N^{-v}\|f\|_2^2 .
\]
All estimates extend from Schwartz functions to bounded $L^2$
inputs by truncation and smoothing preserving the uniform bound,
followed by $L^2$ convergence and Fatou's lemma. Restoring the
factors $|I|\lesssim D$ and using $N\asymp D^s$ proves the
first bound in \eqref{up:eq:Epair}, uniformly in both lists.
The energy sum follows by
\eqref{strip25} with $D=2^j$ and $a=3,4$ and geometric
summation of the last term in $E_j$.

\subsection{Extracting an annular contribution}\label{up:sec:extract}
Write $y_{a,I}=M_a\Delta_{a,D}f$ so that $Y_j f$ is the sum of
$|I|y_{a,I}$ over the allowed pairs $(a,I)$. We work with finite sums.

\begin{lemma}\label{up:lem:extract}
Let $Q=\beta s>3$. Given $A>0$, there exist $B>0$ and $\eps>0$,
depending only on $n,s,v_-,A$, such that if $2\le X\le D^\eps$,
$|f|\le1$ and $f\in L^2$, then
\[
 \left|\left\{x: |Y_j f(x)|>D/X,\ 
             \max_{a,I}|y_{a,I}(x)|\le X^{-B}\right\}\right|
 \lesssim_A X^{-A}D^{-Q}E_j(f).
\]
\end{lemma}

\begin{proof}
Fix one $I$ and abbreviate $g_a=\Delta_{a,D}f$, $y_a=M_a g_a$,
$Z=\sum_a|y_a|^2$, $U=D^{-Q}E_j(f)$ and $v=Q$. The estimates
in the proof of \eqref{up:eq:Epair}, applied at exponents $v_-$ and $v$,
give
\begin{equation}\label{up:eq:extract-energy}
 \sum_a\|y_a\|_{v_-}^{v_-}\lesssim U,\qquad
 \|Z\|_{v/2}^{v/2}\lesssim U,\qquad
 \|f\|_2^2\le D^{sv_-} U.
\end{equation}
Set $b=X^{-B}$ and
$u_a=y_a\eta(|y_a|/b)$ with $\eta$ a smooth cutoff, equal to one
on $[0,1]$, supported in $[0,2]$, and taking values in $[0,1]$.
The clipping map on $\mathbb C$ is Lipschitz with a constant
independent of $b$. On the set under consideration $u_a=y_a$.
It suffices to bound the measure where
$|\sum_a u_a|>c/X$, since $|I|\lesssim D$.

Let $P_k$ denote the multiplier $\psi(2^{-k}|\xi|)$ and put
$k_a^-=(a-10)D$, $k_a^+=(a+2)D$.
For the middle frequencies the cutoffs
$P_{k_a^+}-P_{k_a^-}$ have bounded overlap and their signed sums
satisfy uniform Mikhlin estimates. By synthesis,
\[
 \left\|\sum_a (P_{k_a^+}-P_{k_a^-})u_a\right\|_v^v
 \lesssim \int\left(\sum_a |u_a|^2\right)^{v/2}.
\]
Telescope as above, now with $|u_a|^2$ in place of $X_a$.
The diagonal sum is $\lesssim b^{v-v_-}U$ by \eqref{up:eq:extract-energy}.
In the mixed terms bound $|u_i|\le |y_i|$ throughout to recover
the original low frequency factors $H_a$. As before
\eqref{up:eq:weighted} bounds the mixed sum by
\[
 C N^{-2}\|f\|_v^2\|Z\|_{v/2}^{v/2-1}
 \lesssim D^{-2s(1-v_-/v)}U,
\]
since $\|f\|_v^v\le\|f\|_2^2$ and $N\asymp D^s$.

For the low frequencies $P_{k_a^-}y_a=0$ and
$|u_a-y_a|\le b^{-1}|y_a|^2$. If $K_a$ is the absolute value of
the convolution kernel of $P_{k_a^-}$, we have
\[
 \left\|\sum_a P_{k_a^-}u_a\right\|_v
 \le b^{-1}\left\|\sum_a K_a*|y_a|^2\right\|_v
 \lesssim b^{-1}N^{-2}\|f\|_{2v}^2.
\]
Indeed, for $h\ge0$ in $L^{v'}$, the kernel at scale
$2^{-k_a^-}\ge R_a$ gives
$\sup_C K_a*h\lesssim\inf_C\mathcal M h$ on cubes of side $R_a$.
Apply \eqref{up:eq:weighted} with $u=v$, $h_a=K_a*h$ and
majorant $\mathcal M h$, then use duality. The $v$-th power
of this low frequency bound is at most $C b^{-v}D^{-s(2v-v_-)}U$.

Finally, the chain rule and the Fourier support of $y_a$ imply
$\|\nabla u_a\|_2\lesssim 2^{(a+1)D}\|y_a\|_2$.
For each integer $l\ge0$, the frequency supports of
$P_{k_a^++l+1}-P_{k_a^++l}$ have bounded overlap over $a$.
Plancherel followed by the triangle inequality in $l$ gives
\begin{align*}
 \left\|\sum_a(1-P_{k_a^+})u_a\right\|_2
 &\lesssim \sum_{l\ge0}
       \left(\sum_a 2^{-2(k_a^++l)}\|\nabla u_a\|_2^2\right)^{1/2}\\
 &\lesssim 2^{-D}\left(\sum_a\|y_a\|_2^2\right)^{1/2}
 \lesssim 2^{-D}N^{-1}\|f\|_2 .
\end{align*}
Applying Chebyshev's inequality to these three pieces bounds the
exceptional measure by a constant times
\[
 U\left[X^v\left(b^{v-v_-}+D^{-2s(1-v_-/v)}
                  +b^{-v}D^{-s(2v-v_-)}\right)
       +X^2 2^{-2D} D^{s(v_--2)}\right].
\]
Choose $B>(A+v)/(v-v_-)$ and then $\eps>0$ sufficiently small
that $\eps(A+v)<2s(1-v_-/v)$ and
$\eps(A+v+Bv)<s(2v-v_-)$. This proves the assertion for both
intervals.
\end{proof}

\section{Two layers of projected sets}\label{up:upper-events}
To detect a large annular average we shall look for large
contributions at two widely separated lengths. At each length
we record where many directions contribute. We compare the
sets where both conditions hold at one depth with the
corresponding sets at another depth.

In this section and the next one write
\[
 d=n-1,\quad P=1+1/d,\quad \beta=1+P,\quad D=2^j,\quad N=D^s .
\]
The parameters are $A\ge A_0\ge2$ and $B\ge2$.
Constants in this section depend only on $n,s$ and the
fixed band constant below. We denote by $\mathcal P_A$ a bound
$CA^C$, possibly different at each occurrence. We retain the
precise power of $B$ for the induction. Active indices satisfy
\begin{equation}\label{up:eq:active}
 N=2^{sj}\ge (2A)^{C_0}B
\end{equation}
with $C_0$ sufficiently large.
Set $\sigma=\exp(-D/A_0)$. Use a common list $v_1,\ldots,v_m$
of unit directions, allowing repetitions, satisfying
\begin{equation}\label{up:eq:mpband}
 \sup_{|e|=1}\#\{i:|e\cdot v_i|\le\sigma^{1/(100n)}\}
 \le C_s A_0^s m/N
\end{equation}
at every active index. Only a finite set of indices is needed.
Let $\pi_i$ be the projection onto $v_i^\perp$.

At index $j$ allow at most $A$ families. In a family take finitely
many $a\in\Z$ and two lengths $R_1(a),R_2(a)$ with
\begin{equation}\label{up:eq:mplengths}
 R_\nu(a)=R_{\nu,0}2^{-aD},\qquad
 e^{10D/A_0}\le R_2(a)/R_1(a)\le e^{50D}.
\end{equation}
For each layer $\nu=1,2$ and $a$, tile space by half-open cubes
$C$ of side $R=R_\nu(a)$ in a translate of the usual cubic grid.
In a tile assign to direction $v_i$ an integrable indicator profile
$\one_{U_{i,C}}$ on $v_i^\perp$. The indices of the family, layer
and length are suppressed. Impose the following conditions.
\begin{enumerate}
\item The profiles are unions of half-open grid cubes of side $R e^{-100D}$
in the projection plane, with the same grid for a fixed direction
and length.
\item On every ball of radius $\sigma R$ the relative measure of
each profile is at most $B/N$.
\item For every cube $V$, separately in each family and layer,
\begin{equation}\label{up:eq:mpcar}
 \sum_{a:R\le\ell(V)}
 \sum_{C:C\cap V\ne\varnothing}
 \frac{R}{m}\sum_i |U_{i,C}|\le \frac{B}{N}|V|.
\end{equation}
\end{enumerate}
At a point of a tile a hit means $\pi_i x\in U_{i,C}$.
A layer is present if there are at least $m/A$ hits.
Let $E_j$ be the union over families and $a$ of the sets where
\emph{both} layers are present for that family and $a$.
The cost is
\begin{equation}\label{up:eq:mpcost}
 U_j=N^{-P}\sum_{\text{families},\,a,\,\nu,\,C}
                   \frac{R_\nu(a)}m\sum_i |U_{i,C}|.
\end{equation}
We may suppose these costs are finite. Infinite tilings are allowed.

\subsection{Single layers and enlargement}
Applying (G3) of Section~\ref{single26} on a tile gives
\begin{equation}\label{up:eq:mpsingle}
 |\{x\in C:\text{layer present}\}|
 \le \mathcal P_A B^{1/d}N^{-P}\frac Rm\sum_i|U_{i,C}|.
\end{equation}
Indeed use $r=\sigma^{1/(100n)}$, $\delta=\sigma\le r^{200}$,
$K=C_s A_0^s m/N$, $k=m/A$ and density sum at most $Bm/N$.
The two threshold ratios are at most $A\sqrt{B/N}$ and
$A(C_s A_0^s/N)^{19/20}$. Both are small by \eqref{up:eq:active}.
The rescaling costs one factor $R$ on the right. Thus
$|E_j|\le\mathcal P_A B^{1/d}U_j$.
For any cube $V$, the sum of the measures in $V$ of the individual
layer events with $R\le\ell(V)$ is at most
\begin{equation}\label{up:eq:mplocal}
 \mathcal P_A B^P N^{-\beta}|V|
\end{equation}
by \eqref{up:eq:mpcar}. This holds also after summation over families.

For $0<H\le1$ replace a profile by the following larger one.
For every profile point and every radius $0<t\le C_n R$
at which the centered ball has relative profile measure at least
$H$, take twice that ball and round it out to the grid, including
all cells it meets. Use the union of these cells, and also those
obtained in this way from the tiles whose closures touch the
given tile, including the tile itself. Here $C_n=10\sqrt n$.
The resulting data have parameters
\begin{equation}\label{up:eq:mpenlarge}
 A'=2A,\qquad A'_0=A_0,\qquad B'=C_* B/H,\qquad
 U'_j\le C_* H^{-1} U_j
\end{equation}
for a fixed $C_*=C_*(n)$, subject to checking the new
\eqref{up:eq:active} when applying estimates.
In fact the rounded balls of radius at least the mesh size are in
a level set of the projection-plane maximal function at height
$c_nH$. Smaller radii add only a bounded number of cells per occupied cell. This proves the global cost bound. For local sparsity,
if $H\le C'_n B/N$ the new claim is trivial, with $C_*$ large.
Otherwise no ball of radius at least $\sigma R$ passes the test,
by covering. Restrict the original profile to a fixed dilate of
the ball of radius $\sigma R$ in question and repeat the maximal
function estimate, including the neighboring-cell estimate.
This proves the required local sparsity. In \eqref{up:eq:mpcar}
neighboring tiles have bounded multiplicity and touch a fixed
dilate of $V$ since $R\le\ell(V)$. In particular $A_0$ stays
fixed under all enlargements.

\subsection{Comparing two indices}
Write $j>k$, $D_0=2^k$, $L=D_0^s$, $\omega=e^{-D_0/A_0}$.
Use $a$ at depth $j$, $b$ at depth $k$, and
$l=R_2(b)$ for the short late length.
For each short family and $b$, write $G_b$ for the short first
layer event, and use dyadic cubes $W$ of side
\[
 \omega l\le w=\ell(W)<2\omega l .
\]
These use one fixed dyadic grid in physical space.
The cubes may straddle the boundaries of the late tiles.
By \eqref{up:eq:mplengths} and \eqref{up:eq:mplocal},
$G_b$ has relative measure at most $\mathcal P_A B^P L^{-\beta}$ on
every cube of side $\omega w$.
For every dyadic cube $V$ the sum of $|G_b\cap V|$ over families
and $b$ with $w\le\ell(V)$ is at most
$\mathcal P_A B^P L^{-\beta}|V|$. Consequently, if certain cubes $W$
are marked for each $b$ and every marked cube lies in a fixed set
$Z$, then
\begin{equation}\label{up:eq:mpmax}
 \left|\bigcup_{\text{families},\,b,\,W\text{ marked}}(W\cap G_b)\right|
 \le \mathcal P_A B^P L^{-\beta}|Z|.
\end{equation}
Indeed, the finite list of lengths ensures that each marked cube
lies in a maximal one. Summing over these pairwise disjoint
maximal cubes gives the stated bound.

To estimate intersections with the second layer, we need a
corresponding bound for hits restricted to a sparse set.
In a cube of side $h$ let $F$ be a set of relative measure
at most $\rho$ on every cube of side $\omega h$, where $L\rho$
is sufficiently small. For arbitrary integrable planar indicators
$\one_{V_i}$ we claim
\begin{equation}\label{up:eq:mpdensity}
 |\{x\in F:\#\{i:\pi_i x\in V_i\}\ge m/(2A)\}|
 \le \mathcal P_A L^{-d/n}\rho^{1/n}\frac h m\sum_i |V_i|.
\end{equation}
Rescale to $h=1$ and suppose $\rho>0$. Put $q=m/(2A)$,
$K=C_sA_0^s m/L$, $M=\sum_i |V_i|$, $\tau=q\rho/K\le1$,
and $b=c(q/m)^2\tau^{2/3}$ with $c$ small.
In $V_i$ keep the points at which the $\omega$-disk has
density at most $b$. A maximal $\omega$-separated set of
retained points in any such disk has bounded cardinality.
Covering by disks centered at these points shows that the
retained densities are everywhere $\lesssim b$ at this radius.
Use (G3) at threshold $q/2$ with band width
$\omega^{1/(100n)}$ and density radius $\omega$. Indeed
$m\sqrt b\le\sqrt c\,q$ and
$m^{1/20}K^{19/20}/q\lesssim_s A(A_0^s/L)^{19/20}$ is small
by \eqref{up:eq:active} at $k$. This costs at most
$C KM q^{-2}\tau^{1/3}$.

The $2\omega$-neighborhood of the discarded points of $V_i$
has area $O(|V_i|/b)$ by the planar maximal theorem.
Tile by $\omega$-cubes. Those meeting the unit cube and
the discarded cylinder project into this neighborhood, and
their union has volume $O(|V_i|/b)$ by slicing. Thus the cost
in $F$ of $q/2$ discarded hits is at most
\[
 C\rho M/(bq)\lesssim(m/q)^2 KM q^{-2}\tau^{1/3}.
\]
Adding the bounds and using $K^{2/3}q^{-5/3}\lesssim
\mathcal P_A L^{-2/3}/m$ proves \eqref{up:eq:mpdensity}.
If a set $F_b$ for each short family and $b$ has density at most
$\rho$ on its $W$ cubes, it has density at most $C_n\rho$
on every cube of side $\omega l$. Again require $L\rho$
sufficiently small. Applying \eqref{up:eq:mpdensity}
in the short late tiles and summing, the union of the intersections
of $F_b$ with the corresponding short late events has measure at most
\begin{equation}\label{up:eq:mpfinal}
 \mathcal P_A (L^\beta\rho)^{1/n} U_k,
 \qquad P-d/n=\beta/n .
\end{equation}

For each short choice, the portion of the long union from
$R_1(a)\le w$ has density on $W$ at most
$\mathcal P_A B^P N^{-\beta}$, by \eqref{up:eq:mplocal}.
Suppose henceforth $R_1(a)>w$. At a point of $W$ witnessing
both long layers call that witness high at $H$ if in each layer
at least $m/(2A)$ hits have relative profile measure at least $H$
on the ball about $\pi_i x$ of radius $C_n w$.
A high witness implies that the entire cube $W$ lies in $E'_j$
for the data \eqref{up:eq:mpenlarge}. Indeed the projected displacement
is at most $\sqrt n\,w$ and the new tile in either layer is at
most a neighbor of the original one.

For $H\le c_n$ the union of the witnesses that are not high at
$H$, intersected with $G_b$, has relative measure on $W$ at most
\begin{equation}\label{up:eq:mplow}
 \mathcal P_A B^{1/d} L^{-P}H.
\end{equation}
To see this, in one layer there are at least $m/(2A)$ hits
whose centered balls have density less than $H$. The grid
assumption implies $R_1(a)e^{-100D}<C_n w$, since a point of
an occupied grid cell has density at least $c_n$ at every radius
no larger than the mesh size. Together with $R_1(a)>w$ this
leaves only a bounded number of $a$ in each family.
The chosen layer has only boundedly many tiles meeting $W$.
Within any one tile and for each direction keep the profile points
in $\pi_i W$ that pass the low density test. If nonempty, their
$d$-measure is at most $C H w^d$ because one test ball contains
$\pi_i W$. Apply \eqref{up:eq:mpdensity} in $W$ with $F=G_b$ and
$\rho=\mathcal P_A B^P L^{-\beta}$. Since
$L\rho\le\mathcal P_A(B/L)^P$, it is sufficiently small by
\eqref{up:eq:active} with large fixed $C_0$. This gives
\eqref{up:eq:mplow} by $P/n=1/d$ and $d/n+\beta/n=P$.
The band bound is used at $k$ even for profiles from $j$.

\section{A bound for the number of simultaneous events}
We now estimate how often the events of
Section~\ref{up:upper-events} can occur at the same point.
The comparison between two depths gives decay of any prescribed
polynomial order in the number of events, with fixed powers
of the geometric parameters.

\begin{lemma}\label{up:lem:multicount}
For the data of Section~\ref{up:upper-events} and every integer $r\ge4$,
\begin{equation}\label{up:eq:mp}
 \left|\left\{x:\sum_{j\in J}\one_{E_j}(x)\ge M\right\}\right|
 \le C_r A^{C_2}B^{1/d} M^{-r}
      \sum_{j\in J}U_j
\end{equation}
for any finite set $J$ of active indices and $M\ge1$.
The exponents $C_0$ in \eqref{up:eq:active} and $C_2$ here
are independent of $r$.
\end{lemma}

\begin{proof}
We induct on $\#J$ with a common constant $K_r$ in place of $C_r$
for all choices of the parameters. Write $\mathcal U=\sum_{j\in J}U_j$.
Fix $C_0$ large enough for Section~\ref{up:upper-events} and take
$C_2$ at least one larger than the power of $A$ in
\eqref{up:eq:mpsingle}. We may round $M$ up to an integer.
When $M\le C'_r\log_2(2A)$, summing \eqref{up:eq:mpsingle}
suffices, since $(\log_2(2A))^r\lesssim_r A$. Here $C'_r$ will
be fixed before $K_r$.

Suppose $M>C'_r\log_2(2A)$. Of $M$ indices with $x\in E_j$ take the
$\lceil M/4\rceil$-th smallest, denoted by $k$. Then $k\ge M/4$
and at least $M/2$ indices belong to $J_k=\{j\in J:j>k+M/8\}$.
Fix this $k$ and use the notation of Section~\ref{up:upper-events}.
We estimate the measure at fixed $k$ by a multiple of $U_k$,
except on cubes where many enlarged events occur. On those cubes
we use induction at density thresholds relative to $B/L$.

For a short family and $b$, witnesses at \emph{any} $j\in J_k$
with $R_1(a)\le w$ have total relative measure on each $W$
at most
\[
 \mathcal P_A B^P\sum_{j\in J_k}2^{-js\beta}
 \lesssim \mathcal P_A B^P L^{-\beta}2^{-s\beta M/8}.
\]
Here and in the next application of \eqref{up:eq:mpfinal},
$L\rho$ is small since $B/L\le (2A)^{-C_0}$ and $\beta=P+1$.
Thus intersection with the corresponding short late events
and summation by \eqref{up:eq:mpfinal} cost at most
$\mathcal P_A B^{1/d}2^{-s\beta M/(8n)} U_k$, since $P/n=1/d$.

For the remaining witnesses, with $R_1(a)>w$, we distinguish
cubes according to how many indices admit a high witness.
Set $\gamma=sM/64$ and $H_i=(B/L)2^{-\gamma-i}$ for $i\ge0$.
For each short choice and cube $W$, mark $W$ at level $i$ if
at least $(M/16)2^{i/2}$ distinct indices of $J_k$ have a
high witness at $H_i$ somewhere in $W$.

Suppose first that $W$ is never marked. Then fewer than $M/16$
indices have such a witness at $H_0$.
Discard those indices. Each remaining witness is low at $H_i$
but high at $H_{i+1}$ for some $i$, since each hit has positive
density at the test radius. At level $i$ there are fewer than $(M/16)2^{(i+1)/2}$
possible indices. Use \eqref{up:eq:mplow} for each and divide
by $M/4$. The portion of $G_b$ with the required $M/2$ indices
has relative measure in $W$ at most
\[
 \mathcal P_A B^{1/d}L^{-P}\sum_{i\ge0}2^{i/2}H_i
 \lesssim \mathcal P_A B^P L^{-\beta}2^{-\gamma}.
\]
Intersecting with the late events now costs at most
$\mathcal P_A B^{1/d}2^{-\gamma/n}U_k$ by \eqref{up:eq:mpfinal}.

On the marked cubes the high witnesses allow us to invoke
the induction hypothesis. For fixed $k,i$, enlarge all data at
$j\in J_k$ as in \eqref{up:eq:mpenlarge} with $H=H_i$,
independently of the short family and $b$. Each cube marked
at this level lies entirely in the set where at least
$(M/16)2^{i/2}$ enlarged events occur. With
$A'=2A$, $B'=C_* B/H_i$ the new cutoff satisfies
\[
 \frac{(2A')^{C_0} B'}{L}=C_*(4A)^{C_0}2^{\gamma+i}
 \le 2^{sM/8+i}
\]
for large $C'_r$. Since $N/L=2^{s(j-k)}$, imposing
\eqref{up:eq:active} removes at most $i/s+1$ indices from $J_k$,
less than $(M/32)2^{i/2}$. Apply induction to the remaining
indices, strictly fewer than $\#J$. By \eqref{up:eq:mpmax}
their contribution for this $k,i$ is bounded by
\[
 \mathcal P_A B^P L^{-\beta} K_r
 (2A)^{C_2}(C_* B/H_i)^{1/d}
 \big((M/32)2^{i/2}\big)^{-r} C_* H_i^{-1}\mathcal U.
\]
Enlargement costs $H_i^{-1}$. As $P=1+1/d$, the factors
depending on $B,L,H_i,i$ simplify to
\[
 B^P L^{-\beta} H_i^{-P}2^{-ir/2}
 =2^{-sk+P\gamma}2^{-i(r/2-P)}
 \le 2^{-sk/2-i/2}
\]
using $k\ge M/4$ and $r\ge4$. Summing over $i,k$ costs at most
$C_r''\mathcal P_A 2^{-sM/8}$ times the proposed bound. Take
$C'_r$ large so this fraction is below $1/2$, independently
of $K_r$. The other costs sum to at most
$\mathcal P_A B^{1/d}2^{-c_sM}\mathcal U$ since $\sum_k U_k=\mathcal U$.
The exponential absorbs the fixed powers of $A$ and $M^r$
for $M>C'_r\log_2(2A)$. Choosing $K_r$ last closes the induction.
\end{proof}

\section{The upper endpoint for \texorpdfstring{$s>6/5$}{s > 6/5}}\label{upperend}
We show how a large annular average gives rise to the two
layers of Section~\ref{up:upper-events}. We then order the
radial differences by decreasing absolute value at each point.
The count in Lemma~\ref{up:lem:multicount} gives enough decay
to sum the $L^Q$ norms of these ordered terms.

\begin{proposition}\label{upperprop}
Let $s>6/5$ and $Q=5s/2$. If $\Om$ is even and satisfies
\eqref{eq:cancellation} with $\|\Om\|_1+G_s\le1$, then
$\|T_\Om f\|_Q\lesssim_s\|f\|_Q$.
\end{proposition}
\begin{proof}
Keep $P=3/2$, $\beta=1+P$, $D=2^j$ and $N=D^s$, so $N^\beta=D^Q$.
We use $v_\pm$ and $E_j(\cdot)$ from \eqref{up:eq:Epair}, reserving
$E_j$ without an argument for the events of Section~\ref{up:upper-events}.
Consider the finite annular sums of Section~\ref{upperstart}, with
the factors $|I|$ restored, on any finite set of depths.

We first count the depths at which the output exceeds a given
threshold. Fix $X\ge2$ and apply Lemma~\ref{up:lem:extract} with exponent $2$, writing
$b$ for its threshold exponent.
We will choose $A_0\le A$ and $B$ as fixed powers of $X$.
For $j\ge C_1\log_2(2AB)$ and arbitrary inputs
$g_j\in L^2$, $|g_j|\le1$, set
\[
 \mathcal H_j=\{|Y_jg_j|>D/X\},\qquad
 \mathcal U=\sum_j D^{-Q} E_j(g_j).
\]
For integers $r\ge4$ and $H\ge1$ we claim
\begin{equation}\label{up:eq:height-count}
 \left|\left\{x:\sum_j\one_{\mathcal H_j}(x)\ge H\right\}\right|
 \lesssim
 \left[X^{-2}+C_r X^{C}H^{-r}\right]\mathcal U .
\end{equation}
The powers defining $A_0,A,B$ and the constants $C_1,C$ here
are independent of $r$. We take $C_1$ sufficiently large for
Lemma~\ref{up:lem:multicount}, for $X\le D^\eps$ in
Lemma~\ref{up:lem:extract} and for the scale inequalities below.
In the construction $X^C$ denotes a fixed polynomial bound,
which can increase at successive occurrences. Until $B$ is chosen,
these bounds are independent of $B$.

After discarding sets of total measure $\lesssim X^{-2}\mathcal U$
we have some annular average of modulus greater than $X^{-b}$ at
every point of $\mathcal H_j$. Subdivide each of the two intervals
of Section~\ref{up:radial} into $J=\lceil X^{b_1}\rceil$ equal parts.
Their normalized partial averages are bounded by a fixed constant
$C_2$ by the convolution kernel norm. Choose $b_1$ so large that
$4C_2/J<X^{-b}/2$. At least five parts then have averages of
modulus greater than $X^{-b}/2$. Choose three in order
$J_0<J_1<J_2$, leaving at least one intervening part in each gap.
Each choice of interval type and three parts gives one family.
Choose $A_0$ a sufficiently large power of $X$ that each part
has length at least $10D/A_0$. For $l=1,2$ put
\[
 R_l=R_l(a)=2^{-aD}e^{\inf J_l},\qquad \sigma=e^{-D/A_0}.
\]
Then $e^{10D/A_0}\le R_2/R_1\le e^{50D}$ and the largest
line scale on $J_0$ is at most $\sigma^{10}R_l$ for either $l$.

Apply Lemma~\ref{lem:line28} simultaneously at all the finitely
many depths, with one common list of $m$ directions. Use the
counts \eqref{sample28} for \eqref{bandavg26} as well as the
band bound \eqref{up:eq:mpband} at width $e^{-D/(100n A_0)}$.
Indeed take the cell mesh small compared with all the widths
and the rounding error smaller than each $D^{-s}$.
Write $E_{j,m}$ and $\mathcal U_m$ for the empirical energies
and their weighted sum. Lower the three thresholds to
$t=X^{-b}/4$. For fixed $j$ and family write $F_a^l$ for the
event that the empirical average on $J_l$, applied to
$\Delta_{a,D}g_j$ with the dilation of Section~\ref{up:radial}, exceeds $t$
in modulus. Omit absent radial indices.

For either $l=1,2$ and every cube $W$ with
$\ell(W)\ge \sigma R_l/(100\sqrt n)$ we have
\begin{equation}\label{up:eq:height-early}
 |W\cap F_a^0|\lesssim X^C N^{-\beta}|W|.
\end{equation}
Indeed replace $g_j$ by $g_j\one_{3W}$ before the annular cutoff.
The line kernels have scales at most $\sigma^{10}R_l$ and
the radial Schwartz kernels have scales at most
$C2^{-aD}\lesssim \sigma^{10}R_l$. Here $\chi_D$ is one
on the rescaled annular support. Thus the error on $W$ is
$O_n(\sigma^8)<t/2$ for sufficiently large $C_1$.
Apply \eqref{bandavg26} with its proved uniform constant at
threshold $t/2$, allowing a fixed normalization of the input.
The ratio $T/|J_0|$ is $O(J)$ and
the empirical energy of the localized annular input is
$O(|W|)$ by the band bound at the original height.

The two later intervals supply the projected sets for the
counting lemma. The estimate for the first interval will control
the loss when we remove cells of high density from these sets.
For $l=1,2$ abbreviate $R=R_l$ and tile by cubes $C$ of side $R$.
Let $h_{i,a}$ denote the individual directional term on $J_l$,
including its coefficient, before division by $m$.
For each $i,C$ let $U_{i,C}$ be the union of projection cells
of side $\delta=Re^{-100D}$ meeting
\[
 \pi_i\{x\in\overline C: |h_{i,a}(x)|\ge t/2\}.
\]
Use the grids of Section~\ref{up:upper-events}, common to all tiles at fixed direction and length.
Every point of $F_a^l\cap C$ has at least $c t m$ hits
by the uniform bounds for the individual terms.
Their annular Fourier support gives
$\|\nabla h_{i,a}\|_\infty\lesssim 2^{(a+1)D}$.
Since $2^{(a+1)D}\delta\le 2^{8D}e^{-100D}$, translating a
witness by at most $\sqrt d\,\delta$ transversely gives a
witness in $3C$ at threshold $t/4$ for every point of the cell.
The directional Fourier support has width at most $2/R$
on either side of zero. Consequently \eqref{fiberline28}
on the triples of the tiles, followed by Plancherel on the
strip of contributing directions as in \eqref{bandavg26},
gives for each family and layer
\begin{equation}\label{up:eq:height-profile}
 \sum_{a,C}\frac Rm\sum_i |U_{i,C}|
 \lesssim t^{-2}\sum_a\frac1m\sum_i\|h_{i,a}\|_2^2
 \lesssim X^C N^{-1} E_{j,m}(g_j).
\end{equation}
The last inequality uses $\sum_a |d_{a,D}|^2\lesssim1$
and homogeneity of the energy weight.

Choose $A\ge A_0$ a fixed power of $X$ exceeding the number
of families and with $2/A\le ct$. For a parameter $B_0\ge1$
delete from $U=U_{i,C}$ every cell containing a point $z$
at which the density of $U$ in $B(z,10\sigma R)$ exceeds $B_0/N$.
The remaining profile has density at most $C_n B_0/N$ on every
ball of radius $\sigma R$, by centering the larger ball at any
retained point. The $\sigma R$-neighborhood of the deleted
cells has measure at most $C_n (N/B_0)|U|$, by the weak
$(1,1)$ maximal inequality on $v_i^\perp$.

Subdivide $C$ into dyadic subcubes of side between
$\sigma R/(100\sqrt n)$ and $\sigma R/(50\sqrt n)$.
Those meeting the cylinder over the deleted cells project
into this neighborhood. Their total volume is bounded by
$C_n R(N/B_0)|U|$ by integration along lines.
Using \eqref{up:eq:height-early} in these subcubes, the portion of
$F_a^0\cap C$ losing at least $m/A$ hits has measure at most
\[
 X^C N^{-\beta}\frac{N}{B_0}\frac Rm\sum_i |U_{i,C}|.
\]
Summing \eqref{up:eq:height-profile} over the two layers and all
families and depths bounds the discarded measure by
$X^C B_0^{-1}\mathcal U_m$. Choose $B_0$ a sufficiently large
power of $X$ to make this at most $X^{-2}\mathcal U_m$.

It remains to verify the local summability condition for the
retained profiles $U'_{i,C}$. For a fixed family, layer and cube
$W$ of side $h$, this amounts to proving
\begin{equation}\label{up:eq:height-carleson}
 \sum_{a:R\le h}\ \sum_{C:C\cap W\ne\varnothing}
 \frac Rm\sum_i |U'_{i,C}|\le \frac B N |W|.
\end{equation}
For $R\le h<Re^{|J_l|+D}$ there are only $O(1)$ indices $a$,
since successive scales differ by $2^D$ and
$|J_l|\le3D\log 2$. Covering the projected tile and its
$\sqrt d\,\delta$-neighborhood by balls of radius $\sigma R$
gives $|U'_{i,C}|\lesssim B_0 R^d/N$. At most $C_n(h/R)^n$
tiles touch $W$ for each such $a$, giving a total
$\lesssim B_0|W|/N$.

For all other indices in \eqref{up:eq:height-carleson} the largest
line scale $Re^{|J_l|}$ is at most $e^{-D}h$.
Replace $g_j$ by the single input $g_j\one_{5W}$ before taking
any annular cutoffs. On the triples of the touching tiles the
individual errors are $O_n(e^{-D})<t/8$, by the line and radial
kernel tails. Thus the witnesses at threshold $t/4$ survive at
threshold $t/8$. Apply the argument of \eqref{up:eq:height-profile}
to this one localized input, summing in $a$ by bounded annular
overlap. Since $E_{j,m}(g_j\one_{5W})\lesssim |W|$, the resulting
bound is $X^C|W|/N$. Choose $B$ a fixed power of $X$ large enough
for \eqref{up:eq:height-carleson} and the ball density bound.

Outside the deletion sets there remain at least $m/A$ hits in
each layer at every point of the selected triple intersection.
The sum of the costs \eqref{up:eq:mpcost} is
$\lesssim X^C\mathcal U_m$, by multiplying \eqref{up:eq:height-profile}
by $N^{-P}$ and summing. Apply \eqref{up:eq:mp} at multiplicity $H$.
Its factor $A^C B^{1/d}$ and the cost of the families are bounded
by a fixed power of $X$ independent of $r$. This proves the
required bound for the union of empirical triple intersections
at multiplicity $H$, including the deletion sets.
For the finitely many subintervals and radial indices, the
empirical operators converge in $L^2$ by bounded pointwise
convergence of their symbols. On a common almost everywhere
convergent subsequence all the original strict thresholds
$X^{-b}/2$ imply the corresponding lowered thresholds eventually.
Also $\mathcal U_m\to\mathcal U$ by absolute continuity of
$\nu$ and the null boundaries of the bands. Fatou's lemma
and the original extraction error prove \eqref{up:eq:height-count}.

To pass from this count to the norm estimate, we group the
input levels according to the output height at each depth.
For a simple function supported on a set of finite measure write
\[
 f=\sum_t 2^t f_t,\qquad
 f_t=2^{-t}f\one_{\{2^{t-1}<|f|\le 2^t\}},\qquad
 e_{j,t}=2^{Qt} E_j(f_t).
\]
By \eqref{up:eq:Epair},
$\mathcal A:=\sum_{j,t} e_{j,t}\lesssim\sum_t 2^{Qt}\|f_t\|_2^2
\lesssim\|f\|_Q^Q$.
Put $z_j=|Y_j f|$ and $N_h(x)=\#\{j:z_j(x)>2^h\}$.
For every integer $M\ge1$ we claim
\begin{equation}\label{up:eq:height-many}
 \sum_{h\in\Z} 2^{Qh}|\{N_h\ge M\}|\lesssim M^{-Q-2}\mathcal A .
\end{equation}

Choose $\eta>0$ with $\eta v<|v-Q|/2$ for $v=v_\pm$.
If $z_j>2^h$ then for some $w=t+j-h$ we have
\[
 |Y_j f_t|>c_\eta D\,2^{-w-\eta |w|},
 \qquad c_\eta\sum_{w\in\Z}2^{-\eta |w|}<1 .
\]
The measure of the last event times $2^{Qh}$ is bounded by
$C2^{(v-Q)w+\eta v|w|}e_{j,t}\lesssim 2^{-c|w|}e_{j,t}$,
using \eqref{up:eq:Epair} with $v_-$ if $w\ge0$ and $v_+$ otherwise.
For fixed $w,j$, summation in $h$ sums once over $t$.
This proves \eqref{up:eq:height-many} for bounded $M$ and bounds
the cost of all events with $|w|>L$ by $C2^{-cL}\mathcal A$.

For large $M$ take $L=\lceil c_0\log_2 M\rceil$ with
$cc_0>Q+3$, then $X=M^{c_1}$ with
$c_1>(1+\eta)c_0+1$ and $2c_1>Qc_0+Q+4$.
All remaining thresholds are at least $D/X$.
Fewer than $M/2$ depths lie below $C_1\log_2(2AB)$, since
$A,B$ are fixed powers of $X$. Outside the discarded tail,
$N_h\ge M$ implies that for some $|w|\le L$ there are at least
$H=\lceil M/(2(2L+1))\rceil$ active depths with
$|Y_j f_{h-j+w}|>D/X$.
For fixed $w$ we have
$\sum_{h,j} 2^{Qh}D^{-Q} E_j(f_{h-j+w})\le 2^{-Qw}\mathcal A$.
Thus \eqref{up:eq:height-count} bounds the remaining weighted cost by
\[
 C(2L+1)2^{QL}\mathcal A
 \left[X^{-2}+C_r X^C
 \left(\frac{2(2L+1)}M\right)^r\right].
\]
By the choice of $c_1$ and then $r>\max(4,Cc_1+Qc_0+Q+4)$,
both terms are $O(M^{-Q-2}\mathcal A)$, proving \eqref{up:eq:height-many}.

Let $z_{(M)}$ be the $M$-th largest $z_j$, extended by zero.
Since $\{z_{(M)}>2^h\}=\{N_h\ge M\}$, dyadic integration gives
\[
 \Big\|\sum_j Y_j f\Big\|_Q
 \le\sum_{M\ge1}\|z_{(M)}\|_Q
 \lesssim\mathcal A^{1/Q}\sum_{M\ge1}M^{-1-2/Q}
 \lesssim\|f\|_Q .
\]
This yields \eqref{eq:truncated} at $q=Q$ and hence the result
by Section~\ref{sec:cz25}.
\end{proof}

\section{The three-dimensional obstruction}\label{negative25}

A test with the product Fej\'er kernel gives a necessary bound
on a trigonometric polynomial formed from the multiplier at
lattice points. We construct a kernel that violates this bound
at every excluded exponent. At the transition, the equal
contributions of many lattice scales to the second moment
produce the logarithmic factor that rules out both endpoints.

\begin{proposition}\label{prop:lattice}
For each $s=1+\alpha>1$ there exists a real even admissible
kernel bounded from below for which restricted weak type $(p,p)$
fails for every $q=\max(p,p')>Q_s$, and also for $q=3$ when
$s=6/5$.
\end{proposition}

\begin{proof}
We use natural logarithms. For a real even admissible kernel
the multiplier $m=m_\Omega$ in \eqref{eq:mlog} is continuous off zero.
Indeed, truncating $\log(1/|z\cdot\xi'|)$ at $A>0$ gives a
continuous function there with uniform error at most $G_s A^{1-s}$.
For integers $M\ge2$ put, on the probability torus $\T^3$,
\[
 c_k=\prod_{j=1}^3(1-|k_j|/M)_+,\qquad
 U_M(\Omega)=\sum_{k\in\Z^3\setminus\{0\}}c_k m(k)e^{2\pi i k\cdot x}.
\]
Restricted weak type $(p,p)$ implies
\begin{equation}\label{necessary25}
 \|U_M(\Omega)\|_1\lesssim_{\Omega,p} M^{3/q}.
\end{equation}
For the transference step~\mbox{\cite{Transference,deLeeuw}},
integrate the restricted weak bound over a set and use
self-adjointness to interchange sets when $p>2$. This gives
$|\langle T_\Omega\one_A,\one_B\rangle|\lesssim
|A|^{1-1/q}|B|^{1/q}$. Splitting $B$ by the sign of $T_\Omega f$
and integrating the positive and negative layers of a bounded
real $f$ supported on a set of finite measure gives, by H\"older,
\[
 \int_B |T_\Omega f|\lesssim |B|^{1/q}
 \|f\|_1^{1-1/q}\|f\|_\infty^{1/q}.
\]

Take $B=[0,H]^3$ for integer $H\ge1$ and
$f=\one_B\sum_{k\ne0}c_k e^{2\pi ik\cdot x}$.
The sum is the product Fej\'er kernel minus one~\cite{Zyg},
so $\|f\|_1\le2H^3$ and $\|f\|_\infty\lesssim M^3$.
For fixed $M$, Plancherel and dominated convergence give
\[
 H^{-3/2}\|T_\Omega f-\one_B U_M(\Omega)\|_2
 \le\sum_{k\ne0} c_k
 \|(m(k+\cdot/H)-m(k))\widehat{\one_{[0,1]^3}}\|_2\to0.
\]
Divide the integral estimate by $H^3$ and let $H\to\infty$.

To violate the necessary bound, we concentrate the kernel near
directions orthogonal to many lattice frequencies. We use the
following scales $X$ for large $M$ and denote their number by $J$.
\[
 \begin{array}{c|l}
 s<6/5 & M/C_0\text{ with }C_0\text{ a large fixed constant}\\
 s=6/5 & \text{all dyadic powers in }[M^{3/4},M^{7/8}]\\
 s>6/5 & M^{2/5}
 \end{array}
\]
Write $R_X=X^2$, $N_X=X^3$, $L_X=(M/X)^2\le N_X$.
At each scale take $\lfloor N_X\rfloor$ independent uniform draws,
also independent across scales, from the primitive vectors
$v\in\Z^3$ with $R_X\le|v|\le2R_X$ satisfying
\[
 0\ne h\in\Z^3,\quad h\cdot v=0\quad\Longrightarrow\quad |h|\ge cX .
\]
There are $\gtrsim R_X^3$ choices for small fixed $c>0$.
Indeed the primitive proportion tends to $1/\zeta(3)$ by M\"obius
inversion, with a summable $O(d^{-3})$ bound for the proportion
divisible by $d$. For primitive $h$, the number of lattice
points of length at most $A\ge1$ in $h^\perp$ is
$O(A^2/|h|+A)$. If they span the plane, the lattice has
covolume $|h|$ by adjoining a vector of dot product one with
$h$, and rounding in two independent short vectors gives
covering radius at most $2A$. Compare areas of Voronoi cells.
Otherwise use unit separation on a line. Summing over primitive
$|h|<cX$ removes at most $C(R_X^2(cX)^2+R_X(cX)^3)$ choices.

We can retain at least half the draws on at least half the scales
so that the following two bounds hold for the retained draws,
counted with multiplicity.
\begin{enumerate}
\item\label{draw:plane} Every plane through zero contains at most a fixed number $K$
of retained draws across all scales.
\item\label{draw:band} At each scale $X$, every band $|u\cdot v|\le r|v|$,
$|u|=1$, $0<r\le1$, contains at most $C N_X(r+X^{-1/2})$ draws.
\end{enumerate}
For the first property order by increasing scale. Delete a draw
if some primitive normal of length at most $CM^4$ perpendicular
to it is also perpendicular to $K$ earlier original draws.
Such normals suffice by crossing two independent draws, or
crossing one with a coordinate vector in the rank-one case.
Condition on the current $v$ at scale $X$. By separation there
are $O((H/X)^2)$ eligible normals of length in $[H,2H)$,
with $H\ge cX/2$. For each, the expected number of earlier
hits is at most
$C\sum_{Y\le X}(Y/H+Y^{-1})\lesssim X/H+M^{-2/5}$
by the plane count. Independence bounds the probability of
$K$ or more hits by the $K$th power of the mean divided by $K!$.
Summing over dyadic $H$ gives deletion probability at most
$C_1^K(1+M^{8-2K/5})/K!$. Choose $K$, then $M$, large.
Markov's inequality for the average deleted fraction over scales
gives the required retention with probability above $0.99$.

For the second property a draw hits the band with probability
$O(r+R_X^{-1})$ by enclosing lattice points in unit cubes.
Use a net of mesh $X^{-1/2}$ for $u$ and round widths up to
multiples of the mesh after adding one mesh. For each of
polynomially many choices the probability of exceeding the
stated bound before deletion is $O(\exp(-c'N_X X^{-1/2}))$
by $\E 2^{\#\text{ hits}}\le\exp(\E\#\text{ hits})$.
Summing over the net and all scales gives $o(1)$, as required.

Fix a selection satisfying both properties. To distribute the
mass among the retained directions, set $\mu_X=(J N_X)^{-1}$,
$T_X=\mu_X^{-1/s}$ and $w_X=\mu_X T_X$.
For each retained draw take a probability density uniform on the
pair of antipodal caps about $\pm v/|v|$ of radius either
$e^{-T_X}$ or $M^{-200}$. Subtract the uniform probability
density on the sphere, multiply by $\mu_X$ and sum over draws.
Since $\sum_X N_X\mu_X=1$, each resulting kernel is real and
even with integral zero, norm at most two in $L^1$ and lower
bound $-1/|\mathbb S^2|$.

The logarithmic moment is uniformly bounded for every choice
of the radii. Indeed, for unit $\xi$ at most $K$ draws have
$|\xi\cdot v|/|v|\le M^{-100}$. The determinant of any three
is an integer of size $O(M^{6-100})$, so they lie in a common
plane and property~(\ref{draw:plane}) applies. In a cap of radius $\delta$ the
fraction with $|\xi\cdot z|<\delta e^{-t}$ is $O(e^{-t})$ for
$t\ge0$. Indeed with height $u=\xi\cdot z$ and longitude
$\varphi$ the area element is $du\,d\varphi$, and at such
heights the longitude range is $O(\delta)$. Thus the average of $\log^s(1/|\xi\cdot z|)$ is
$O_s(1+\log^s(1/\delta))$. Each exceptional draw contributes
$O_s(\mu_X T_X^s)=O_s(1)$, since $T_X/\log M\to\infty$ uniformly.
On the remaining caps the absolute dot product stays comparable
with its central value. Grouping that value in $(e^{-j-1},e^{-j}]$
and using property~(\ref{draw:band}) bounds the moment per scale by
\[
 C J^{-1}\sum_{0\le j\le100\log M}(1+j)^s(e^{-j}+X^{-1/2})
 \lesssim_s J^{-1}.
\]
The uniform terms have bounded total moment.

To isolate the perpendicular frequencies, assign the two radii
to $A_M,B_M$ in random order at each retained draw, using
independent signs $\epsilon_v$.
For $0<|k|\le\sqrt3M$ perpendicular to $v$, the average of
$\log(1/|z\cdot k'|)$, $k'=k/|k|$, on the cap pair of radius
$\delta$ is $\log(1/\delta)+O(1)$ by the same slicing estimate
and is independent of $k$ by rotations. The difference for the
smaller and larger caps, multiplied by $\mu_X$, is therefore
$w'_v=\mu_X(T_X-200\log M+O(1))\asymp w_X$.
Otherwise integrality gives $|k'\cdot v|/|v|\gtrsim M^{-3}$,
so the unweighted difference is $O(M^{-197})$. By Parseval,
\[
 U_M(A_M-B_M)=Z+O_{L^2}(M^{3/2-197}),\qquad
 Z=\sum_v\epsilon_v w'_vP_v,\qquad
 P_v=\sum_{0\ne k\perp v}c_k e^{2\pi i k\cdot x}.
\]
Here $\|P_v\|_2^2\asymp L_X$ and $\|P_v\|_\infty\lesssim L_X$.
The upper bounds follow by $cX$-separation. For the lower bound,
averaging over a lattice cell in $v^\perp$ gives a disk of radius $M/4$
with at least its area divided by $|v|$ lattice points. Subtract
one of them from the others to get $\gtrsim L_X$ nonzero
vectors of length at most $M/2$, where $c_k\ge1/8$.

Put $W=\sum_v(w'_v)^2|P_v|^2$. Then
\[
 \E\int|Z|^2=\int W\asymp V_*:=\sum_X N_Xw_X^2 L_X
 =J^{-2+2/s}M^2\sum_X X^{6/s-5}.
\]
Indeed when $J>1$ all scales contribute equally before deletion.
Property~(\ref{draw:plane}) also controls the fourth moment. At each nonzero
frequency $h$, the only summands of $W$ that contribute have
$v\in h^\perp$. There are at most $K$, so Cauchy--Schwarz
and Parseval give
\[
 \left\|W-\int W\right\|_2^2
 \le K\sum_v(w'_v)^4\|P_v\|_4^4
 \lesssim\sum_X N_Xw_X^4L_X^3\le V_*^2,
\]
using $\|P_v\|_4^4\le\|P_v\|_\infty^2\|P_v\|_2^2$ and $L_X\le N_X$.
Pairing the signs gives $\E|Z|^4\le3W^2$, hence
$\E\int|Z|^4\lesssim V_*^2$. H\"older on the product of the
signs and the torus now yields $\E\|Z\|_1\gtrsim\sqrt{V_*}$.
For $s<6/5$ and $s>6/5$ the powers of $M$ in $\sqrt{V_*}$ are
$1+(6/s-5)/2$ and $1+(6/s-5)/5$, respectively, both equal
to $3/Q_s$ in their ranges. At $s=6/5$ we get $M J^{1/3}$
with $J\asymp\log M$. Thus some choices satisfy
\[
 \|U_M(A_M-B_M)\|_1\gtrsim M^{3/Q_s}H_M,\qquad
 H_M=\begin{cases}(\log M)^{1/3},&s=6/5,\\1,&s\ne6/5.\end{cases}
\]

To obtain one kernel for all excluded exponents, set $d_1=1$
and recursively choose increasing integers $M_j$ with
$d_j M_j^{1/j}\ge j$ and, at the transition, $d_j H_{M_j}\ge j$.
After each choice put $d_{j+1}=d_j/(10M_j^3)$. Starting at $\Omega_0=0$, choose
$\Omega_j=\Omega_{j-1}+d_j C$ with $C=A_{M_j}$ or $B_{M_j}$ so that
\[
 \|U_{M_j}(\Omega_j)\|_1\ge
 \tfrac12 d_j\|U_{M_j}(A_{M_j}-B_{M_j})\|_1
 \gtrsim d_j M_j^{3/Q_s}H_{M_j}.
\]
The triangle inequality guarantees this choice. Absolute
summability gives an admissible $L^1$ limit $\Omega$.
By Parseval and the uniform multiplier bound, the tail costs $C M_j^{3/2}\sum_{i>j}d_i\lesssim d_j$.
This contradicts \eqref{necessary25} for every fixed $q>Q_s$
since eventually $3/Q_s-3/q>1/j$, and for $q=3$ at $s=6/5$
by the logarithmic factor.
\end{proof}

\section{Proof of the main theorem}\label{sec:finish}
It remains to pass from the two upper endpoint estimates to
the full range of exponents. At the transition we use a slightly
smaller moment order for each interior exponent.

\begin{proof}
To prove Theorem~\ref{th}, set $s=1+\alpha$ and normalize $\|\Omega\|_1+G_s\le1$.
By Section~\ref{sec:cz25} it suffices to treat the even part.
For $1<s<6/5$, combine \eqref{single25} from
Section~\ref{sec:bandfix26} with \eqref{nonmax25} from
Section~\ref{join25}. Proposition~\ref{cz25} and the subsequent
summation give $q=2s/(2-s)$. For $s>6/5$,
Proposition~\ref{upperprop} gives $q=5s/2$.

The adjoint kernel $\widetilde\Omega(\theta)=\overline{\Omega(-\theta)}$
has the same cancellation and moment bounds. Duality gives
$q'$ and interpolation yields $[q',q]$.
For $s=6/5$ and $3/2<p<3$, choose $1<s_0<6/5$ with
$\max(p,p')<2s_0/(2-s_0)$. Since $t^{s_0}\le1+t^{6/5}$ for
$t\ge0$, the result at $s_0$ applies with
$G_{s_0}(\Omega)\le\|\Omega\|_1+G_{6/5}(\Omega)$.
Uniformity in $s_0$ is unnecessary. Rescaling gives \eqref{eq:main}.
Proposition~\ref{prop:lattice} excludes the remaining exponents,
including $3/2$ and $3$ at $s=6/5$.
\end{proof}

\appendix

\section{Stopped comparison on a tree of intervals}\label{app:sm}

We justify the comparison with spatial averages used in
Section~\ref{move25}. Since each test can start at a different
level of the tree, we need an error bound uniform in the starting
level. We obtain it by stopping according to the accumulated
size of the averages.

\subsection{Data and comparison estimate}\label{sm:setup}
We work with finite lists, uniformly in their lengths and starting
indices. Empty bins carry zero data.
Fix $1<s<6/5$, a probability $\nu$ on $\mathbb S^2$ with
logarithmic moment of order $s$ bounded by $C_s$, and $n_i=d_i^s$
with $d_{i+1}\ge K_0d_i$, $1\le i<m$, $K_0\ge2$.
Thus \eqref{strip25} applies to the depths $d_i$.

Fix $Z\ge 2$, $e>0$, $C_0\ge2$ and $0<\gamma'\le\gamma<1$.
Take a regularity depth $d_0$, put $n_0=d_0^s$, and require
\begin{equation}\label{sm:initialgap}
 d_1\ge d_0\ge Z^{C_*},\qquad
 d_i/A\le w_i\le d_i,\qquad
 1\le A\le Z^{C_0},\qquad w_{i+1}>100d_i .
\end{equation}
Choose $K_0$ large, then $C_*$ sufficiently large. In nested
dyadic partitions of the label line let $P_i(t)$ be the half-open
bin of width $w_i$ containing $t$. For $P=[a,b)$ at level $i$ put
\[
 r_{iP}=2^{\lfloor b+.05d_i\rfloor},\qquad
 L_{iP}=2^{b+.7d_i}.
\]
Let $A_{iP}$ indicate a union of $r_{iP}$-cells in a common
dyadic grid in $\R^3$, with $\sum_P\int A_{iP}\le n_i^{C_0}e$.
Assume $g\ge0$, $\int g\le Z^{C_0}e$ and
\begin{equation}\label{sm:sparse}
 |C|^{-1}\int_C g\le Z^{C_0}n_i^{-\gamma}
 \quad\text{if } C\cap\{A_{iP}=1\}\ne\varnothing,\quad
              \operatorname{side}(C)\ge r_{iP}.
\end{equation}
Use axis-parallel cubes up to null boundaries.

An entry $\beta$ has label $\lambda_\beta\in\R$, start
$1\le k_\beta\le m$, and complex weight $u_\beta$ of bounded
variation. It tests $P_i(\lambda_\beta)$ for $i\ge k_\beta$.
Put $\theta_0=n_0^{-\gamma'/3}$ and require
\begin{align}
 \sum_\beta |u_\beta|\le G,\qquad
 \|G\|_\infty&\le Z^{C_0},\qquad
 \|G\|_2^2\le Z^{C_0}\theta_0 e,\label{sm:start}\\
 \int G |f|&\le Z^{C_0}\int g M^\kappa f,\qquad
 \sum_\beta 2^{\lambda_\beta}\operatorname{TV}(u_\beta)
       \le Z^{C_0}e .\label{sm:dom}
\end{align}
Here $\kappa=1$ or $2$ and \eqref{sm:dom} holds for bounded $f$,
so $\int G\le Z^{2C_0}e$.

Take an even nonnegative smooth probability density $\Phi$
with Fourier support in the unit ball, finite first moment
and integrable gradient. Write $\Phi_{iP}$ for its dilation to
radius $L_{iP}$. Let $1\le T\le n_0^{C_0}$, $1\le L\le n_0^{2C_0^2}$ and put
$B_0=Z^{C_0}(1+T)^{C_0}$. Write
\[
 j_{iP}(x)=\int J_{iP}(x,v)\,d\nu(v),\qquad
 q_{iP}(x)=\int |J_{iP}(x,v)|\,d\nu(v).
\]
Assume $|J_{iP}|\le B_0$. For each positive and negative part
$J'$ of $\Re J,\Im J$, require approximants $J^0$ with
\begin{equation}\label{sm:budget}
 \sum_{i,P} n_i^{-1}\|J^0_{iP}\|_{L^2(dx\,d\nu)}^2\le B_0 e,
 \qquad \supp\widehat J^0_{iP}(\cdot,v)
 \subset\{ \xi: |v\cdot\xi|\le 2^{-b-.8d_i}\}.
\end{equation}
For fixed $c_0>0$ impose
\begin{equation}\label{sm:collar}
 |J'_{iP}-J^0_{iP}|\le B_0(2^{-c_0d_i}+\one_{B_{iP}}),\qquad
 \sum_P |B_{iP}|\le B_0\,2^{-c_0d_i}e
\end{equation}
with spatial sets $B_{iP}$. Increase $C_0$, then $C_*$, to
absorb fixed polynomial factors in the hypotheses.

Along a path suppress the bin index. With $\eta_L$ one on
$[0,L]$, zero on $[2L,\infty)$ and linear between, put
\[
 C_i^*=A_i(\Phi_i*q_i),\qquad
 \omega_i=\eta_L\left(\sum_{j\ge i} C_j^*\right).
\]
Set $\mathfrak R(L)=Z^C(1+T+L)^C n_0^{-\gamma'/30}e$,
with exponents independent of all levels and entries.

\begin{proposition}\label{sm:compare}
Under the preceding hypotheses one has
\begin{equation}\label{sm:stopped}
 \left|\sum_\beta\int u_\beta
      \sum_{i\ge k_\beta}\omega_i A_i(j_i-\Phi_i*j_i)\right|
       \lesssim \mathfrak R(L).
\end{equation}
If $u_\beta,J_{iP}\ge0$ and
\begin{equation}\label{sm:positive}
 \sum_{i\ge k_\beta} A_i j_i\le H_0
 \quad\text{on }\{u_\beta>0\},\qquad 1\le H_0\le B_0,
\end{equation}
then
\begin{equation}\label{sm:pos}
 \sum_\beta\int u_\beta\sum_{i\ge k_\beta} A_i j_i
 \le 2\sum_\beta\int u_\beta\sum_{i\ge k_\beta} A_i(\Phi_i*j_i)
       +C Z^C(1+T)^C n_0^{-\gamma'/30}e .
\end{equation}
For complex data assume instead that every partial sum of the
raw increments $A_i j_i$ starting at the coarsest end of each
tested chain has modulus at most $H_0$ on $\{|u_\beta|>0\}$.
Then
\begin{align}
 \left|\sum_\beta\int u_\beta
 \sum_{i\ge k_\beta} A_i(j_i-\omega_i\Phi_i*j_i)\right|
 &\le \frac{2H_0}{L}
      \sum_\beta\int |u_\beta|\sum_{i\ge k_\beta} C_i^*
     +C\mathfrak R(L). \label{sm:signed}
\end{align}
\end{proposition}

\subsection{A square estimate for tests sorted by cube size}\label{sm:sqsec}
On disjoint dyadic cubes $Q$ put $q(Q)=\log_2\operatorname{side}(Q)$.
Assume for $i\ge l$ that
\begin{equation}\label{sm:vanish}
 A_{iP}=0\quad\text{on }Q\quad\text{if}\quad
         q(Q)\ge \log_2 r_{iP}.
\end{equation}
Let $h_Q$ have support in $Q$ and integral zero. Write
$h_J=\sum_{q(Q)\in J}h_Q$, $h=\sum_Q h_Q$.
Let $m_{iP}$ be supported on $\{A_{iP}=1\}$, with
$|m_{iP}|\le1$ and Lipschitz constant at most
$2^{.001d_i}/L_{iP}$ inside each $r_{iP}$-cell.
There is no continuity condition across cell boundaries.

Let $K_{iP}$ be an even nonnegative Schwartz probability
dilated to radius $2^{a-.01d_i}$ with Fourier support in the
unit ball before dilation (use a normalized square).
Set $D_{iP}=(K_{iP}-\Phi_{iP})*$ and let $\mathcal P_{iPv}$
be Fourier projection onto the strip in \eqref{sm:budget}.

\begin{lemma}\label{sm:central}
For $H_{iP}=h_{[a,b)}$,
\begin{align}
 \sum_{i\ge l,P} n_i\int
 \|\mathcal P_{iPv}D_{iP}(m_{iP}H_{iP})\|_2^2\,d\nu(v)
 &\lesssim A^C\|h\|_2^2+2^{-cd_l}e\|h\|_\infty^2 .
 \label{sm:square}
\end{align}
Alternatively fix an orientation and use $H_{iP}=h^t$ for the
corresponding endpoint $t$ of $P$, where each $h^t$ is supported
on the union of the cubes and has integral zero on each cube.
Replace $\|h\|_2^2$ and $\|h\|_\infty$ by
$\sum_t\|h^t\|_2^2$ and $\sup_t\|h^t\|_\infty$, respectively.
\end{lemma}

\begin{proof}
Write $k=-\log_2|\xi|$. The symbol of $D_{iP}$ vanishes for
$k<a-.01d_i$ and is $O(2^{-.05d_i})$ for $k>b+.75d_i$
by first moments. These errors sum since the levelwise
$\sum_P\|H_{iP}\|_2^2$ is bounded by the input square sum.
In the remaining range the strip has $\nu$-mass $O(1/n_i)$
by \eqref{strip25}. In particular,
\begin{equation}\label{sm:one}
 n_i\int\|\mathcal P_{iPv}D_{iP}f\|_2^2\,d\nu(v)
 \lesssim\|f\|_2^2 .
\end{equation}

Write $r=r_{iP}$, $\mathbb E_r$ for averaging on $r$-cells and
$m=m_{iP}$. Freezing $m$ on these cells costs $O(2^{-.649d_i})$
in supremum norm. Its frozen product with $H_{iP}$ has mean zero
on each cell by \eqref{sm:vanish} and nesting. Pairing with
a test supported in $k\ge b+.06d_i$ in frequency, subtract its
cell averages. Poincar\'e and Plancherel give an $L^2$ factor
$Cr2^{-b-.06d_i}\lesssim2^{-.01d_i}$. For $H_{iP}=h_{[a,b)}$
freeze instead on the participating $Q$ of side at most $2^b$,
removing $k\ge b+.025d_i$ with exponential gain.

Smooth $m$ at log radius $b+.04d_i$ with the Schwartz kernel
defining $K_{iP}$, obtaining $\widetilde m$. A translation by
$z$ crosses a boundary on a fraction $\lesssim|z|/r$ of each
occupied cell, counting both endpoints. Within cells use
the Lipschitz bound. Integration gives
\begin{equation}\label{sm:smooth}
 \|m-\widetilde m\|_2^2
 \lesssim 2^{-.01d_i}|\{A_{iP}=1\}|.
\end{equation}
Thus by the volume bound and \eqref{sm:one}, smoothing products
with inputs of supremum norm $\le U$ costs $O(2^{-cd_l}eU^2)$
in total squared norm for boundedly many uses per node.

For the remaining band $b+.025d_i\le k\le b+.06d_i$ at a
fixed endpoint, use smooth radial cutoffs to split $h^t=f_-+f_0+f_+$. Take $f_-$ supported in $k<b+.02d_i$
and $f_+$ in $k>b+.065d_i$ in frequency, with transitions
of width one. Then $\|f_-\|_\infty\lesssim\|h^t\|_\infty$ by
subtraction of a smooth low pass. The remaining $f_0$ bands
are disjoint over $i$ at fixed $t$, since $b$ is either $t$ or
$t+w_i$ and $K_0$ is sufficiently large.
By Poincar\'e,
\[
 \|f_+-\mathbb E_r f_+\|_2\lesssim 2^{-.015d_i}\|h^t\|_2 .
\]
Also $\|\mathbb E_r f_-\|_2\lesssim2^{-cd_i}\|h^t\|_2$.
Indeed a grid step function $u$ satisfies
\begin{equation}\label{sm:step}
 \|u(\cdot+z)-u\|_2^2\lesssim |z|\|u\|_2^2/r .
\end{equation}
Average over $|z|\le2^{b+.02d_i}$ and apply Plancherel.
The averaged square of the translation multiplier is bounded
below by an absolute positive constant on $k<b+.02d_i$.
Duality gives the assertion. The frozen coefficient times
$\mathbb E_r h^t$ vanishes. Combining these estimates gives
\[
 \|m f_+\|_2\lesssim \|f_0\|_2+2^{-cd_i}\|h^t\|_2 .
\]
By Fourier support $\widetilde m f_-$ misses the intermediate
band. Apply \eqref{sm:smooth} directly to $(m-\widetilde m)f_-$
and sum by \eqref{sm:one} and the
disjointness of the $f_0$ bands.

In the remaining range we can project the input before multiplying
by the smoothed coefficient. Indeed, for $I\subset[a-.01d_i,b+.025d_i)$,
an output frequency with $k\in I$ in the strip of \eqref{sm:budget}
can arise in $\widetilde m f$ only from input frequencies $\zeta$
satisfying
\[
 -\log_2|\zeta|\in I+[-2,2],\qquad
 |v\cdot\zeta|\le 2^{-.004d_i}|\zeta|.
\]
This follows since the frequency shift is $\le2^{-b-.04d_i}\le
2^{-.015d_i}|\xi|$. After projecting $f$, use
$\|\widetilde m\|_\infty\le1$ and boundedness of $D_{iP}$.
For a fixed input with bounded overlap of enlarged annuli per
level, \eqref{strip25} bounds the squared cost by $C$ times
its energy on their union. Applied to each $h^t$ this proves
the endpoint assertion.

The central assignment couples frequencies and cube sizes.
For intervals $I_\beta,J_\beta$ on the respective axes,
\begin{equation}\label{sm:rectangle}
 \sum_\beta \|\one_{\{k\in I_\beta\}}\widehat{h_{J_\beta}}\|_2^2
 \lesssim \|h\|_2^2\sup_{j\le q}
   \sum_{\beta:q\in J_\beta}2^{-c\operatorname{dist}(j,I_\beta)} .
\end{equation}
In fact, for $\Delta_j=\mathbb E_{2^{j-1}}-\mathbb E_{2^j}$,
$\Delta_j h_Q$ vanishes if $j>q(Q)$ and is supported in $Q$
otherwise. The restriction of $\widehat{\Delta_j f}$ to the unit
$k$-interval starting at an integer $k_0$ has norm at most
$C2^{-c|j-k_0|}\|\Delta_j f\|_2$ by \eqref{sm:step} and the
cell cancellation estimate. Use weighted Cauchy--Schwarz in $j$
on each such annulus, then sum in $k_0$. Orthogonality over $Q$
and $j$ gives \eqref{sm:rectangle}.

Split the output at $a,b$. For each endpoint $t$ write
$d(t),w(t)$ for depth and width at its last occurrence.
Use \eqref{sm:vanish} before smoothing by \eqref{sm:smooth}
(all new inputs have modulus $\le\|h\|_\infty$). Group repeated
inputs by endpoint and project as above before applying
\eqref{sm:rectangle}.

\begin{enumerate}
\item On $a\le k<b$, write
\[
 h_{[a,b)}=h-h_{(-\infty,a)}-h_{[b,\infty)}.
\]
The first term costs $O(\|h\|_2^2)$ by \eqref{strip25}, since
the enlarged intervals have bounded overlap at each level.
Group the second term by $a$ with $I=[a-2,\infty)$ and
$J=(-\infty,a)$. For the third, \eqref{sm:vanish} permits
truncation to $J=[b,b+d(b)]$. Group by $b$ with
$I=[b-w(b)-2,b+2]$.

\item On $b\le k<b+.025d_i$, extend the input to
$h_{(-\infty,b)}$. For the extra term $q<a=b-w_i$ at
one level, take $I=[b-2,\infty)$, $J=(-\infty,a)$ in
\eqref{sm:rectangle}. Since $j\le q$ and the endpoints are
spaced by $w_i$, its squared cost at that level is
$O(2^{-c w_i}\|h\|_2^2)$. Group the extended inputs by $b$
with $I=[b-2,\infty)$, $J=(-\infty,b)$.

\item On $a-.01d_i\le k<a$, extend the input to
$J=[a,a+w(a))$ and group by $a$ with $I=[a-.01d(a)-2,a+2]$.
By \eqref{sm:vanish} the corrections at $(i,a)$ need only
\[
 J=[a+w_i,a+w_i+.05d_i]\cap[a,a+w(a)),\qquad
 I=[a-.01d_i-2,a+2].
\]
Use the single-level angular bound for each of these corrections
before summing by \eqref{sm:rectangle}.
\end{enumerate}

To count in \eqref{sm:rectangle}, use the common endpoint mesh
of spacing at least one. For $J=(-\infty,t)$, $I=[t-2,\infty)$
sum geometrically using $j\le q<t$. For the finite rectangles
grouped by $t$, $q\in J$ and $\operatorname{dist}(j,I)\le u$ imply
\[
 j-u-3\le t\le q,\qquad q-j\le 2d(t)+u+3 .
\]
When $q-j\le 2(u+3)$ this gives $O(1+u)$ choices. Otherwise
$d(t)\ge(q-j)/4$, so the endpoints lie on a common mesh of
spacing at least $(q-j)/(4A)$, giving $O(A)$ choices.
For the corrections indexed by $(i,a)$ the inequalities are
\[
 d_i/A-u-3\le q-j\le 2d_i+u+3 .
\]
For $q-j\le2(u+3)$ this gives $O(1+\log(2+A(u+3)))$ levels.
Otherwise $(q-j)/4\le d_i\le 2A(q-j)$, giving $O(1+\log(2+A))$
levels. Each allows $O(1+A)$ values of $a$ since $q\in J$.
Summation against $2^{-cu}$ over integers $u\ge0$ costs a
polynomial in $A$, proving \eqref{sm:square}.
\end{proof}

\subsection{Spatial stopping and the maximal estimate}\label{sm:maxsec}
Fix one nonnegative part $J'$ and put $j'_i=\int J'_i\,d\nu$.
Along a chain set
\[
 F'_i=\omega_i A_i(K_i*j'_i),\quad
 C'_i=\omega_i A_i(\Phi_i*j'_i),\quad D'_i=F'_i-C'_i .
\]
All four parts use the same $\omega_i$, computed from $q_i$.
Since $j'_i\le q_i$, every path satisfies $\sum_i C'_i\le 2L$.
Define
\[
 M_l(x)=\sup_{\lambda\in\R}\ \sup_{m\ge r\ge t\ge l}
 \left|\sum_{i=t}^r D'_{i,P_i(\lambda)}(x)\right|,
 \qquad M_{m+1}=0 .
\]
Only finitely many distinct sums occur.

\begin{lemma}\label{sm:maxlemma}
With the data in Proposition~\ref{sm:compare},
\begin{equation}\label{sm:max}
 \int G M_1\lesssim Z^C(1+T+L)^C\theta_0^{1/5}e .
\end{equation}
The implicit constant is independent of the starting indices.
\end{lemma}

\begin{proof}
Write $\mathfrak P=C Z^C(1+T+L)^C$ for polynomial losses.
Each segment is a difference of two prefixes, taken in decreasing
index order. We approximate these prefixes by cutoffs in
the cumulative mass. For $0<\delta<1$
and $-1\le k\le\lceil2L/\delta\rceil+1$ use the cutoff
$\chi_k$ equal to one up to $k\delta$, zero beyond $(k+1)\delta$,
linear between. Multiply $D'_i$ by $\chi_k$ of either the
inclusive or exclusive cumulative sum of $C'_j$ from the top.

For a prefix of smooth mass $u=\sum C'_i$, use the inclusive
cutoff with $k=\lceil u/\delta\rceil$. It keeps the prefix,
adding smooth mass at most $2\delta$. The exclusive cutoff
with $k=\lfloor u/\delta\rfloor-1$ keeps nothing beyond the
prefix and omits at most $2\delta$ of its smooth mass, since
a term is reduced only after the preceding mass exceeds
$k\delta$. Positivity of $F'_i$ thus bounds the prefix sum
of $D'_i$ from above and below by the respective weighted
whole-chain sums up to $2\delta$. Each weighted sum has modulus
$\le M_l$ on $i\ge l$ by summation by parts. Any segment is
the difference of two prefixes.

In each weighted sum the coefficient of $D_{iP}j'_{iP}$ has
modulus $\le A_{iP}$ and Lipschitz constant
$\le\mathfrak P\delta^{-1}/L_{iP}$ in an $r_{iP}$-cell.
Indeed ancestral masks are constant there. The gradients of
$\Phi_i*q_i,\Phi_i*j'_i$ are $O(B_0/L_{iP})$, and reciprocal
ancestor radii sum to $O(1/L_{iP})$. Apply this first to
$\omega_i$, then to the cumulative $C'_j$. For endpoint
chains the latter sum starts at the chain top, while $\omega_i$
uses all ancestors.

For the spatial localization let $\mathcal Q_\theta$ consist of
the maximal dyadic cubes $Q$ with $\int_C g>\theta|C|$ for some
$C\supset3Q$. Their union has finite measure by the weak $(1,1)$
maximal inequality. Let $E_\theta$ average on these cubes and
act as the identity elsewhere. The partitions coarsen as $\theta$
decreases. We have
\begin{equation}\label{sm:CZ}
 \int g(M^\kappa E_\theta f)^2\lesssim\theta\|f\|_2^2,\qquad
 \|E_\theta G\|_2^2\lesssim Z^C\theta e .
\end{equation}
Indeed $g\le\theta$ almost everywhere off the selected cubes
by differentiation, and $\int_Q g\lesssim\theta|Q|$ by
maximality, testing the triple of the parent. If $u=E_\theta f$,
then $\sup_{(3/2)Q} M u\lesssim\inf_Q M u$.
For averaging sides at least $\operatorname{side}(Q)/16$ this
follows by enlargement. For smaller sides all dyadic cells of
side $\operatorname{side}(Q)/16$ meeting the averaging cube
have their triples inside $3Q$. Thus $u$ is constant on each by
the witness for $Q$, and its modulus there is bounded by
$C\inf_Q M u$ by enlargement. Splitting the averaging sides again
gives $\sup_Q M^2u\lesssim\inf_Q M^2u$. The first bound of
\eqref{sm:CZ} follows by the $L^2$ maximal theorem. The second
follows by duality, \eqref{sm:dom} and Cauchy--Schwarz against $g$.

Take a large fixed $B_*$, to be chosen below, and put
\[
 \theta_l=\theta_0\,2^{-B_*l},\quad G_0=G,\quad
 G_l=E_{\theta_l}G,\qquad \delta_l=\theta_{l-1}^{1/5}.
\]
Choose $K_0^{s\gamma}>2^{B_*+1}$ and then $C_*$ sufficiently
large. Since $d_l\ge K_0^{l-1}d_0$,
\[
 \theta_l>Z^{C_0}n_l^{-\gamma},\qquad
 \mathfrak P\delta_l^{-1}\le2^{.0005d_l} .
\]
Increase $C_*$ to make fixed exponential errors $2^{-cd_l}$
smaller than $\theta_{l-1}$. For $i\ge l$ the witness and
\eqref{sm:sparse} give \eqref{sm:vanish} on $\mathcal Q_{\theta_l}$,
and nesting gives $E_{\theta_l}G_{l-1}=G_l$.

With this choice of levels we claim that, for an absolute
constant $C_2$,
\begin{equation}\label{sm:rec}
 \int G_{l-1}M_l\le C_2\int G_lM_{l+1}
                          +\mathfrak P\theta_{l-1}^{1/5} e .
\end{equation}
To prove it, fix $Q\in\mathcal Q_{\theta_l}$ and set $q=q(Q)$.
We split each path according to the size of this cube. Nodes with
$a>q+.02d_i$ form a terminal segment on each path. Its
subsegment sums oscillate by $\le\mathfrak P2^{-cd_l}$ on
$Q$. Indeed all ancestral masks and the current mask are
constant there. The derivative bound for $\omega_i$ and
fine radius $2^{a-.01d_i}$ give oscillation
$O(\mathfrak P2^{-.01d_i})$ per node. Alternatively
$q\ge\log_2 r_{iP}$ defines a vanishing terminal segment.
The two cannot coexist by nesting.

In the remaining chain the bins containing $q$ form an initial
segment through $P_i(q)$. Subsequent bins lie on one side of $q$,
with facing endpoint within $d_i$ of $q$. At the smallest such
index $i$, the coarser facing endpoints still excluding $q$
lie between this endpoint and $q$. They share a mesh of width
$w_{i+1}>100d_i$, hence coincide whenever present. Thus at most
two fixed oriented endpoint segments remain. Intersecting
with a segment in $M_l$ preserves these bounds.

Let $V_Q$ maximize the absolute weighted whole-chain sums with
$\delta=\delta_l$ on the chain through $q$ and all fixed
oriented endpoint chains in $i\ge l$. By nesting each is
a consecutive subpath, so $V_Q\le M_l$. Evaluate the terminal
sum at $y$ and use two prefixes for each other segment at $x$.
For $x,y\in Q$,
\begin{equation}\label{sm:comp}
 M_l(x)\le M_l(y)+6V_Q(x)+12\delta_l+
                           \mathfrak P 2^{-cd_l}.
\end{equation}

For the weight at the preceding level we need the estimate
\begin{equation}\label{sm:select}
 \sum_Q\int_Q G_{l-1} V_Q
 \le\sum_Q\int_Q G_l M_l+\mathfrak P\theta_{l-1}^{1/5}e .
\end{equation}
Choose a signed maximizing sum pointwise. For each cutoff,
chain type and (if applicable) endpoint, subtract on each $Q$
the cube average of the product of $G_{l-1}$ and the signed selector.
These means have total modulus $\le G_l$ there, giving the first
term in \eqref{sm:select}. At fixed cutoff and type the mean-zero
tests have supremum norms $O(Z^{C_0})$ and total squared norm
$\lesssim Z^C\theta_{l-1}e$ by \eqref{sm:start}, \eqref{sm:CZ},
orthogonal subtraction and disjoint selectors, even for distinct
endpoints on one cube. At node $(i,P)$ the central test sums over
$q(Q)\in P$ and the endpoint test uses precisely the corresponding
oriented endpoint. At a central node the coefficient depends
only on its ancestors, hence is shared by all $q(Q)\in P$.
For an endpoint node the top of its chain is fixed by its
oriented endpoint. Thus Lemma~\ref{sm:central} applies.

For each cutoff and type replacing $J'$ by $J^0$ costs
$\mathfrak P2^{-cd_l}e$ by \eqref{sm:collar}, using the test
supremum bound for exceptional sets and the levelwise total
$L^1$ bound $2\|G_{l-1}\|_1$ for uniform errors, since the kernels
have bounded $L^1$ norm. Move $D_{iP}$ onto the test by symmetry
and insert $\mathcal P_{iPv}$ by Fourier support. Weighted
Cauchy--Schwarz, \eqref{sm:budget} and \eqref{sm:square}
bound the pairing by
\[
 (B_0e)^{1/2}
 (A^C Z^C\theta_{l-1}e+Z^C 2^{-cd_l}e)^{1/2}
 \lesssim\mathfrak P(\theta_{l-1}^{1/2}+2^{-cd_l/2})e .
\]
There are $O((1+L)\delta_l^{-1})$ cutoffs and three chain
types. Since $\delta_l=\theta_{l-1}^{1/5}$, this proves
\eqref{sm:select}. Countable cube families follow by finite
restriction and convergence of the integrals.

Integrate \eqref{sm:comp} against $G_{l-1}(x)$, average in $y$
on $Q$ and use \eqref{sm:select}. Since weights agree off the
cubes this gives \eqref{sm:rec} with $M_l$ on the right and
absolute coefficient at most seven. To remove $l$, we have
$\|\sup_P|D'_{lP}|\|_2\lesssim\mathfrak P\sqrt e$.
Indeed \eqref{sm:one} by duality bounds the angular average
of $D_{lP}J^0_{lP}$ in $L^2$ by $Cn_l^{-1/2}\|J^0_{lP}\|_{L^2(dx\,d\nu)}$.
Sum squares by \eqref{sm:budget}. For \eqref{sm:collar}
use Young's inequality on exceptional sets and
$\sum_P\int A_{lP}\le n_l^{C_0}e$ for uniform errors.
As $M_l\le M_{l+1}+\sup_P|D'_{lP}|$, Cauchy--Schwarz and
\eqref{sm:CZ} give \eqref{sm:rec}. Choose $B_*$ with
$C_2 2^{-B_*/5}<1/2$ before fixing $K_0,C_*$.
Iteration to $M_{m+1}=0$ gives \eqref{sm:max}.
\end{proof}

\subsection{Passage from the raw increments to the stopped sums}\label{sm:proof}
\begin{proof}[Proof of Proposition~\ref{sm:compare}]
As above $\mathfrak P$ denotes a fixed polynomial bound.
We first replace $j_i$ in the raw term of \eqref{sm:stopped}
by $K_i*j_i$. Set
\[
 m_{iP}=\omega_{iP}A_{iP},\qquad
 u_{iP}=\sum_{\beta:\,k_\beta\le i,\ \lambda_\beta\in P}u_\beta .
\]
At each level $\sum_P |u_{iP}|\le G$ and
$\sum_P2^a\operatorname{TV}(u_{iP})\le Z^{C_0}e$
by \eqref{sm:dom}. Evenness bounds the replacement error by
\[
 B_0\sum_P\|m_{iP}u_{iP}-K_{iP}*(m_{iP}u_{iP})\|_1
 \lesssim\mathfrak P(2^{-.01d_i}+2^{-.71d_i}+n_i^{C_0}2^{-.06d_i})e .
\]
The first term uses variation and the kernel first moment,
the second the within-cell Lipschitz bound $\mathfrak P/L_{iP}$
and total mass, and the third the occupied volume, $\|G\|_\infty$
and crossing ratio $2^{a-.01d_i}/r_{iP}\le2^{1-.06d_i}$.
The errors sum to $O(\mathfrak P2^{-cd_0}e)$.

Each nonnegative part now costs at most $\int G M_1$ since
the starting indices only select segments. Lemma~\ref{sm:maxlemma}
and $\theta_0^{1/5}=n_0^{-\gamma'/15}$ give \eqref{sm:stopped}.

For \eqref{sm:pos}, choose $L=H_0$. On a tested path, if
$\sum_{i\ge k_\beta}C_i^*\le H_0$, all cutoffs on that path
are one. Otherwise \eqref{sm:positive} bounds the raw sum by
the smooth sum. In both cases, by positivity,
\[
 \sum_{i\ge k_\beta} A_i j_i
 \le 2\sum_{i\ge k_\beta} C_i^*
       +\sum_{i\ge k_\beta}\omega_i A_i(j_i-\Phi_i*j_i).
\]
Integrating and using \eqref{sm:stopped} gives \eqref{sm:pos}.
Finally $1-\omega_i$ is monotone along a path, vanishes throughout
the tested segment unless its smooth mass exceeds $L$, and has
values in $[0,1]$. Each segment sum of raw signed increments
is a difference of two sums from the coarsest end. Summation by
parts therefore gives
\[
 \left|\sum_{i\ge k_\beta}(1-\omega_i) A_i j_i\right|
 \le 2H_0\one_{\{\sum_{i\ge k_\beta} C_i^*>L\}}
 \le \frac{2H_0}{L}\sum_{i\ge k_\beta} C_i^* .
\]
Together with \eqref{sm:stopped} this proves \eqref{sm:signed}.
\end{proof}

\section{Triangular projection and the signed square}\label{app:te}
The square estimate in Section~\ref{sec:term25} involves a sum
that is projected onto a disk after each addition. We show how
the order of the levels controls the interaction of each new
increment with the partial sum already formed.

\subsection{Geometry and loads}
The mixed term in the disk recursion reduces to sums over
strictly earlier levels. As in \eqref{strip25}, let $\nu$ be a
probability on $\mathbb S^2$ with logarithmic moment of order
$s>1$ bounded by $C_s$. Write $k(\xi)=-\log_2|\xi|$ and use
$\|\cdot\|_*$ for the $L^2(dx\,d\nu)$ norm. Fix $Z\ge10$,
$C_0\ge 2$, $e>0$
and finitely many depths $d_i$, $1\le i\le m$, with
$n_i=d_i^s$. Take nested partitions of $\R$ into intervals
$P=[a_P,b_P)$ of width $w_i$ at level $i$, coarser as $i$ increases.
Assume
\begin{equation}\label{te:geometry}
 d_i/Z^{C_0}\le w_i\le d_i/32,\quad d_i/8\le D_i\le Z^{C_0}d_i,
 \quad D_i/w_i\lesssim\Lambda,\quad 1\le\Lambda\le Z^{C_0}.
\end{equation}

The required separation is
\begin{equation}\label{te:depth}
 d_1\ge Z^{C_*},\qquad d_{i+1}/d_i\ge Z^{C_*}.
\end{equation}
Choose $C_*$ last. For fixed $A,c>0$ this makes
$\sum_i Z^A d_i^A 2^{-cZ^{-A}d_i}$ smaller than any prescribed
power of $Z^{-1}$. Constants may depend on $s,C_0$ and fixed
exponents.

Write
\[
 r_{iP}=2^{\lfloor b_P+.05d_i\rfloor},\qquad
 R_{iP}=2^{\lfloor b_P+.5d_i\rfloor}.
\]
In one dyadic grid in $\R^3$, let $A_{iP}$ be a union of cubes
of side $r_{iP}$, also denoting its indicator by $A_{iP}$.
The cubes of side $R_{iP}$ are called nominal cells, with
averaging operator $\E_{iP}$. Take nonnegative integrable
functions $W_{iP}$ and set $u_{iP}=A_{iP}W_{iP}$. We use
nonnegative $a_{iP}$ constant on nominal cells, satisfying
\begin{equation}\label{te:tri23base}
 n_i\E_{iP} u_{iP}\le a_{iP},\qquad
 D=\sum_{i,P}n_i^{-1}\|a_{iP}\|_2^2<\infty .
\end{equation}
Bins not carrying any data contribute zero. Put
\[
 H_{iP}=[a_P-10D_i,b_P+.015d_i],\qquad
 H^\dagger_{iP}=[a_P-10D_i-.01d_i,b_P+.06d_i].
\]
Use nonnegative loads $\mathcal W_{iP}$ such that, for every fixed $h<i$,
\begin{equation}\label{te:load}
 \sum_{Q\ {\rm at}\ h:\ Q\subset H^\dagger_{iP}} u_{hQ}
       \le \mathcal W_{iP}.
\end{equation}
For delayed starts one can take
$\mathcal W_{iP}=\sum_{U:\,U\cap H^\dagger_{iP}\ne\varnothing} W_{iU}$
at level $i$ if later bins include earlier entries.
Drop the masks and use nesting and disjointness at $h$.

Take $K_{iP}$ to be a probability mixture of kernels
$K_R(x)=R^{-3}(1+|x|/R)^{-8}$ for
$2^{b_P+.6d_i}\le R\le 2^{b_P+9d_i}$.
Write $e_{iP}=\sqrt{n_i} K_{iP}*u_{iP}$. The coarse interaction
assumption is
\begin{equation}\label{te:tri23ag}
 \mathcal A=\sum_{i,P}\sqrt{n_i}\int e_{iP}\mathcal W_{iP}
      \le Z^{C_0}e .
\end{equation}
Only the chosen mixture is needed. Increase $C_0$ for polynomial losses.

\subsection{Truncation to earlier levels}
Use $Q_{jPv}$ with symbol bounded by one and supported in
$|v\cdot\xi|\le C2^{-b_P-.7d_j}$.
For a subunion $A'_{jP}$ of true mask cubes let $\widetilde A_{jP}$
denote its indicator convolved with a fixed nonnegative Schwartz
probability kernel at radius $2^{b_P+.04d_j}$, with Fourier support
in the unit ball before dilation. Here and below true mask cubes are those of side $r_{jP}$.

\begin{proposition}\label{te:tri23}
For any $M>0$ and sufficiently large $C_*$ there are subunions
$A^0_{jP}\subset A_{jP}$ of true mask cubes satisfying
\begin{equation}\label{te:tri23del}
 \sum_{j,P}\int_{A_{jP}\setminus A^0_{jP}} a_{jP}W_{jP}\le Z^{-M}e .
\end{equation}
For all subunions $A'_{jP}\subset A^0_{jP}$ and all functions
$g_{iP}$ with $|g_{iP}|\lesssim e_{iP}$ and Fourier support
in $k(\xi)=-\log_2|\xi|\in H_{iP}$, put
$G_{<j}^P=\sum_{i<j}\sum_{Q\subset P}g_{iQ}$. Then
\begin{equation}\label{te:tri23con}
 \sum_{j,P}n_j\int
 \|Q_{jPv}(\widetilde A_{jP}G_{<j}^P)\|_2^2\,d\nu(v)
 \lesssim\Lambda D+ Z^{-M}e .
\end{equation}
The constant is independent of $Z$ and of list lengths.
\end{proposition}
\begin{proof}
Write $H^*_{iP}$ for $H_{iP}$ enlarged by two on both sides.
By \eqref{te:tri23base}, nominal averaging and Young's inequality,
\begin{equation}\label{te:tri23diag}
 e_{iP}\lesssim n_i^{-1/2} K_{iP}*a_{iP},
 \qquad \sum_{i,P}\|e_{iP}\|_2^2\lesssim D .
\end{equation}
Indeed all component radii exceed the cell side.

We first bound the full sum and the corrections at the endpoints
of the bins. At each fixed depth the $H^*_{iP}$ have overlap
$O(\Lambda)$.
If $i<j$ and $H^*_{iQ}\cap H^*_{jP}\ne\varnothing$, then
$Q\subset H^\dagger_{jP}$ and
$b_Q+9d_i\le b_P+.1d_j$ since
$10D_i+2w_i+d_i+4\ll .01d_j$. Thus every earlier radius is
smaller than every later one. Splitting at half the distance
between centers gives $K_r*K_R\lesssim K_R$ for $r\le R$,
hence $\int e_{iQ}e_{jP}\lesssim\sqrt{n_i}\int u_{iQ}e_{jP}$.
By \eqref{te:load}, \eqref{te:tri23ag} and \eqref{te:depth},
\begin{equation}\label{te:tri23cross}
 \sum_{i<j}\sum_{Q,P:H^*_{iQ}\cap H^*_{jP}\ne\varnothing}
 \int e_{iQ}e_{jP}
 \lesssim\Big(\sup_j\sum_{i<j}\sqrt{n_i/n_j}\Big)Z^{C_0} e
 \le Z^{-M-2}e .
\end{equation}
By Plancherel, \eqref{te:tri23diag} and \eqref{te:tri23cross},
$G=\sum_{i,Q}g_{iQ}$ satisfies
$\|G\|_2^2\lesssim \Lambda D+Z^{-M-2}e$.
The same bound controls the sum of squared norms over disjoint
sublists, by same-depth overlap and absolute summation of
cross terms only on intersecting bands.

Let $L_t$ be a smooth radial Fourier cutoff to
$|\xi|\le 2^{1-t}$, equal to one for $|\xi|\le2^{-t}$, obtained
by dilation of a fixed cutoff. For every distinct endpoint
$t$ of the partitions let
\[
 \mathcal I_t=\{(i,Q):t\in H^*_{iQ},\
 t\text{ is an endpoint at some depth strictly greater than }i\}.
\]
Each $(i,Q)$ belongs to at most one $\mathcal I_t$. Indeed the
eligible endpoints lie on the mesh at depth $i+1$, and
$|H^*_{iQ}|<w_{i+1}$. Define
\[
 E_t=\sum_{(i,Q)\in\mathcal I_t}
           (\mathbf 1_{\{a_Q\ge t\}}-L_t) g_{iQ}.
\]
Separating the two sums, with the common $L_t$ outside the
second, gives
\begin{equation}\label{te:tri23global}
 \|G\|_2^2+\sum_t\|E_t\|_2^2
       \lesssim\Lambda D+Z^{-M-2}e .
\end{equation}
For sums at a single depth $i$ the bound is
$C\Lambda\sum_Q\|e_{iQ}\|_2^2$.

These endpoint corrections recover the exact restriction to a
bin. For $P$ at depth $j$ put
$\chi_P=L_{a_P}-L_{b_P}$ and
$\mathcal H_{jP}=1-L_{b_P+.02d_j}$. With subscripts $<j$
denoting restriction of the corresponding sum,
\begin{equation}\label{te:tri23dec}
 G_{<j}^P=\mathcal H_{jP}
       \big(\chi_P G_{<j}+E_{a_P,<j}-E_{b_P,<j}\big).
\end{equation}
Indeed for $i<j$ and an endpoint $t$ at depth $j$ the multiplier
$\mathbf 1_{\{a_Q\ge t\}}-L_t$ vanishes on $g_{iQ}$ unless
$t\in H^*_{iQ}$. In the exceptional case it is included exactly
in $E_{t,<j}$. Taking the difference at the two endpoints
selects precisely $Q\subset P$ by nesting.
For these inputs $k\le b_P+.015d_i<b_P+.02d_j-1$, so
$\mathcal H_{jP}$ acts as the identity.

Expand each truncated sum in \eqref{te:tri23dec} as the full
sum minus level $j$ and the strict tail. After $\mathcal H_{jP}$
we have $k\le b_P+.02d_j$. Smoothing the mask limits frequency
shifts to $2^{-b_P-.04d_j}$, so before multiplication we can
project the input to $|v\cdot\xi|\le2^{-.01d_j}|\xi|$.
This projection commutes with the radial multipliers.
At fixed $j$ the $\chi_P$ have bounded overlap and each
endpoint occurs at most twice. Thus Plancherel,
\eqref{te:tri23global} and the strip estimate \eqref{strip25} give $C(\Lambda D+Z^{-M-2}e)$
for the full sums. For level $j$ alone use the same argument
with the single-depth bound after \eqref{te:tri23global},
costing $C\Lambda D$ in total.

To handle the strict tails, we first identify the bins that
contribute to them. For $i>j$ let
$\mathcal N_{jP}(i)=\{Q:H^*_{iQ}\cap[a_P,b_P]\ne\varnothing\}$.
Every term from depth $i>j$ appearing in the right hand side of
\eqref{te:tri23dec} after full-sum subtraction uses such a $Q$.
Indeed $\chi_P$ is supported on $a_P-1\le k\le b_P$, and in
an endpoint term the corresponding endpoint belongs to
$H^*_{iQ}$. For these pairs
\[
 P\subset H^\dagger_{iQ},\qquad b_P+.5d_j\le b_Q+.1d_i.
\]
Put $\delta=Z^{-M-C_0-4}$ and
\[
 T_{jP}=\sum_{i>j}\delta^{i-j}\sqrt{n_i}
               \sum_{Q\in\mathcal N_{jP}(i)}e_{iQ}.
\]
Delete each occupied nominal $j,P$ cell $C$ where
$a_{jP}(C)<\sup_C T_{jP}$.
All true mask cubes in a deleted cell are discarded.
The supremum is at most $C' T_{jP}$ everywhere on the cell
because every component radius dominates $R_{jP}$. Therefore
the left hand side of \eqref{te:tri23del} is bounded by
\[
 C'\sum_{j,P}\int T_{jP}u_{jP}
 \le C'\sum_{l\ge1}\delta^l
       \sum_{i,Q}\sqrt{n_i}\int e_{iQ}\mathcal W_{iQ}
 \le Z^{-M}e ,
\]
shrinking $\delta$ by a fixed factor if needed. For each fixed $l=i-j$ we used \eqref{te:load} at depth $j$.

Denote the strict tail inside \eqref{te:tri23dec}, including
$\mathcal H_{jP}$, by $F_{jP}$. The radial convolution kernels
in each term are identities or Schwartz dilates at radii
$\le 2^{b_P+.02d_j}$. Hence
\[
 |F_{jP}|\lesssim\sum_{i>j}
       \sum_{Q\in\mathcal N_{jP}(i)}e_{iQ}
       \le T_{jP}/\sqrt{n_j}.
\]
We used the convolution comparison and
$\delta^{i-j}\sqrt{n_i/n_j}\ge1$. The square of the last
majorant is stable, up to constants, under convolution with the
mask smoothing kernel $\Psi_{jP}$, since each $e_{iQ}(x-y)$ here
is at most $(1+|y|/R_{jP})^8 e_{iQ}(x)$ by the kernel formula.
Thus
\[
 \|\widetilde A_{jP} F_{jP}\|_2^2
 \le\int_{A'_{jP}}\check\Psi_{jP}*|F_{jP}|^2
 \lesssim n_j^{-1}\int_{A'_{jP}} a_{jP}^2 ,
\]
where $\check\Psi_{jP}(x)=\Psi_{jP}(-x)$.
The frequencies after mask multiplication satisfy
$k\le b_P+.02d_j+1$. By the strip support of $Q_{jPv}$,
integrating its squared symbol against $n_j d\nu(v)$
on these frequencies costs a constant. Summing over $j,P$
gives a tail bound $CD$. This proves \eqref{te:tri23con}.
\end{proof}

Systems with different terminal levels may be treated together.
If \eqref{te:tri23ag} holds in aggregate, we sum $D,\mathcal A$
and pay the error $Z^{-M}e$ only once.
Indeed the errors before substitution are bounded by constants
times $\mathcal A\sup_j\sum_{i<j}\sqrt{n_i/n_j}$ and
$\mathcal A\sum_{l>0}\delta^l$, respectively. All other
bounds are homogeneous in $D$. The deletion precedes the
choice of scalar inputs and surviving weights.

\subsection{Changes of averaging radius and the mixed term}
At node $i,P$ let $f_l\in L^2(\R^3)$ with $\|f_l\|_\infty\lesssim1$
and Fourier support in
$a_P-9D_i\le k(\xi)\le b_P+.01d_i$, $l=1,2$.
Let $P_{\sigma v}$ denote line convolution with Fourier multiplier
$\psi(2^\sigma v\cdot\xi)$ for a fixed smooth real even cutoff
equal to one on $[-1,1]$ and supported on $[-2,2]$.
Take probability measures $\mu_l$ of densities $\lesssim 1/d_i$
on $[b_P+d_i,b_P+8d_i]$, and put
\begin{equation}\label{te:data}
 X_{l\sigma v}=\sqrt{n_i}\,c(v)P_{\sigma v}f_l,\qquad
 U_{iP}=\sum_{l=1}^2\beta_l\int X_{l\sigma v}\,d\mu_l(\sigma).
\end{equation}
The functions $f_l$, coefficients $|\beta_l|\le1$ and measures
may depend on $i,P$. The measurable function $|c(v)|\le1$ is
common to the nodes. A missing term is taken to be zero.
Use
\[
 B^+=\sum_{i,P}n_i^{-1}\sum_l\int\|X_{l\sigma}\|_*^2\,d\mu_l(\sigma),
 \qquad B=\sum_{i,P}n_i^{-1}\|U_{iP}\|_*^2\le 2B^+.
\]
Let $1\le T\le Z^{C_0}$, let $\Pi_T$ be projection onto the
closed disk of radius $T$, and set
$H_T(z)=|z|^2$ for $|z|\le T$ and $2T|z|-T^2$ otherwise.
Use the band-limited $\Phi_{iP}$ of Section~\ref{move25}.
For fixed $M$ choose $\eta=Z^{-C_2}$ with $C_2$ sufficiently
large, then $C_*$ sufficiently large. In \eqref{te:tri23ag}
use the mixture of radii $2^{\sigma+\eta d_i}$ with law
$(\mu_1+\mu_2)/2$.

Use the simultaneous setting above, suppressing the system index
$\tau$ in formulas and including it in all node sums. Set
\[
 \mathcal L_{iP}=2^{b_P+10d_i},\qquad
 O_{iP}=\{x:\operatorname{dist}(x,A_{iP})<\mathcal L_{iP}\}.
\]
Write $B_{\rm loc},B^+_{\rm loc}$ for the energies with
$\one_{O_{iP}}$ inserted on $U_{iP},X_{l\sigma v}$, respectively,
and summed over the systems. $D$ may denote an upper bound
for the total in \eqref{te:tri23base}.

\begin{lemma}\label{te:signed}
Suppose $0\le u_{iP}\le2$, $D+B^+_{\rm loc}\le Z^{C_0}e$ and
\[
 \sum_{\tau,P}\|u_{iP}\|_1\le Z^{C_0}e,\qquad
 \sum_{\tau,P}|A_{iP}|\le Z^{C_0}n_i^{C_0}e
\]
at each depth. Use Proposition~\ref{te:tri23} with error exponent
$M_1>2M+2C_0+10$ and take any surviving masks $A'_{iP}$.
For $0\le h_{iP}\le A'_{iP}W_{iP}$, start at zero beyond each
terminal depth and use $V_i=\Pi_T(V_{i+1}+A'_iU_i)$ along
each ancestor chain. Then
\begin{align*}
 &\sum_{i,P}\iint(\Phi_{iP}*h_{iP})H_T(U_{iP})\,dx\,d\nu\\
 &\quad+\left|\sum_{i,P}\iint(\Phi_{iP}*h_{iP})
        U_{iP}\overline{V_{i+1}}\,dx\,d\nu\right|\\
 &\qquad\lesssim\sqrt{D B^+_{\rm loc}}+
      \sqrt{\Lambda D B_{\rm loc}}+Z^{-M}e .
\end{align*}
\end{lemma}

\begin{proof}
Convexity of $H_T$ and $H_T(2z)\le4H_T(z)$ let us use the two
averages separately for the diagonal term. Keep the coefficients
and signs in the mixed term. Thus the integrands to be estimated are
\[
 J=H_T(X_{l\sigma v}),\qquad J=X_{l\sigma v}\overline{V_{i+1}}.
\]
Take a smooth $0\le\chi_{iP}\le1$ equal to one within
$\mathcal L_{iP}/4$ of the mask and supported within
$\mathcal L_{iP}/2$, with gradient $O(\mathcal L_{iP}^{-1})$,
by mollifying an intermediate neighborhood. Inserting $\chi_{iP}$
costs $O(T\sqrt{n_i}2^{-80d_i}\|h_{iP}\|_1)$ by the tail of
$\Phi_{iP}$. Throughout, errors of total size
$O(Z^Ce\sum_i d_i^C 2^{-c d_i})$ for fixed $c>0$ are negligible
by \eqref{te:depth}.

For the directional derivative estimate, smooth the strict
ancestor masks in $V_{i+1}$ as in Section~\ref{move25}.
Each mask at $j>i$ changes on a collar of relative volume
$O(2^{-.01d_j})$, counted at most $w_j/w_i$ times over descendants.
Since $|J|\lesssim T\sqrt{n_i}$ and convolution with a probability
preserves $h_{iP}\le 2$, these changes cost a negligible amount even
summed over $i<j$ and all systems. The smoothed $V_{i+1}$ has
modulus at most $T$ and longitudinal Lipschitz constant
$\lesssim\sum_{j>i}\sqrt{n_j}\,2^{-b_P-.04d_j}$, by contraction.
For $X=X_{l\sigma v}$ and either smoothed integrand we have
\[
 \|\chi J\|_*+2^\sigma\|\partial_v(\chi J)\|_*
 \lesssim_K Z^C\left(\|\one_O X\|_*+
     \sqrt{n_i}\,2^{-K d_i}|O|^{1/2}\right),
\]
where $\partial_v$ differentiates in space along $v$ and $K>0$
is arbitrary. Indeed reproduce $X$ along $v$ by a smooth frequency
cutoff at scale $2^\sigma$ and differentiate its kernel.
The part outside $O$ is separated from $\supp\chi$ by at least
$\mathcal L_{iP}/2\ge2^{\sigma+2d_i-1}$, so rapid decay gives
the last term. Its squared contribution is negligible for large $K$,
since dilating individual mask cubes gives
$\sum_{\tau,P}|O_{iP}|\lesssim 2^{31d_i}\sum_{\tau,P}|A_{iP}|$.

We use this derivative bound to change the radius in two steps.
Choose an even Schwartz probability density $\Psi$, positive
near zero, with Fourier support in the unit ball and equal to
the square of a real band-limited Schwartz function.
Subscripts denote logarithmic radii. Replace
$\Phi_{iP}*h_{iP}$ first by $\Psi_{\sigma-\eta d_i}*h_{iP}$,
then by $\Psi_{\sigma+\eta d_i}*h_{iP}$. In all expressions insert
a Schwartz low pass $h'_{iP}$ of $h_{iP}$ at log radius
$b_P+.55d_i$, with symbol one on the Fourier supports of all
three kernels. This is exact by the support conditions. By nominal
averaging and Young's inequality,
\[
 \sum_{i,P} n_i\|h'_{iP}\|_2^2\lesssim D .
\]
Off the strip $|v\cdot\xi|\le2^{-\sigma+\eta d_i/4}$
the first difference gains $2^{-\eta d_i/4}$ by Plancherel
and the derivative estimate for $\chi J$.
On the strip the angular integral of the squared symbol is
$O(2^{-\eta d_i}+\eta^{-s}/n_i)$ by first moments when
$|\xi|\le 2^{-\sigma+\eta d_i/2}$ and the angular moment otherwise.
Up to negligible errors, Cauchy--Schwarz gives a total cost at most
\[
 C Z^C (2^{-\eta d_1/4}+\eta^{-s/2}n_1^{-1/2})\sqrt{D B^+_{\rm loc}}.
\]
For the second difference the squared multiplier integrated
against $d\mu_l$ is $O(\eta)$ at each frequency. On
$|\sigma-k|\le 2\eta d_i$ use the density bound. Outside
this interval the multiplier decays as $O(2^{-|\sigma-k|/2})$
by first moments and rapid Fourier decay, giving $O(1/d_i)$
after integration. Here $d_i^{-1}\le\eta$. This costs
$CZ^C\sqrt{\eta D B^+_{\rm loc}}$. Both costs are negligible
by choosing $C_2$ first and $C_*$ last, since the polynomial
prefactors are independent of $C_2$.

For the diagonal term, $H_T(X)\le |X|^2$ reduces the problem
to a local square estimate. At the new radius $R=2^{\sigma+\eta d_i}$
we have, uniformly in $x_0$,
\[
 \iint R^{-3}\Psi((x-x_0)/R)|X_{l\sigma v}(x)|^2\,dx\,d\nu\lesssim1.
\]
Indeed commute the dilated factor $R^{-3/2}\varphi((x-x_0)/R)$, $\varphi^2=\Psi$, through the
line convolution, at cost $O(\sqrt{n_i}2^{-\eta d_i})$ in $L^2$ by
translation of this factor and the first kernel moment.
The resulting product input has bounded $L^2$ norm and radial lower
frequency $2^{-b_P-.01d_i-1}$, so the strip costs $O(1/n_i)$.
On cubes $C$ of side $c_0R$ for $c_0$ small this gives
$\int_C\int |X|^2\lesssim |C|$. Also
\[
 \sum_C |C|\sup_C|\Psi_{\log_2 R}*h_{iP}|^2
 \lesssim n_i^{-2}\|a_{iP}\|_2^2
\]
by nominal averaging and a positive convolution majorant.
Writing $m_C=\iint_{(C\cap O)\times\mathbb S^2}|X|^2\,dx\,d\nu$,
we have $m_C\lesssim |C|^{1/2}m_C^{1/2}$. Cauchy--Schwarz in
$C$ therefore bounds the pairing by
$C n_i^{-1}\|a_{iP}\|_2\|\one_O X\|_*$, giving
$C\sqrt{D B^+_{\rm loc}}$ in total.

To reduce the mixed term to the triangular estimate, first
remove $\chi$ at cost
$O(T\sqrt{n_i}\,2^{-(2-\eta)d_i}\|h_{iP}\|_1)$ by the first
moment and $R/\mathcal L_{iP}\le2^{-(2-\eta)d_i}$.
Then transfer the line convolution to the product of
$\Psi_{\log_2 R}*h_{iP}$ and $\overline{V_{i+1}}$ and replace it by
the identity. The first moment and the derivative bounds give error
\[
 C Z^C\sqrt{n_i}\|h_{iP}\|_1
 \big(2^{-\eta d_i}+\sum_{j>i}\sqrt{n_j}2^{8d_i-.04d_j}\big),
\]
which is negligible. Undo the ancestor smoothing by the collar
estimate above. The scalar inputs to the resulting pairing are
\[
 g_{iP}=\sqrt{n_i}\sum_l\beta_l f_l
 \int (\Psi_{\sigma+\eta d_i}*h_{iP})\,d\mu_l(\sigma) .
\]
They have modulus $\lesssim e_{iP}$ since $h_{iP}\le u_{iP}$
and $\Psi_{\log_2 R}\lesssim K_R$. Their frequencies lie in $H_{iP}$,
since multiplication by the weight shifts frequencies by at most
$2^{-b_P-d_i}$, much smaller than the lower frequency of $f_l$.
Put $Y_{jP}=\Pi_T(V_{j+1}+U_{jP})-V_{j+1}$, so that
$|Y_{jP}|\le |U_{jP}|$ and $|Y_{jP}|\le2T$.
Telescoping $V_j-V_{j+1}=A'_{jP}Y_{jP}$ on each path yields
\[
 \sum_{j,P}\iint c(v)G_{<j}^P A'_{jP}\overline{Y_{jP}}\,dx\,d\nu.
\]
Insert $\chi_{jP}$ on $Y_{jP}$, an identity on the sharp mask.
Smooth the strict ancestors as before, then smooth the current
surviving mask to $\widetilde A_{jP}$ as in Proposition~\ref{te:tri23}.
The latter change has $L^1$ cost $\lesssim2^{-.01d_j}|A_{jP}|$
by the translation bound for cubes. To sum both errors use
\[
 \|G_{<j}^P\|_\infty\lesssim
 \sum_{i<j}(w_j/w_i)\sqrt{n_i}\le Z^C d_j^C,\qquad
 \sum_{\tau,P}\|G_{<j}^P\|_1\lesssim Z^{C_0}\sqrt{n_j}\,e ,
\]
from $|g_{iQ}|\lesssim e_{iQ}$ and the mass and supremum
assumptions. The first bound and the same collar count as above
give negligible total error.

Finally insert a smooth longitudinal cutoff $Q^*_{jPv}$ at log
radius $b_P+.7d_j$ on $\chi_{jP}Y_{jP}$, with symbol bounded by
one and equal to one at zero. Its pointwise error is
$O(Z^C\sqrt{n_j}2^{-.3d_j})$ by the first kernel moment, since
the longitudinal Lipschitz constant is bounded by
\[
 C\left(T/\mathcal L_{jP}+\sqrt{n_j}2^{-b_P-d_j}
     +\sum_{l>j}\sqrt{n_l}2^{-b_P-.04d_l}\right).
\]
Use the $L^1$ bound on $G_{<j}^P$ to sum these errors.
Transfer the cutoff by duality. Since
$|\chi_{jP}Y_{jP}|\le\one_{O_{jP}}|U_{jP}|$,
Cauchy--Schwarz and \eqref{te:tri23con} give
\[
 C\sqrt{B_{\rm loc}(\Lambda D+Z^{-M_1}e)}
 \lesssim \sqrt{\Lambda D B_{\rm loc}}+Z^{-M}e .\qedhere
\]
\end{proof}

\makeatletter
\renewcommand{\section}{\@startsection{section}{1}{\z@}%
  {-1.25\baselineskip \@plus .25\baselineskip \@minus .1\baselineskip}%
  {.65\baselineskip}{\normalfont\large\bfseries\raggedright}}
\makeatother

\section*{Declaration of AI use}
\noindent
During the preparation of this manuscript, the authors used ChatGPT
to assist with mathematical computations, the development and checking
of parts of the proofs, and language editing. The authors take full
responsibility for the mathematical arguments and the final content of
the manuscript.

\section*{Acknowledgments}
\noindent
J.~Chen and D.~Fan are partially supported by the National Key R\&D
Program of China under Grant No.~\mbox{2022YFA1005703}. Additional support
is provided by the National Natural Science Foundation of China
under Grant No.~12571109 (J.~Chen, D.~Fan, and S.~Ru) and
Grant No.~12371105 (D.~Fan).

\end{document}